\documentclass[11pt]{amsart}

\usepackage{amsmath,amssymb,amsthm}
\usepackage{mathrsfs}
\numberwithin{equation}{section}

\theoremstyle{plain}
\newtheorem{theorem}{Theorem}[section]
\newtheorem{proposition}[theorem]{Proposition}
\newtheorem{lemma}[theorem]{Lemma}

\DeclareMathOperator{\Ext}{Ext}
\DeclareMathOperator{\Hom}{Hom}

\DeclareMathOperator{\End}{End}

\DeclareMathOperator{\im}{im}

\DeclareMathOperator{\Tr}{Tr}

\DeclareMathOperator{\Spec}{Spec}
\DeclareMathOperator{\GL}{GL}
\DeclareMathOperator{\Aut}{Aut}

\DeclareMathOperator{\rk}{rk}
\newcommand{\cO}{\mathcal{O}}

\newcommand{\cF}{\mathcal{F}}

\newcommand{\cV}{\mathcal{V}}
\newcommand{\cL}{\mathcal{L}}

\newcommand{\ot}{\otimes}

\DeclareMathOperator{\SL}{SL}

\DeclareMathOperator{\codim}{codim}
\DeclareMathOperator{\coker}{coker}

\DeclareMathOperator{\Pic}{Pic}

\DeclareMathOperator{\Supp}{Supp}

\newcommand{\cT}{\mathcal{T}}

\newcommand{\dd}{\mathrm{d}}

\usepackage{booktabs,tabularx,array}
\usepackage[colorlinks=true,linkcolor=blue,citecolor=blue,urlcolor=blue,pdftitle={Fixed-Determinant Quot Schemes on Genus-One Curves},pdfauthor={Jun Peng}]{hyperref}

\begin{document}

\title[Fixed-Determinant Quot Schemes on Genus-One Curves]{Fixed-Determinant Quot Schemes on Genus-One Curves}
\author{Jun Peng}

\begin{abstract}
Let $C$ be a connected component of a reduced anticanonical divisor $D\in|-K_X|$ on a smooth projective surface $X$ over an algebraically closed field of arbitrary characteristic. Fix an integer $r\ge 2$, a line bundle on $C$ of total degree $d$, and a sufficiently ample polarization on $C$, and put $g_0=\gcd(r,d)$. We prove that the associated open Quot scheme of framed locally free rank-$r$ quotients on $C$ with fixed determinant is nonempty, smooth, and irreducible, and that the quotients whose endomorphism algebra has dimension $g_0$ form a nonempty dense open subscheme. When $g_0\ge 2$, outside a $\GL$-invariant closed subset of codimension at least two in this Quot scheme, the endomorphism dimension equals $g_0$ and there is a $\GL$-invariant smooth morphism to $\mathbb P^{g_0-1}$ whose differential identifies the restriction of the sheaf of traceless relative first-order deformations of the universal quotient with the pullback tangent bundle of $\mathbb P^{g_0-1}$.
\end{abstract}
\keywords{Quot schemes, vector bundles on singular curves, genus-one curves, Knudsen--Mumford determinant}
\subjclass[2020]{14H60, 14D20, 14H20}
\maketitle

\makeatletter\renewcommand{\tocsection}[3]{\indentlabel{\@ifnotempty{#2}{\hb@xt@2em{#2.\hfil}\quad}}#3}\makeatother\setcounter{tocdepth}{1}
\tableofcontents

\section{Introduction}\label{sec:intro}

On a smooth elliptic curve, vector bundles of rank $r$ and fixed determinant of degree $d$ are governed by $g_0=\gcd(r,d)$, featuring a unique simple bundle up to isomorphism when $g_0=1$ and a $(g_0-1)$-dimensional projective space of semistable $S$-equivalence classes when $g_0\ge 2$ \cite{Ati,Muk81,Tu}. On singular genus-one curves, vector bundles are representation-tame on nodal cycles and representation-wild on cuspidal, tacnodal, and planar triple-point curves \cite{DG,BD,BBDG}. When $g_0=1$, uniqueness of simple vector bundles of fixed rank, multidegree, and determinant was proved for reduced plane cubics via representations of boxes by Bodnarchuk, Drozd, and Greuel \cite{BDG} and recovered on Kodaira cycles via gentle algebras by Opper \cite{Opp}. When $g_0\ge 2$, coarse moduli spaces of polarized semistable torsion-free sheaves on singular genus-one curves have been identified in characteristic zero with projective spaces for fixed trivial determinant \cite{FMW} and with symmetric products \cite{BK,HRLMST} via spectral covers and Fourier--Mukai transforms. Such polarized coarse moduli spaces exclude unstable bundles, carry no universal family along strictly semistable loci, and depend on auxiliary component weights when the curve is reducible. Working instead on open Quot schemes of framed locally free quotients of fixed determinant retains a universal bundle and treats arbitrary locally free families and their first-order deformations in arbitrary characteristic without stability hypotheses.

On smooth and integral nodal curves of genus at least two, Popa and Roth \cite{PR} and Rasul \cite{Ras} proved irreducibility of vector-bundle Quot schemes in sufficiently large degree, and on integral curves with planar singularities Rego \cite{Reg} established irreducibility of moduli compactifications of torsion-free sheaves without fixing the determinant. On curves of arithmetic genus one, however, irreducibility fails without local planarity: for non-planar configurations of $m\ge 4$ smooth rational curves meeting at a point of embedding dimension $m-1$, compactified Jacobians and punctual Quot schemes become reducible \cite{KK}. Realizing $C$ as a connected component of a reduced anticanonical divisor on a smooth projective surface forces $C$ to be Gorenstein with trivial dualizing sheaf and embedding dimension at most two at every point, which within Catanese's classification \cite[Prop.~1.18]{Cat} singles out the six reduced locally planar Kodaira configurations and provides the natural geometric setting for fixed-determinant Quot schemes across all multidegrees.

Throughout this paper, $k$ denotes an algebraically closed field of arbitrary characteristic, $X$ denotes a smooth projective surface over $k$, and $C=\bigcup_{i=1}^n C_i$ denotes a connected component of a reduced anticanonical divisor $D\in|-K_X|$ with irreducible components $C_1,\dots,C_n$. For any locally free sheaf $\cF$ on $C$, we write $\deg_C\cF:=\sum_{i=1}^n\deg_{C_i}(\cF|_{C_i})$. Fix an integer $r\ge 2$ and an invertible sheaf $\cL_C\in\Pic(C)$ of component degrees $d_i:=\deg_{C_i}(\cL_C|_{C_i})$ summing to $d_C:=\deg_C\cL_C$, and put $g_0:=\gcd(r,d_C)$. An \emph{admissible polarization} for $(r,\cL_C)$ is an ample invertible sheaf $\mathcal A_C$ on $C$ satisfying
\[
 \deg_{C_i}\mathcal A_C\ \ge\ 4-\lfloor d_i/r\rfloor\qquad(1\le i\le n).
\]
Fix such an $\mathcal A_C$ and set
\[
 N_C\ :=\ d_C+r\deg_C\mathcal A_C,\qquad \mathcal H_C\ :=\ (\mathcal A_C^{-1})^{\oplus N_C},\qquad \widetilde Q_{C,\cL_C}\ :=\ \det^{-1}([\cL_C])\ \subseteq\ \widetilde Q_C,
\]
where $\widetilde Q_C$ is the open subscheme of $\mathrm{Quot}_{C/k}(\mathcal H_C)$ parametrizing locally free rank-$r$ quotients $[q\colon\mathcal H_C\twoheadrightarrow V]$ such that $H^0(q\ot\mathcal A_C)$ is an isomorphism and $H^1(C,V\ot\mathcal A_C)=0$. Write $\cV$ for the universal quotient on $C\times\widetilde Q_{C,\cL_C}$ over $\pi_C\colon C\times\widetilde Q_{C,\cL_C}\to\widetilde Q_{C,\cL_C}$ with fibers $V_y$, and
\[
 \ker(\operatorname{tr}_{\cV})\ :=\ \ker\Bigl(\operatorname{tr}_{\cV}\colon R^1\pi_{C*}\mathcal{E}nd(\cV)\ \longrightarrow\ R^1\pi_{C*}\cO_{C\times\widetilde Q_{C,\cL_C}}\Bigr)
\]
for its sheaf of traceless relative first-order deformations. Our main result is the following theorem.

\begin{theorem}\label{thm:main}
\leavevmode\makeatletter\@beginparpenalty=10000\makeatother
\begin{enumerate}
\item[\rm(i)] The scheme $\widetilde Q_{C,\cL_C}$ is nonempty, smooth of dimension $N_C^2-1$, and irreducible, and the locus of points $y$ with $h^0(C,\End V_y)=g_0$ is a nonempty $\GL_{N_C}$-invariant dense open subscheme.
\item[\rm(ii)] When $g_0\ge 2$, outside a $\GL_{N_C}$-invariant closed subset of codimension at least two, every point $y$ satisfies $h^0(C,\End V_y)=g_0$ and there is a $\GL_{N_C}$-invariant smooth morphism to $\mathbb P^{g_0-1}$ whose differential identifies the restriction of $\ker(\operatorname{tr}_{\cV})$ with the pullback of $\cT_{\mathbb P^{g_0-1}}$ via the relative Kodaira--Spencer map.
\end{enumerate}
\end{theorem}

When $g_0\ge 2$, we write $\widetilde Q_{C,\cL_C}^{\mathrm{reg}}\subseteq\widetilde Q_{C,\cL_C}$ and $q_C\colon\widetilde Q_{C,\cL_C}^{\mathrm{reg}}\to\mathbb P^{g_0-1}$ for the $\GL_{N_C}$-invariant open complement and smooth morphism in Theorem~\ref{thm:main}{\rm(ii)}, and
\[
 \overline{\dd q_C}\colon\ \ker(\operatorname{tr}_{\cV})|_{\widetilde Q_{C,\cL_C}^{\mathrm{reg}}}\ \xrightarrow{\ \sim\ }\ q_C^*\cT_{\mathbb P^{g_0-1}}
\]
for the induced isomorphism. Because $\overline{\dd q_C}$ is an isomorphism, $\ker(\dd q_C)$ coincides at every point of $\widetilde Q_{C,\cL_C}^{\mathrm{reg}}$ with the tangent space to the $\GL_{N_C}$-framing orbit, so each $\GL_{N_C}$-orbit is open in its $q_C$-fiber while transverse directions in $\mathbb P^{g_0-1}$ capture all traceless first-order deformations of the underlying bundle without loss. Along codimension-one loci where polystable direct sums acquire extra endomorphisms or specialize out of a balanced stratum, namely $S$-equivalence diagonals, unbalanced Barth divisors, $1$-jet degeneration walls, and cyclic-cover band collisions, regular indecomposable extensions and general boundary bundles retain minimal endomorphism dimension $g_0$ and remain inside $\widetilde Q_{C,\cL_C}^{\mathrm{reg}}$. Both the endomorphism-jump locus where $h^0(C,\End V_y)>g_0$ and the entire complement $\widetilde Q_{C,\cL_C}\setminus\widetilde Q_{C,\cL_C}^{\mathrm{reg}}$ are therefore confined to codimension at least two.

In Section~\ref{sec:prelim} we classify the curves $C$ arising as connected components of $D$, prove smoothness and nonemptiness of $\widetilde Q_{C,\cL_C}$ together with invariance under twisting and equivariant reductions, construct the Knudsen--Mumford determinant morphism \cite{KM} against flat test families, and analyze the Shatz stratification \cite{Sha} when $C$ is rational. When $n\le 3$, twisting each component degree into $\{0,\dots,r-1\}$ and dualizing when needed bounds the Euler characteristic of a rank-$r$ bundle with $r>g_0$ strictly between $0$ and $2r$ away from $r$. Section~\ref{sec:reduction} uses this bound to reduce $r>g_0$ to $r=g_0$ via universal extensions and evaluation kernels for all irreducible curves and all three representation-wild additive rational configurations, and proves Theorem~\ref{thm:main} on smooth elliptic curves. Section~\ref{sec:additive} then resolves the reduced case $r=g_0\ge 2$ on additive rational curves via $1$-jet evaluation determinants across direct-sum degeneration walls and Barth divisors. On reducible nodal $n$-cycles with $n\ge 5$, componentwise degree reduction modulo $r$ can leave both the bundle and its normalized dual of Euler characteristic at least $2r$, blocking Euclidean rank reduction. Section~\ref{sec:nodal} therefore treats reducible nodal cycles directly at arbitrary rank, together with irreducible one-nodal curves at $r=g_0$, by descending a torsion-free test family of rank $r/g_0$ from Esteves' fine compactified Jacobian \cite{Est} formed with a perturbed Oda--Seshadri polarization \cite{OS} on the cyclic \'etale cover of $C$ of degree $r/g_0$.

\section{Preliminaries and Shatz strata}\label{sec:prelim}

We retain the notation of Section~\ref{sec:intro}, writing $\nu\colon\widetilde C=\bigsqcup_{i=1}^n\widetilde C_i\to C$ for the normalization of $C$ and $d_i=q_i r+\bar d_i$ with $q_i=\lfloor d_i/r\rfloor$ and $0\le\bar d_i<r$ on each component $C_i$.

\begin{lemma}\label{lem:config}
The curve $C$ is Gorenstein with $\omega_C\cong\cO_C$ and $h^0(C,\cO_C)=h^1(C,\cO_C)=1$, and belongs to one of the following three cases:
\begin{enumerate}
\item[\rm(a)] a smooth elliptic curve with $n=1$ and $\Pic^0(C)\cong C$;
\item[\rm(b)] a nodal rational curve with $\Pic^{\mathbf 0}(C)\cong\mathbb G_m$, either an irreducible one-nodal rational curve with $\widehat\cO_{C,p_0}\cong k[\![x,y]\!]/(xy)$ or a nodal $n$-cycle of smooth rational curves meeting transversely at $n\ge 2$ nodes;
\item[\rm(c)] an additive rational curve with $\Pic^{\mathbf 0}(C)\cong\mathbb G_a$ and a unique singular point $p_0$, namely an irreducible cuspidal rational curve with $\widehat\cO_{C,p_0}=k[\![t_1^2,t_1^3]\!]$, two smooth rational curves meeting at an ordinary tacnode with $\widehat\cO_{C,p_0}\cong k[\![x,y]\!]/(y(y-x^2))$, or three smooth rational curves meeting pairwise transversely at a planar triple point with $\widehat\cO_{C,p_0}\cong k[\![x,y]\!]/(xy(y-x))$.
\end{enumerate}
\end{lemma}

\begin{proof}
Since $C$ is a reduced effective Cartier divisor on $X$ disjoint from $D-C$, it is Gorenstein with
\[
 \omega_C\ \cong\ \cO_X(K_X+C)|_C\ \cong\ \cO_X(K_X+D)|_C\ \cong\ \cO_C.
\]
Connectedness of $C$ gives $h^0(C,\cO_C)=1$, and Grothendieck--Serre duality gives $h^1(C,\cO_C)=h^0(C,\omega_C)=1$ and $p_a(C)=1$. When $n=1$, we have
\[
 p_a(\widetilde C)+\dim_k H^0(C,\nu_*\cO_{\widetilde C}/\cO_C)\ =\ 1,
\]
so either $\nu_*\cO_{\widetilde C}=\cO_C$ and $C$ is a smooth elliptic curve, or $\widetilde C\cong\mathbb P^1$ and $\nu_*\cO_{\widetilde C}/\cO_C$ has length $1$ at a single singular point $p_0$. In the latter case $\widehat\cO_{C,p_0}$ is a codimension-$1$ local $k$-subalgebra of $\widehat\cO_{\widetilde C,p_0}$. When $|\nu^{-1}(p_0)|=2$, the condition $\nu(\tilde p_1)=\nu(\tilde p_2)=p_0$ embeds $\mathfrak m_{C,p_0}$ into $t_1 k[\![t_1]\!]\times t_2 k[\![t_2]\!]$, giving
\[
 \widehat\cO_{C,p_0}\ =\ \bigl\{(f_1,f_2)\in k[\![t_1]\!]\times k[\![t_2]\!]\ :\ f_1(0)=f_2(0)\bigr\}\ \cong\ k[\![x,y]\!]/(xy).
\]
When $|\nu^{-1}(p_0)|=1$, completeness prevents $\mathfrak m_{C,p_0}$ from containing any element of $k[\![t_1]\!]$ of valuation $1$, so $\widehat\cO_{C,p_0}=k\oplus t_1^2 k[\![t_1]\!]=k[\![t_1^2,t_1^3]\!]$.

When $n\ge 2$, connectedness implies $\sum_{j\neq i}C_i\cdot C_j\ge 1$ on each component $C_i$, and adjunction on $X$ gives
\[
 2p_a(C_i)-2\ =\ (K_X+C_i)\cdot C_i\ =\ (K_X+C)\cdot C_i-\sum_{j\neq i}C_i\cdot C_j\ =\ -\sum_{j\neq i}C_i\cdot C_j\ \le\ -1,
\]
so $p_a(C_i)=0$, $C_i\cong\mathbb P^1$, and $\sum_{j\neq i}C_i\cdot C_j=2$ for all $1\le i\le n$. For $n=2$, $C_1\cdot C_2=2$ gives either two transverse nodes or a single intersection point $p_0$ of multiplicity $2$ between two smooth branches on $X$. In the second case, choosing regular parameters $(x,y)$ of $\widehat\cO_{X,p_0}$ with $C_1=\{y=0\}$ and $C_2=\{y-x^2 u(x)=0\}$ for a unit $u(x)\in k[\![x]\!]^\times$ by the formal implicit function theorem and setting $\tilde y:=u(x)^{-1}y$ gives $y(y-x^2 u(x))=u(x)^2\tilde y(\tilde y-x^2)$, whence
\[
 \widehat\cO_{C,p_0}\ \cong\ k[\![x,\tilde y]\!]/\bigl(\tilde y(\tilde y-x^2)\bigr)
\]
in every characteristic.

For $n\ge 3$, connectedness excludes $C_a\cdot C_b=2$, so all nonempty pairwise intersections are transverse with $C_a\cdot C_b=1$, and at most three components meet at any point $p_0$ since $2=\sum_{j\neq i}C_i\cdot C_j\ge m-1$ whenever $m$ components pass through $p_0$. If three components meet at $p_0$, then $\sum_{j\neq i}C_i\cdot C_j=2$ forces $n=3$ and three pairwise transverse smooth branches at $p_0$; choosing regular parameters $(x_0,y_0)$ of $\widehat\cO_{X,p_0}$ with $C_1=\{y_0=0\}$ and $C_2=\{x_0=0\}$, transversality and the formal implicit function theorem write $C_3=\{y_0-\phi(x_0)=0\}$ with $\phi(0)=0$ and $\phi'(0)\in k^\times$, and setting $(x,y):=(\phi(x_0),y_0)$ yields
\[
 \widehat\cO_{C,p_0}\ \cong\ k[\![x,y]\!]/\bigl(xy(y-x)\bigr).
\]
If at most two components meet at each singular point, $C$ is a nodal $n$-cycle, matching the locally planar class of \cite[Prop.~1.18]{Cat}. Taking cohomology of
\[
 1\ \longrightarrow\ \cO_C^\times\ \longrightarrow\ \nu_*\cO_{\widetilde C}^\times\ \longrightarrow\ \nu_*\cO_{\widetilde C}^\times/\cO_C^\times\ \longrightarrow\ 1
\]
identifies $\Pic^{\mathbf 0}(C)$ with $\mathbb G_m$ in case~(b) and $\mathbb G_a$ in case~(c).
\end{proof}

For any locally free sheaf $V$ on $C$, write $\ker(\operatorname{tr}_V):=\ker(\operatorname{tr}_V\colon H^1(C,\End V)\to H^1(C,\cO_C))$.

\begin{lemma}\label{lem:quot-smooth}
The scheme $\widetilde Q_C$ is smooth of pure dimension $N_C^2$, the determinant morphism $\det\colon\widetilde Q_C\to\Pic(C)$ is smooth, and $\widetilde Q_{C,\cL_C}$ is nonempty, smooth of pure dimension $N_C^2-1$, and of finite type over $k$. At every $y=[q\colon\mathcal H_C\twoheadrightarrow V]\in\widetilde Q_{C,\cL_C}$, the Kodaira--Spencer map $T_y\widetilde Q_{C,\cL_C}\to\ker(\operatorname{tr}_V)$ is surjective with kernel spanned by the infinitesimal $\GL_{N_C}$-action.
\end{lemma}

\begin{proof}
For any $[q\colon\mathcal H_C\twoheadrightarrow V]\in\widetilde Q_C$, local freeness of $V$ and $\dim C=1$ give $\Ext^2_C(V,V)\cong H^2(C,\End V)=0$ and $H^2(C,\cO_C)=0$, while $\mathcal H_C=(\mathcal A_C^{-1})^{\oplus N_C}$ and $H^1(C,V\ot\mathcal A_C)=0$ give $\Ext^1_C(\mathcal H_C,V)\cong H^1(C,V\ot\mathcal A_C)^{\oplus N_C}=0$. Applying $\Hom_C(-,V)$ to $0\to\ker q\to\mathcal H_C\to V\to 0$ yields $\Ext^1_C(\ker q,V)=0$ and the exact sequence
\[
 0\ \longrightarrow\ \Hom_C(V,V)\ \longrightarrow\ \Hom_C(\mathcal H_C,V)\ \longrightarrow\ \Hom_C(\ker q,V)\ \longrightarrow\ \Ext^1_C(V,V)\ \longrightarrow\ 0.
\]
Since $H^0(q\ot\mathcal A_C)$ is an isomorphism and $V$ is locally free of constant rank $r$ on $C$ with $\chi(C,\cO_C)=0$, we have $h^0(C,V\ot\mathcal A_C)=N_C$, $\deg_C V=N_C-r\deg_C\mathcal A_C=d_C$, $\dim_k\Hom_C(\mathcal H_C,V)=N_C^2$, and
\[
 \chi(C,V\ot\mathcal A_C^{\ot m})\ =\ d_C+m r\deg_C\mathcal A_C\ =:\ P_0(m)\qquad(m\in\mathbb Z).
\]
Thus $\widetilde Q_C$ is an open subscheme of the projective Quot scheme $\mathrm{Quot}_{C/k}(\mathcal H_C,P_0)$, hence of finite type over $k$, smooth of pure dimension $N_C^2-\chi(V,V)=N_C^2$, and $T_{[q]}\widetilde Q_C=\Hom_C(\ker q,V)$ surjects onto $H^1(C,\End V)$ with kernel $\Hom_C(\mathcal H_C,V)/\Hom_C(V,V)$ spanned by the infinitesimal $\GL_{N_C}$-action.

Because $\dim C=1$ gives $H^2(C,\cO_C)=0$ and $h^1(C,\cO_C)=1$, $\Pic(C)$ is smooth of dimension $1$ in every characteristic, while $\det(I_r+\varepsilon A_{\alpha\beta})=1+\varepsilon\Tr(A_{\alpha\beta})$ over $\mathbb Z[\varepsilon]/(\varepsilon^2)$ identifies $\dd(\det)_{[q]}\colon T_{[q]}\widetilde Q_C\to H^1(C,\cO_C)$ with $\operatorname{tr}_V$ composed with the Kodaira--Spencer map. In local matrix units $E_{ab}$ of $\End V$, the trace pairing satisfies $\operatorname{tr}(E_{ab}E_{cd})=\delta_{bc}\delta_{ad}$ and is therefore unimodular in every characteristic, identifying the dual of $\operatorname{tr}_V\colon\End V\to\cO_C$ with the scalar inclusion $1\mapsto\mathrm{id}_V\colon\cO_C\to\End V$. Since $C$ is reduced and connected with $\omega_C\cong\cO_C$ and $r\ge 1$, the map $1\mapsto\mathrm{id}_V\colon H^0(C,\cO_C)\to H^0(C,\End V)$ is injective in every characteristic; Grothendieck--Serre duality identifies $\operatorname{tr}_V\colon H^1(C,\End V)\to H^1(C,\cO_C)$ with its transpose, which is therefore surjective. Hence $\det\colon\widetilde Q_C\to\Pic(C)$ is smooth, and $\widetilde Q_{C,\cL_C}$ is smooth of pure dimension $N_C^2-1$ and of finite type over $k$, with $T_y\widetilde Q_{C,\cL_C}$ surjecting onto $\ker(\operatorname{tr}_V)$.

To check that $\widetilde Q_{C,\cL_C}$ is nonempty, in case~(a) fix $p_0\in C(k)$ and take a direct sum $V_0$ of $r$ line bundles of degrees in $\{q_1,q_1+1\}$ with determinant $\cL_C$; since $\deg_C\mathcal A_C\ge 4-q_1$, each summand of $V_0\ot\mathcal A_C$ has degree at least $4\ge 2p_a(C)+1$, hence is globally generated with $H^1=0$. In cases~(b) and~(c), let $\mathfrak c:=\mathcal Hom_{\cO_C}(\nu_*\cO_{\widetilde C},\cO_C)$ be the conductor; torsion-freeness of $\nu_*\cO_{\widetilde C}$ on the $1$-dimensional Gorenstein curve $C$ gives $\mathcal Hom_{\cO_C}(\mathfrak c,\cO_C)\cong\nu_*\cO_{\widetilde C}$. For any locally free rank-$r$ sheaf $V$ on $C$ whose pullbacks $\nu_i^*V$ have summand degrees at least $q_i-1$, every summand of $\nu_i^*(V^\vee\ot\mathcal A_C^{-1})$ on $\widetilde C_i\cong\mathbb P^1$ has degree at most $-(q_i-1)-(4-q_i)=-3<0$, and local freeness of $V^\vee\ot\mathcal A_C^{-1}$ gives
\[
 \mathcal Hom_{\cO_C}(\mathfrak c,V^\vee\ot\mathcal A_C^{-1})\ \cong\ \mathcal Hom_{\cO_C}(\mathfrak c,\cO_C)\ot_{\cO_C}(V^\vee\ot\mathcal A_C^{-1})\ \cong\ \nu_*\nu^*(V^\vee\ot\mathcal A_C^{-1}),
\]
whence $\Hom_C(\mathfrak c,V^\vee\ot\mathcal A_C^{-1})\cong H^0(\widetilde C,\nu^*(V^\vee\ot\mathcal A_C^{-1}))=0$. Since $\mathfrak c\subseteq\mathcal I_x$ with torsion quotient whenever $x\in C_{\mathrm{sing}}$, torsion-freeness of $V^\vee\ot\mathcal A_C^{-1}$ embeds $\Hom_C(\mathcal I_x,V^\vee\ot\mathcal A_C^{-1})$ into $\Hom_C(\mathfrak c,V^\vee\ot\mathcal A_C^{-1})=0$; for $x\in C^{\mathrm{reg}}$, the ideal $\mathcal I_x=\cO_C(-x)$ is invertible and $\nu^*(V^\vee\ot\mathcal A_C^{-1}(x))$ has summand degrees at most $-2<0$ on $\widetilde C$, giving $\Hom_C(\mathcal I_x,V^\vee\ot\mathcal A_C^{-1})=0$ as well. Because $C$ is a $1$-dimensional projective Gorenstein curve with $\omega_C\cong\cO_C$ and $V\ot\mathcal A_C$ is locally free, Grothendieck--Serre duality yields
\begin{gather*}
 H^1(C,V\ot\mathcal A_C)^\vee\ \cong\ \Hom_C(V\ot\mathcal A_C,\cO_C)\ =\ 0,\\
 H^1(C,V\ot\mathcal A_C\ot\mathcal I_x)^\vee\ \cong\ \Hom_C(V\ot\mathcal A_C\ot\mathcal I_x,\cO_C)\ \cong\ \Hom_C(\mathcal I_x,V^\vee\ot\mathcal A_C^{-1})\ =\ 0
\end{gather*}
for all $x\in C(k)$. Exactness of
\[
 0\ \longrightarrow\ V\ot\mathcal A_C\ot\mathcal I_x\ \longrightarrow\ V\ot\mathcal A_C\ \longrightarrow\ V\ot\mathcal A_C\ot\kappa(x)\ \longrightarrow\ 0
\]
therefore implies that $V\ot\mathcal A_C$ is globally generated with $H^1(C,V\ot\mathcal A_C)=0$ and $h^0(C,V\ot\mathcal A_C)=\chi(C,V\ot\mathcal A_C)=N_C$. Choosing smooth points $x_i\in C_i^{\mathrm{reg}}(k)$, setting
\[
 M_a\ :=\ \cO_C\Bigl(\sum_{i=1}^n(q_i+\mathbf 1_{a\le\bar d_i})x_i\Bigr)\qquad(2\le a\le r),\qquad M_1\ :=\ \cL_C\ot\Bigl(\bigotimes_{a=2}^r M_a\Bigr)^{-1}
\]
gives a balanced direct sum $V_0:=\bigoplus_{a=1}^r M_a$ of determinant $\cL_C$ whose $N_C$-dimensional space of global sections of $V_0\ot\mathcal A_C$ frames a point of $\widetilde Q_{C,\cL_C}$, so $\widetilde Q_{C,\cL_C}$ is nonempty.
\end{proof}

We next record how Theorem~\ref{thm:main} behaves under twisting and framed reductions. Allow $r'=1$ as well, where every $[q\colon\mathcal H'_C\twoheadrightarrow V']\in\widetilde Q'_{C,\cL'_C}$ satisfies $V'\cong\cL'_C$ with $H^0(C,\End V')=k\cdot\mathrm{id}_{V'}$ and $\widetilde Q'_{C,\cL'_C}\cong\mathrm{PGL}_{N'_C}$ is smooth, nonempty, and irreducible of dimension $N'^2_C-1$. Given $r'\ge 1$ and $\cL'_C\in\Pic(C)$ with $\gcd(r',\deg_C\cL'_C)=g_0$, an \emph{equivariant reduction} of $\widetilde Q_{C,\cL_C}$ to $(r',\cL'_C)$ consists of a $\GL_{N_C}$-invariant open subscheme $U\subseteq\widetilde Q_{C,\cL_C}$, whose complement has codimension at least $1$ in every irreducible component of $\widetilde Q_{C,\cL_C}$ and codimension at least $2$ when $g_0\ge 2$, together with a $\GL_{N_C}$-equivariant locally free family $\cV'$ on $C\times U$ of rank $r'$ and fiber determinant $\cL'_C$ such that at every $y\in U(k)$ the bundle $V'_y$ determines $V_y$ uniquely up to isomorphism and there are isomorphisms
\[
 \End_C(V_y)\ \xrightarrow{\ \sim\ }\ \End_C(V'_y),\qquad \ker(\operatorname{tr}_{V_y})\ \xrightarrow{\ \sim\ }\ \ker(\operatorname{tr}_{V'_y})
\]
compatible with the Kodaira--Spencer maps of $\cV|_U$ and $\cV'$.

\begin{lemma}\label{lem:twist-dual}
\leavevmode\makeatletter\@beginparpenalty=10000\makeatother
\begin{enumerate}
\item[\rm(i)] If $\mathcal N_0\in\Pic(C)$ satisfies $\deg_{C_i}\mathcal N_0<\deg_{C_i}\mathcal A_C$ for all $1\le i\le n$, and in particular if $d_i+r\deg_{C_i}\mathcal N_0<4r$ for all $1\le i\le n$, then $\mathcal A_C\ot\mathcal N_0^{-1}$ is an admissible polarization for $(r,\cL_C\ot\mathcal N_0^{\ot r})$ and $V\mapsto V\ot\mathcal N_0$ defines an isomorphism from $\widetilde Q_{C,\cL_C}$ onto $\widetilde Q_{C,\cL_C\ot\mathcal N_0^{\ot r}}$ formed with $\mathcal A_C\ot\mathcal N_0^{-1}$.
\item[\rm(ii)] If $\widetilde Q_{C,\cL_C}$ admits an equivariant reduction to $(r',\cL'_C)$, then Theorem~\ref{thm:main} for $(r',\cL'_C)$ across all admissible polarizations implies Theorem~\ref{thm:main} for $(r,\cL_C)$ and $\mathcal A_C$. In particular, Theorem~\ref{thm:main} for $(r,\cL_C^{-1})$ across all admissible polarizations implies Theorem~\ref{thm:main} for $(r,\cL_C)$ and $\mathcal A_C$.
\end{enumerate}
\end{lemma}

\begin{proof}
Part~(i) follows from $(V\ot\mathcal N_0)\ot(\mathcal A_C\ot\mathcal N_0^{-1})\cong V\ot\mathcal A_C$ and $\lfloor(d_i+r m_i)/r\rfloor=\lfloor d_i/r\rfloor+m_i$, since $4-\deg_{C_i}\mathcal N_0\in\mathbb Z$ turns $d_i/r<4-\deg_{C_i}\mathcal N_0$ into $\deg_{C_i}\mathcal N_0\le 3-\lfloor d_i/r\rfloor<\deg_{C_i}\mathcal A_C$ and an invertible sheaf on $C$ is ample whenever it has positive degree on each component $C_i$.

For~(ii), let $(U,\cV')$ be an equivariant reduction of $\widetilde Q_{C,\cL_C}$ to $(r',\cL'_C)$. Since $\dim C=1$ makes $R^1\pi_{C*}$ commute with base change, Serre vanishing on quasi-compact $U$ gives an admissible polarization $\mathcal A'_C$ for $(r',\cL'_C)$ such that $V'_y\ot\mathcal A'_C$ is globally generated with $H^1(C,V'_y\ot\mathcal A'_C)=0$ for all $y\in U$. Let $\varpi'\colon\widetilde U\to U$ be the $\GL_{N'_C}$-frame bundle of $\pi_{C*}(\cV'\ot p_1^*\mathcal A'_C)$, carrying the lifted $\GL_{N_C}$-action commuting with $\GL_{N'_C}$, and let $f'\colon\widetilde U\to\widetilde Q'_{C,\cL'_C}$ be its $\GL_{N'_C}$-equivariant classifying morphism into the fixed-determinant Quot scheme formed with $\mathcal A'_C$. Because $T_y U\twoheadrightarrow\ker(\operatorname{tr}_{V_y})\xrightarrow{\sim}\ker(\operatorname{tr}_{V'_y})$ agrees with the Kodaira--Spencer map of $\cV'$ and the $\GL_{N'_C}$-orbit through $f'(\tilde y)$ has dimension $N'^2_C-h^0(C,\End V'_y)$, the differential $\dd f'_{\tilde y}$ has constant rank
\[
 \bigl(N'^2_C-h^0(C,\End V'_y)\bigr)+\bigl(h^0(C,\End V'_y)-1\bigr)\ =\ N'^2_C-1\ =\ \dim\widetilde Q'_{C,\cL'_C}
\]
on $\widetilde U$, so $f'$ is smooth and open. For any two nonempty open subsets $U_1,U_2\subseteq U$, irreducibility of $\widetilde Q'_{C,\cL'_C}$ gives $f'(\varpi'^{-1}(U_1))\cap f'(\varpi'^{-1}(U_2))\neq\emptyset$, hence points $z_1\in U_1(k)$ and $z_2\in U_2(k)$ with $V'_{z_1}\cong V'_{z_2}$ and therefore $V_{z_1}\cong V_{z_2}$. Since points of $\widetilde Q_{C,\cL_C}$ with isomorphic underlying bundles lie in one irreducible orbit $\mathcal O:=\GL_{N_C}\cdot z_1=\GL_{N_C}\cdot z_2$ of the connected group $\GL_{N_C}$ and $\GL_{N_C}$-invariance of $U$ gives $\mathcal O\subseteq U$, the nonempty open subsets $U_1\cap\mathcal O$ and $U_2\cap\mathcal O$ of $\mathcal O$ intersect, so $U$ and $\widetilde Q_{C,\cL_C}$ are irreducible.

Because $\GL_{N_C}$-equivariance of $\cV'$ gives $V'_{g\cdot y}\cong V'_y$ for all $g\in\GL_{N_C}(k)$ and $y\in U(k)$, $f'$ maps each $\GL_{N_C}$-orbit into a single $\GL_{N'_C}$-orbit. Since $f'(\widetilde U)$ is nonempty and open in irreducible $\widetilde Q'_{C,\cL'_C}$, it meets the dense open subscheme $\{h^0(C,\End V'_{y'})=g_0\}$; pulling back $\{h^0(C,\End V'_{y'})=g_0\}$ along $f'$ and descending along $\varpi'$ gives a nonempty $\GL_{N_C}$-invariant dense open subset $\{y\in U:h^0(C,\End V_y)=g_0\}$ of $\widetilde Q_{C,\cL_C}$. By upper semicontinuity and irreducibility of $\widetilde Q_{C,\cL_C}$, we have $h^0(C,\End V_y)\ge g_0$ everywhere on $\widetilde Q_{C,\cL_C}$, so
\[
 \bigl\{y\in\widetilde Q_{C,\cL_C}\ :\ h^0(C,\End V_y)=g_0\bigr\}\ =\ \bigl\{y\in\widetilde Q_{C,\cL_C}\ :\ h^0(C,\End V_y)\le g_0\bigr\}
\]
is open and dense in $\widetilde Q_{C,\cL_C}$. When $g_0\ge 2$, $\GL_{N'_C}$-invariance of $(\widetilde Q'_{C,\cL'_C})^{\mathrm{reg}}$ and $q'_C$ together with reducedness of $\GL_{N_C}\times\widetilde U$ implies that pulling back $(\widetilde Q'_{C,\cL'_C})^{\mathrm{reg}}$ and $q'_C$ along smooth $f'$ preserves complement codimension at least $2$ and descends along the principal $\GL_{N'_C}$-bundle $\varpi'$ to a $\GL_{N_C}$-invariant open subscheme $\widetilde Q_{C,\cL_C}^{\mathrm{reg}}\subseteq\{y\in\widetilde Q_{C,\cL_C}:h^0(C,\End V_y)=g_0\}$ and a $\GL_{N_C}$-invariant smooth morphism $q_C\colon\widetilde Q_{C,\cL_C}^{\mathrm{reg}}\to\mathbb P^{g_0-1}$. By Grauert's theorem and Lemma~\ref{lem:quot-smooth}, $\ker(\operatorname{tr}_{\cV})|_{\widetilde Q_{C,\cL_C}^{\mathrm{reg}}}$ is locally free of rank $g_0-1$ and canonically isomorphic to the quotient of $\cT_{\widetilde Q_{C,\cL_C}^{\mathrm{reg}}}$ by the $\mathfrak{gl}_{N_C}$-action subbundle, so $\dd q_C$ induces an isomorphism
\[
 \overline{\dd q_C}\colon\ \ker(\operatorname{tr}_{\cV})|_{\widetilde Q_{C,\cL_C}^{\mathrm{reg}}}\ \xrightarrow{\ \sim\ }\ q_C^*\cT_{\mathbb P^{g_0-1}}.
\]
Taking $U=\widetilde Q_{C,\cL_C}$ and $\cV'=\cV^\vee$ proves the dualization claim.
\end{proof}

To construct morphisms to $\mathbb P^{g_0-1}$, we pair universal bundles with flat test families via Knudsen--Mumford determinants. Let $S$ be a nonempty smooth $\GL_{N_C}$-scheme of finite type over $k$ carrying a $\GL_{N_C}$-equivariant locally free family $\cV'$ on $C\times S$ of rank $g_0 r'_0$ and fixed determinant of total degree $g_0 d'_0$ such that $T_y S\twoheadrightarrow\ker(\operatorname{tr}_{V'_y})$ has kernel spanned by $\mathfrak{gl}_{N_C}$, and put
\[
 \ker(\operatorname{tr}_{\cV'})\ :=\ \ker\Bigl(\operatorname{tr}_{\cV'}\colon R^1 p_{S*}\mathcal{E}nd(\cV')\ \longrightarrow\ R^1 p_{S*}\cO_{C\times S}\Bigr).
\]
Let $\mathcal U$ be a $J_{\mathrm{test}}$-flat family of torsion-free sheaves on $C$ of multirank $(r'_0,\dots,r'_0)$ and Euler characteristic $-d'_0$ over a reduced connected projective Gorenstein curve $J_{\mathrm{test}}$ with $\omega_{J_{\mathrm{test}}}\cong\cO_{J_{\mathrm{test}}}$ and $h^0(J_{\mathrm{test}},\cO_{J_{\mathrm{test}}})=h^1(J_{\mathrm{test}},\cO_{J_{\mathrm{test}}})=1$. Denote by $(\mathcal L_\Theta,\Theta)$ the inverse Knudsen--Mumford determinant of $Rp_{23*}(p_{12}^*\cV'\ot p_{13}^*\mathcal U)$ on $S\times J_{\mathrm{test}}$, and put $U_\Theta:=\{y\in S:\Theta_{V'_y}\neq 0\}$.

\begin{proposition}\label{prop:theta-map}
Assume $g_0\ge 2$. The fiber isomorphism class $\mathcal L_{\Theta,0}:=\mathcal L_\Theta|_{\{y\}\times J_{\mathrm{test}}}\in\Pic(J_{\mathrm{test}})$ is independent of $y\in S(k)$. If $\mathcal L_{\Theta,0}$ has nonnegative component degrees summing to $g_0$, then $|\mathcal L_{\Theta,0}|\cong\mathbb P^{g_0-1}$ and $\Theta$ defines a $\GL_{N_C}$-invariant morphism $q_C\colon U_\Theta\to|\mathcal L_{\Theta,0}|\cong\mathbb P^{g_0-1}$. Moreover,
\[
 S^{\mathrm{reg}}\ :=\ \bigl\{y\in U_\Theta\ :\ h^0(C,\End V'_y)=g_0\text{ and }\dd q_{C,y}\text{ is surjective}\bigr\}
\]
is open in $S$, and on $S^{\mathrm{reg}}$ the differential of $q_C$ induces an isomorphism
\[
 \overline{\dd q_C}\colon\ \ker(\operatorname{tr}_{\cV'})|_{S^{\mathrm{reg}}}\ \xrightarrow{\ \sim\ }\ q_C^*\cT_{\mathbb P^{g_0-1}}.
\]
\end{proposition}

\begin{proof}
For any locally free sheaf $E$ of rank $r'\ge 2$ on the $1$-dimensional projective curve $C$ and $m\gg 0$ such that $E\ot\mathcal A_C^{\ot m}$ is globally generated by a finite-dimensional subspace $W\subseteq H^0(C,E\ot\mathcal A_C^{\ot m})$, the zero incidence locus $\{([s],x)\in\mathbb P(W)\times C:s(x)=0\}$ fibers over $C$ with projective-space fibers of codimension $r'$ in $\mathbb P(W)$, hence has dimension $\dim\mathbb P(W)+1-r'<\dim\mathbb P(W)$ and misses a general section $s\in W$. Inducting on $r'$ filters $V'_y$ by invertible subquotients $L_1,\dots,L_{g_0 r'_0}$, and choosing global sections of $L_a\ot\mathcal A_C^{\ot m}$ and $\mathcal A_C^{\ot m}$ nonvanishing on $C_{\mathrm{sing}}$ and at one point of each component represents every $L_a$ by a Cartier divisor supported on $C^{\mathrm{reg}}$.

Because $\mathcal U$ is $J_{\mathrm{test}}$-flat with torsion-free fibers $\mathcal U_z$ of constant multirank $(r'_0,\dots,r'_0)$ and $\chi(C,\mathcal U_z)=-d'_0$ that are locally free on $C^{\mathrm{reg}}$, local freeness of $\cV'$ makes $Rp_{23*}(p_{12}^*\cV'\ot p_{13}^*\mathcal U)$ a perfect complex of Tor-amplitude $[0,1]$ on $S\times J_{\mathrm{test}}$, and
\[
 \Psi(E)\ :=\ \bigl(\det Rp_{2*}(p_1^*E\ot\mathcal U)\bigr)^{-1}\ \in\ \Pic(J_{\mathrm{test}})
\]
is multiplicative on locally free extensions on $C$. For any $p\in C^{\mathrm{reg}}(k)$ and $L\in\Pic(C)$, a local equation of $p$ is regular on every torsion-free fiber $\mathcal U_z$ and hence regular on the $J_{\mathrm{test}}$-flat sheaf $p_1^*L\ot\mathcal U$ with $J_{\mathrm{test}}$-flat quotient $(p_1^*L\ot\mathcal U)|_{\{p\}\times J_{\mathrm{test}}}\cong\mathcal U|_{\{p\}\times J_{\mathrm{test}}}$ of fiber rank $r'_0$ via $L\ot\kappa(p)\cong\kappa(p)$, giving $\chi(C,L\ot\mathcal U_z)-\chi(C,L(-p)\ot\mathcal U_z)=r'_0$ and
\[
 \Psi(L)\ot\Psi\bigl(L(-p)\bigr)^{-1}\ \cong\ \Psi(\cO_C)\ot\Psi\bigl(\cO_C(-p)\bigr)^{-1}.
\]
Inducting on divisor support for $L_a\cong\cO_C(D_a)$ with $D_a\in\mathrm{Div}(C^{\mathrm{reg}})$ gives
\[
 \chi(C,V'_y\ot\mathcal U_z)\ =\ \sum_{a=1}^{g_0 r'_0}(-d'_0+r'_0\deg_C L_a)\ =\ g_0 r'_0(-d'_0)+r'_0(g_0 d'_0)\ =\ 0,
\]
so $Rp_{23*}(p_{12}^*\cV'\ot p_{13}^*\mathcal U)$ has virtual rank $0$, and shows that $D\mapsto\Psi(\cO_C(D))\ot\Psi(\cO_C)^{-1}$ is a group homomorphism $\mathrm{Div}(C^{\mathrm{reg}})\to\Pic(J_{\mathrm{test}})$, yielding
\[
 \Psi(V'_y)\ \cong\ \Psi(\cO_C)^{\ot(g_0 r'_0-1)}\ot\Psi\Bigl(\cO_C\Bigl(\sum_{a=1}^{g_0 r'_0}D_a\Bigr)\Bigr)\ =\ \Psi(\cO_C)^{\ot(g_0 r'_0-1)}\ot\Psi(\det V'_y).
\]
Representing $Rp_{23*}(p_{12}^*\cV'\ot p_{13}^*\mathcal U)$ locally on $S\times J_{\mathrm{test}}$ by a two-term complex $\mathcal K^0\xrightarrow{\delta}\mathcal K^1$ of finite locally free sheaves of equal rank in degrees $0$ and $1$ commuting with base change, $\det(\delta)\in\mathcal Hom(\det\mathcal K^0,\det\mathcal K^1)$ glues via the Knudsen--Mumford isomorphisms \cite[Thm.~1]{KM} to the canonical global section $\Theta\in H^0(S\times J_{\mathrm{test}},\mathcal L_\Theta)$, which satisfies $\Theta(y,z)\neq 0$ if and only if $H^0(C,V'_y\ot\mathcal U_z)=H^1(C,V'_y\ot\mathcal U_z)=0$. Fixing $\det V'_y$ fixes the class $\mathcal L_{\Theta,0}=\Psi(V'_y)\in\Pic(J_{\mathrm{test}})$ for all $y\in S(k)$, and twisting $\mathcal U$ by an invertible sheaf $\mathcal N_1$ from $J_{\mathrm{test}}$ twists $\mathcal L_\Theta$ by $\mathcal N_1^{\ot 0}=\cO_{J_{\mathrm{test}}}$ \cite[Thm.~1]{KM}.

Since $S$ is reduced and $h^0(J_{\mathrm{test}},\mathcal L_\Theta|_{\{y\}\times J_{\mathrm{test}}}\ot\mathcal L_{\Theta,0}^{-1})=h^0(J_{\mathrm{test}},\cO_{J_{\mathrm{test}}})=1$ for all $y\in S(k)$, Grauert's base-change theorem shows that
\[
 \mathcal M_S\ :=\ p_{S*}\bigl(\mathcal L_\Theta\ot p_{J_{\mathrm{test}}}^*\mathcal L_{\Theta,0}^{-1}\bigr)
\]
is a $\GL_{N_C}$-equivariant invertible sheaf on $S$ and that $p_S^*\mathcal M_S\ot p_{J_{\mathrm{test}}}^*\mathcal L_{\Theta,0}\to\mathcal L_\Theta$ is an isomorphism on every closed fiber, hence an isomorphism on $S\times J_{\mathrm{test}}$ by Nakayama's lemma. Because $J_{\mathrm{test}}$ is reduced, connected, and Gorenstein with $\omega_{J_{\mathrm{test}}}\cong\cO_{J_{\mathrm{test}}}$ and $\mathcal L_{\Theta,0}$ has nonnegative component degrees summing to $g_0\ge 2$, any global section of $\mathcal L_{\Theta,0}^{-1}$ vanishes on every component where $\mathcal L_{\Theta,0}$ has positive degree, and pulling back to the smooth normalization of each adjacent degree-zero component shows that it vanishes successively whenever it vanishes at an intersection point, giving $H^1(J_{\mathrm{test}},\mathcal L_{\Theta,0})^\vee\cong H^0(J_{\mathrm{test}},\mathcal L_{\Theta,0}^{-1})=0$, $h^0(J_{\mathrm{test}},\mathcal L_{\Theta,0})=g_0$, and $|\mathcal L_{\Theta,0}|\cong\mathbb P^{g_0-1}$. Pushing $\Theta\in H^0(S\times J_{\mathrm{test}},\mathcal L_\Theta)$ forward along $p_S$ yields a $\GL_{N_C}$-equivariant map $\mathcal M_S^{-1}\to H^0(J_{\mathrm{test}},\mathcal L_{\Theta,0})\ot_k\cO_S$ nonvanishing precisely on $U_\Theta$, which defines the $\GL_{N_C}$-invariant morphism $q_C\colon U_\Theta\to|\mathcal L_{\Theta,0}|\cong\mathbb P^{g_0-1}$.

By $\GL_{N_C}$-invariance, $\dd q_{C,y}$ factors through $\ker(\operatorname{tr}_{V'_y})$ of dimension $h^0(C,\End V'_y)-1$, so $h^0(C,\End V'_y)\ge g_0$ on the open locus $\{y\in U_\Theta:\dd q_{C,y}\text{ is surjective}\}$; by upper semicontinuity, $h^0(C,\End V'_y)=g_0$ is open there, so $S^{\mathrm{reg}}$ is open in $S$. On smooth $S^{\mathrm{reg}}$, constancy of $h^1(C,\End V'_y)=h^0(C,\End V'_y)=g_0$ and Grauert's theorem make $\ker(\operatorname{tr}_{\cV'})|_{S^{\mathrm{reg}}}$ locally free of rank $g_0-1$ commuting with base change, and Nakayama's lemma identifies it via the relative Kodaira--Spencer map with $\cT_{S^{\mathrm{reg}}}/\im(\mathfrak{gl}_{N_C}\ot_k\cO_{S^{\mathrm{reg}}})$ and makes $\overline{\dd q_C}$ an isomorphism.
\end{proof}

When $C$ is rational as in Lemma~\ref{lem:config}(b) or~(c), $\mathcal Q:=\nu_*\cO_{\widetilde C}/\cO_C$ has length $n$. Write $\widetilde Q_{C,\cL_C}^{\mathrm{bal}}\subseteq\widetilde Q_{C,\cL_C}$ for the open balanced locus where $\nu_i^*V\cong\cO_{\mathbb P^1}(q_i+1)^{\oplus\bar d_i}\oplus\cO_{\mathbb P^1}(q_i)^{\oplus(r-\bar d_i)}$ for all $1\le i\le n$, and for each $1\le i_0\le n$ with $\bar d_{i_0}=0$ write $\mathcal H_{i_0}\subset\widetilde Q_{C,\cL_C}$ for the Barth stratum where $\nu_{i_0}^*V$ has splitting type $(q_{i_0}+1,q_{i_0},\dots,q_{i_0},q_{i_0}-1)$ and $\nu_i^*V$ is balanced for all $i\neq i_0$. In case~(b), fix smooth points $x_i\in C_i^{\mathrm{reg}}(k)$ and let $\lambda_0\in k^\times$ be the holonomy parameter of $\cL_C\ot\cO_C(-\sum_{i=1}^n d_i x_i)$ in $\Pic^{\mathbf 0}(C)\cong\mathbb G_m$. In case~(c), the formal models of Lemma~\ref{lem:config}(c) contain $x^2-y$ and $y$ for $n=2$ and $x^2-xy$, $y^2-xy$, and $xy$ for $n=3$, so the conductor is $\mathfrak c=\nu_*\mathfrak m_{\nu^{-1}(p_0)}^2$. Since second-order terms in any branch coordinate vanish modulo $\mathfrak c$, fixing smooth points $\infty_i\in C_i^{\mathrm{reg}}(k)$ and linearly scaling the global affine coordinates $t_i$ on $\widetilde C_i\setminus\{\infty_i\}\cong\mathbb A^1$ vanishing at $\tilde p_{0,i}$ identifies $A:=\cO_C/\mathfrak c$ inside
\[
 \widetilde A\ :=\ (\nu_*\cO_{\widetilde C})/\mathfrak c\ =\ \prod_{i=1}^n k[t_i]/(t_i^2)
\]
as the subalgebra of $1$-jet tuples $(a_i+b_i t_i)_{i=1}^n$ satisfying $b_1=0$ when $n=1$, $a_1=a_2$ and $b_1=b_2$ when $n=2$, and $a_1=a_2=a_3$ and $b_3=b_1+b_2$ when $n=3$. Let $\tau_0\in k$ be the $1$-jet parameter of $\cL_C\ot\cO_C(-\sum_{i=1}^n d_i\infty_i)$ in $\Pic^{\mathbf 0}(C)\cong\mathbb G_a$, and put
\[
 \mathfrak{sl}_{r,\tau_0}\ :=\ \bigl\{X\in\mathfrak{gl}_r\ :\ \Tr(X)=\tau_0\bigr\}\ \cong\ \mathbb A^{r^2-1}.
\]

\begin{proposition}\label{prop:shatz}
Assume $C$ lies in case~{\rm(b)} or~{\rm(c)} of Lemma~\ref{lem:config}. Then $\widetilde Q_{C,\cL_C}^{\mathrm{bal}}$, $\widetilde Q_{C,\cL_C}$, and each Barth stratum $\mathcal H_{i_0}$ with $\bar d_{i_0}=0$ are irreducible, each such $\mathcal H_{i_0}$ has codimension $1$ in $\widetilde Q_{C,\cL_C}$, and the complement of $\widetilde Q_{C,\cL_C}^{\mathrm{bal}}\cup\bigcup_{\bar d_{i_0}=0}\mathcal H_{i_0}$ in $\widetilde Q_{C,\cL_C}$ has codimension at least $2$.
\end{proposition}

\begin{proof}
Global generation of $V\ot\mathcal A_C$ bounds the summand degrees of $\nu_i^*V$ below by $-\deg_{C_i}\mathcal A_C$ and partitions $\widetilde Q_{C,\cL_C}$ into finitely many locally closed reduced Shatz strata $S_{\underline b}$ \cite{Sha} indexed by tuples $\underline b=(\mathbf b_1,\dots,\mathbf b_n)$ of splitting types $\mathbf b_i=(b_{i,1}\ge\cdots\ge b_{i,r})$ on $\widetilde C_i$ with $\sum_{a=1}^r b_{i,a}=d_i$. From
\[
 0\ \longrightarrow\ \End V\ \longrightarrow\ \nu_*\End(\nu^*V)\ \longrightarrow\ \mathcal Q\ot_{\cO_C}\End V\ \longrightarrow\ 0
\]
and $H^1(\widetilde C_i,\cO_{\widetilde C_i})=0$, a local rank-one idempotent $E_{11}$ at $C_{\mathrm{sing}}$ has trace $1$ in every characteristic and spans $H^1(C,\cO_C)$ under the connecting map, so $\nu^*$ maps $\ker(\operatorname{tr}_V)$ surjectively onto $\bigoplus_{i=1}^n H^1(\widetilde C_i,\End(\nu_i^*V))$. On each $\widetilde C_i\cong\mathbb P^1$, the Harder--Narasimhan filtration-preserving subbundle $\mathcal P_i\subseteq\End(\nu_i^*V)$ satisfies $H^1(\mathbb P^1,\mathcal P_i)=0$. Because $S_{\underline b}$ is reduced of constant splitting type, $(\nu_i\times\mathrm{id})^*\cV|_{\widetilde C_i\times S_{\underline b}}$ carries a relative Harder--Narasimhan filtration \cite{Sha}, so first-order deformations along $T_y S_{\underline b}$ at $y\in S_{\underline b}^{\mathrm{reg}}$ factor on $\widetilde C_i$ through $H^1(\mathbb P^1,\mathcal P_i)=0$ and $T_y S_{\underline b}$ maps into $\ker(\nu^*\colon\ker(\operatorname{tr}_{V_y})\to\bigoplus_{i=1}^n H^1(\widetilde C_i,\End(\nu_i^*V_y)))$, giving
\[
 \dim_k T_y\widetilde Q_{C,\cL_C}-\dim_k T_y S_{\underline b}\ \ge\ \sum_{i=1}^n h^1\bigl(\widetilde C_i,\End(\nu_i^*V_y)\bigr)\ =\ \sum_{i=1}^n\sum_{b_{i,a}-b_{i,c}\ge 2}(b_{i,a}-b_{i,c}-1)
\]
at every $y\in S_{\underline b}^{\mathrm{reg}}$. This lower bound is $0$ on $\widetilde Q_{C,\cL_C}^{\mathrm{bal}}$, $1$ on $\mathcal H_{i_0}$ when $\bar d_{i_0}=0$, and at least $2$ on all other strata.

By the proof of Lemma~\ref{lem:quot-smooth}, any bundle $V$ on $C$ with splitting types $\underline b$ in $\widetilde Q_{C,\cL_C}^{\mathrm{bal}}$ or $\mathcal H_{i_0}$ satisfies $H^1(C,V\ot\mathcal A_C)=0$ and global generation of $V\ot\mathcal A_C$. Set $V_i:=\bigoplus_{a=1}^r\cO_{\mathbb P^1}(b_{i,a}x_i)$ in case~(b) and $V_i:=\bigoplus_{a=1}^r\cO_{\mathbb P^1}(b_{i,a}\infty_i)$ in case~(c). Since $\mathfrak c$ equals $\nu_*\mathfrak m_{\nu^{-1}(C_{\mathrm{sing}})}$ in case~(b) and $\nu_*\mathfrak m_{\nu^{-1}(p_0)}^2$ in case~(c), patching the $V_i$ along $\mathfrak c$ is parametrized by $\GL_r(\widetilde A)/\GL_r(A)$. In case~(b), right-multiplying inside $\GL_r(\widetilde A)=\prod_{i=1}^n(\GL_r\times\GL_r)$ by $\GL_r(A)=\GL_r^n$ uniquely normalizes each node pair to $(M_i,I_r)$ with $M_i\in\GL_r$, and under $\bigwedge^r V_i\cong\cO_{\mathbb P^1}(d_i x_i)$ fixing the determinant $\cL_C$ cuts out the smooth connected variety
\[
 G_{\mathrm{glue}}\ :=\ \Bigl\{(M_1,\dots,M_n)\in\GL_r^n\ :\ \prod_{i=1}^n\det(M_i)=\lambda_0\Bigr\}\ \cong\ \GL_r^{n-1}\times\SL_r
\]
of dimension $n r^2-1$. In case~(c), right-multiplying $(h_i(0)(I_r+Y_i t_i))_{i=1}^n\in\GL_r(\widetilde A)$ by the unique element $((I_r+Z_i t_i)h_1(0)^{-1})_{i=1}^n\in\GL_r(A)$ with $Z_1:=0$ for $n=1$, $(Z_1,Z_2):=(-Y_1,-Y_1)$ for $n=2$, and $(Z_1,Z_2,Z_3):=(-Y_1,-Y_2,-(Y_1+Y_2))$ for $n=3$ normalizes every coset representative uniquely to $g_1(t_1)=I_r$ for $n\ge 2$, $g_2(t_2)=G_2$ for $n=3$, and $g_n(t_n)=G_n(I_r+X t_n)$ with $G_1:=I_r$ when $n=1$; scaling the canonical trivialization of $\bigwedge^r V_i\cong\cO_{\mathbb P^1}(d_i\infty_i)$ on each $\widetilde C_i$ by the global unit $\det(G_i)^{-1}\in k^\times$ absorbs the $0$-jet factors $\det(G_i)$ and identifies the $1$-jet parameter of $\det V_g$ with $\Tr(X)$, cutting out
\[
 G_{\mathrm{glue}}\ :=\ \GL_r^{n-1}\times\mathfrak{sl}_{r,\tau_0}
\]
of dimension $n r^2-1$. Let $\cV_{\mathrm{glue}}$ on $C\times G_{\mathrm{glue}}$ be the fiber product of $(\nu\times\mathrm{id}_{G_{\mathrm{glue}}})_*(\bigoplus_{i=1}^n p_1^*V_i)$ with $(A\ot_k\cO_{G_{\mathrm{glue}}})^r$ over $(\widetilde A\ot_k\cO_{G_{\mathrm{glue}}})^r$. At each $(p,g)\in C_{\mathrm{sing}}\times G_{\mathrm{glue}}$, every maximal ideal of the finite semilocal $\cO_{C\times G_{\mathrm{glue}},(p,g)}$-algebra $\widetilde R:=((\nu\times\mathrm{id}_{G_{\mathrm{glue}}})_*\cO_{\widetilde C\times G_{\mathrm{glue}}})_{(p,g)}$ contains $\mathfrak c\widetilde R$, so $\mathfrak c\widetilde R$ lies in the Jacobson radical of $\widetilde R$; lifting the universal element of $\GL_r(\widetilde R/\mathfrak c\widetilde R)$ therefore yields a matrix in $\GL_r(\widetilde R)$ that, via $\mathfrak c\widetilde R=\mathfrak c\cO_{C\times G_{\mathrm{glue}},(p,g)}$, trivializes $(\cV_{\mathrm{glue}})_{(p,g)}\cong\cO_{C\times G_{\mathrm{glue}},(p,g)}^{\oplus r}$ and induces $(\nu\times\mathrm{id}_{G_{\mathrm{glue}}})^*\cV_{\mathrm{glue}}\xrightarrow{\sim}\bigoplus_{i=1}^n p_1^*V_i$. Flatness of $(\widetilde A\ot_k\cO_{G_{\mathrm{glue}}})^r$ over $G_{\mathrm{glue}}$ also ensures that $\cV_{\mathrm{glue}}$ is locally free of rank $r$ and commutes with base change to every point of $G_{\mathrm{glue}}$.

Each $\Phi_i\in\Aut_{\mathbb P^1}(V_i)$ has constant determinant $c_i:=\det\Phi_i\in k^\times$, so $\prod_{i=1}^n(c_{i+1}c_i^{-1})=1$ in case~(b) and $\det\Phi_i(t_i)=c_i$ has zero $1$-jet derivative in case~(c). Through its ambient action on $\bigoplus_{i=1}^n p_1^*V_i$, the group $\mathcal G_{\underline b}:=\prod_{i=1}^n\Aut_{\mathbb P^1}(V_i)$ acts by left multiplication on $\GL_r(\widetilde A)/\GL_r(A)$, preserves $G_{\mathrm{glue}}$, and maps $V_g$ isomorphically onto $V_{\Phi\cdot g}$, lifting to an action of $\mathcal G_{\underline b}$ on the smooth $\GL_{N_C}$-frame bundle $\widetilde F\to G_{\mathrm{glue}}$ of $p_{2*}(\cV_{\mathrm{glue}}\ot p_1^*\mathcal A_C)$ of dimension $N_C^2+n r^2-1$. Via $\nu^*V_g\xrightarrow{\sim}\bigoplus_{i=1}^n V_i$, any isomorphism $V_g\xrightarrow{\sim}V_{g'}$ pulls back to a unique element of $\mathcal G_{\underline b}(k)$ taking $g$ to $g'$, while the stabilizer $\Aut_C(V_g)\subseteq\mathcal G_{\underline b}(k)$ acts freely on frames $k^{N_C}\xrightarrow{\sim}H^0(C,V_g\ot\mathcal A_C)$ by global generation of $V_g\ot\mathcal A_C$. Together with $H^1(C,V_g\ot\mathcal A_C)=0$, this implies that the classifying morphism of $\cV_{\mathrm{glue}}$ factors through $\widetilde F\to S_{\underline b}$ onto the reduced stratum $S_{\underline b}\subseteq\widetilde Q_{C,\cL_C}$ and is surjective on $k$-points, with the reduced locus of each closed fiber isomorphic to a single free $\mathcal G_{\underline b}$-orbit; on the balanced stratum, $H^1(\mathbb P^1,\End V_i)=0$ makes $T_g G_{\mathrm{glue}}\to\ker(\operatorname{tr}_{V_g})$ surjective, so $\widetilde F\to\widetilde Q_{C,\cL_C}^{\mathrm{bal}}$ is smooth and open. Since $\dim\Aut_{\mathbb P^1}(V_i)=r^2+h^1(\mathbb P^1,\End V_i)$ by Riemann--Roch, the fiber dimension theorem on irreducible $\widetilde F$ shows that $S_{\underline b}$ is nonempty and irreducible of dimension
\[
 \dim S_{\underline b}\ =\ (N_C^2+n r^2-1)-\sum_{i=1}^n\bigl(r^2+h^1(\mathbb P^1,\End V_i)\bigr)\ =\ (N_C^2-1)-\sum_{i=1}^n h^1(\mathbb P^1,\End V_i),
\]
so $\widetilde Q_{C,\cL_C}^{\mathrm{bal}}$ and each $\mathcal H_{i_0}$ are irreducible of dimensions $N_C^2-1$ and $N_C^2-2$. Since $\widetilde Q_{C,\cL_C}$ has pure dimension $N_C^2-1$ by Lemma~\ref{lem:quot-smooth} and all remaining strata have dimension at most $N_C^2-3$, $\widetilde Q_{C,\cL_C}^{\mathrm{bal}}$ is dense in every component of $\widetilde Q_{C,\cL_C}$, making $\widetilde Q_{C,\cL_C}$ irreducible.
\end{proof}

\section{Euclidean reduction and elliptic curves}\label{sec:reduction}

Throughout this section, assume either that $n=1$ in any of cases~(a), (b), and~(c), or that $C$ lies in case~(c) with $n\in\{2,3\}$, and set $W_0:=\widetilde Q_{C,\cL_C}$ when $n=1$ and $W_0:=\widetilde Q_{C,\cL_C}^{\mathrm{bal}}$ when $n\in\{2,3\}$ in case~(c). In case~(c), normalizing $1$-jet gluings of $\bigoplus_{a=1}^r\cO_{\mathbb P^1}(b_{i,a}\infty_i)$ along $\mathfrak c$ modulo $\GL_r(A)$ sets $g_1(t_1)=I_r$ when $n\ge 2$, $g_2(t_2)=G_2$ when $n=3$, and $g_n(t_n)=G_n(I_r+X t_n)$ with $G_1=I_r$ for $n=1$, $G_i\in\GL_r(k)$ for $i\ge 2$, and $X\in\mathfrak{sl}_{r,\tau_0}(k)$, so component sections $(s_i(t_i))_{i=1}^n$ glue along $\mathfrak c$ if and only if
\[
 \bigl(g_i(t_i)^{-1}s_i(t_i)\bmod t_i^2\bigr)_{i=1}^n\ \in\ A^r.
\]

\begin{lemma}\label{lem:bilinear-rank}
\leavevmode\makeatletter\@beginparpenalty=10000\makeatother
\begin{enumerate}
\item[\rm(i)] Let $\Phi\colon A_1\times A_2\to W$ be a $k$-bilinear map of nonzero finite-dimensional $k$-vector spaces such that $\Phi(a_1,a_2)\neq 0$ for all nonzero $a_1\in A_1$ and $a_2\in A_2$. Then $\dim_k\operatorname{span}(\im\Phi)\ge\dim_k A_1+\dim_k A_2-1$.
\item[\rm(ii)] Suppose $0\le d_i\le r-1$ for all $1\le i\le n$, and fix $y\in W_0$ and $x\in C(k)$. Then neither of the Serre--Petri pairings
\begin{gather*}
 H^0(C,V_y)\ot_k H^0(C,V_y^\vee)\ \longrightarrow\ H^0(C,\End V_y)/(k\cdot\mathrm{id}_{V_y}),\\
 H^0(C,V_y\ot\mathcal I_x)\ot_k\Hom_C(\mathcal I_x,V_y^\vee)\ \longrightarrow\ H^0(C,\End V_y)/(k\cdot\mathrm{id}_{V_y})
\end{gather*}
induced respectively by tensor product and by $s\ot\varphi\mapsto H^0(\mathrm{id}_{V_y}\ot\varphi)(s)$ has a nonzero decomposable tensor in its kernel.
\end{enumerate}
\end{lemma}

\begin{proof}
For~(i), let $L:=\operatorname{span}(\im\Phi)\subseteq W$ and let $\bar\Phi\colon A_1\ot_k A_2\twoheadrightarrow L$ be the induced linear map. Its kernel $K:=\ker\bar\Phi$ has codimension $\dim_k L$ in $A_1\ot_k A_2$ and meets the cone of decomposable tensors only at $0$. In $\mathbb P(A_1\ot_k A_2)$, the Segre variety $\mathbb P(A_1)\times\mathbb P(A_2)$ has dimension $\dim_k A_1+\dim_k A_2-2$ and meets every linear subspace of codimension at most $\dim_k A_1+\dim_k A_2-2$ over $k$ by the projective dimension theorem, so $\dim_k L\ge\dim_k A_1+\dim_k A_2-1$.

For~(ii), the image in $H^0(C,\End V_y)$ of any decomposable tensor $s\ot\varphi$ in either pairing restricts on $C\setminus\{x\}$ to $s|_{C\setminus\{x\}}\ot\varphi|_{C\setminus\{x\}}$ of generic rank at most $1<r$ on every component, hence cannot be a nonzero scalar multiple of $\mathrm{id}_{V_y}$; it therefore suffices to check that $s\ot\varphi\neq 0$ on $C\setminus\{x\}$ whenever $s\neq 0$ and $\varphi\neq 0$. When $n=1$, $C$ is integral, and torsion-freeness of $V_y$, $V_y^\vee$, $V_y\ot\mathcal I_x$, and $\mathcal I_x$ implies that $s$ and $\varphi$ are nonzero at the generic point of $C$. When $n\in\{2,3\}$ in case~(c) and $y\in\widetilde Q_{C,\cL_C}^{\mathrm{bal}}$, we have $\nu_i^*V_y^\vee\cong\cO_{\mathbb P^1}(-1)^{\oplus d_i}\oplus\cO_{\mathbb P^1}^{\oplus(r-d_i)}$, so
\[
 H^0\bigl(\widetilde C_i,(\nu_i^*V_y^\vee)(-\tilde p_{0,i})\bigr)\ =\ 0,\qquad
 H^0\bigl(\widetilde C_i,(\nu_i^*V_y^\vee)(-2\tilde p_{0,i}+\tilde x)\bigr)\ =\ 0
\]
for all $1\le i\le n$ and $\tilde x\in\widetilde C_i$. In $\prod_{i=1}^n k(\!(t_i)\!)$, testing $h\cdot\mathfrak m_{C,p_0}\subseteq\widehat\cO_{C,p_0}$ against $\widehat{\mathfrak c}=\prod_{i=1}^n t_i^2 k[\![t_i]\!]\subset\mathfrak m_{C,p_0}$ and the $1$-jet generators $(t_1,t_2)$ for $n=2$ or $(t_1,0,t_3),(0,t_2,t_3)$ for $n=3$ gives
\[
 (\widehat\cO_{C,p_0}:\mathfrak m_{C,p_0})\ =\ \Bigl\{(h_1,\dots,h_n)\in\prod_{i=1}^n k[\![t_i]\!]\ :\ h_1(0)=\cdots=h_n(0)\Bigr\},
\]
so trivializing $V_y^\vee$ over $\cO_{C,p_0}$ shows that even for $x=p_0$ every $\varphi\in\Hom_C(\mathcal I_{p_0},V_y^\vee)$ pulls back to regular branch sections $\varphi_j\in H^0(\widetilde C_j,\nu_j^*V_y^\vee)$ whose $0$-jets match in $V_y^\vee|_{p_0}$, while $0$-jet and $1$-jet matching places any element of $\widehat\cO_{C,p_0}$ vanishing on all branches $j\neq i_0$ inside $t_{i_0}^2 k[\![t_{i_0}]\!]$. If $\varphi$ in $H^0(C,V_y^\vee)$ or $\Hom_C(\mathcal I_x,V_y^\vee)$ vanishes identically on some component $C_m$, matching of $0$-jets at $p_0$ gives $\varphi_j(0)=0$ for all $1\le j\le n$, so $H^0(\widetilde C_j,(\nu_j^*V_y^\vee)(-\tilde p_{0,j}))=0$ forces $\varphi_j\equiv 0$ on every component $C_j$ not containing $x$ as a smooth point; if $x\in C_{i_0}^{\mathrm{reg}}$, then $\varphi_j\equiv 0$ for all $j\neq i_0$ implies that $\varphi_{i_0}$ vanishes to order $2$ at $\tilde p_{0,i_0}$, and $H^0(\widetilde C_{i_0},(\nu_{i_0}^*V_y^\vee)(-2\tilde p_{0,i_0}+\tilde x))=0$ gives $\varphi_{i_0}\equiv 0$ as well. Hence no nonzero $\varphi$ vanishes identically on any component, and $s\ot\varphi\neq 0$ on any component where $s$ is nonzero.
\end{proof}

\begin{proposition}\label{prop:euclid-step}
Assume either that $n=1$, or that $C$ lies in case~{\rm(c)} with $n\in\{2,3\}$. Whenever $r>g_0$, Theorem~\ref{thm:main} for $(r,\cL_C)$ reduces to Theorem~\ref{thm:main} for a pair $(r',\cL'_C)$ with $1\le r'<r$ and $\gcd(r',\deg_C\cL'_C)=g_0$. In particular, Theorem~\ref{thm:main} holds when $g_0=1$, and reduces to $r=g_0\ge 2$ when $g_0\ge 2$.
\end{proposition}

\begin{proof}
Since $r>g_0=\gcd(r,d_C)$, we have $r\nmid S:=\sum_{i=1}^n\bar d_i$, so $0<S<n r\le 3r$ and $S\notin\{r,2r\}$. By Lemma~\ref{lem:twist-dual}(i), twisting at smooth points replaces $d_i$ by $\bar d_i\in\{0,\dots,r-1\}$. For $n=1$, $0<\chi:=d_1<r$. For $n\in\{2,3\}$, let $m_+\in\{1,2,3\}$ be the number of positive entries among $\bar d_1,\dots,\bar d_n$; applying Lemma~\ref{lem:twist-dual} to replace $\cV$ by $\cV^\vee$ twisted by $+r$ on the $m_+$ positive components whenever $m_+=2$ with $r<S<2r$ or $m_+=3$ with $2r<S<3r$, we obtain $0\le d_i\le r-1$ for all $i$ together with either $0<\chi:=\sum_{i=1}^n d_i<r$, or $n=3$ with $1\le d_1,d_2,d_3\le r-1$ and $r<\chi<2r$.

On the open locus $\{y\in\widetilde Q_{C,\cL_C}:H^1(C,V_y)=0\}$, Grauert's theorem makes $\pi_{C*}\cV$ locally free of rank $\chi$ commuting with base change, and properness of $\pi_C$ makes
\[
 U_{\mathrm{step}}\ :=\ \bigl\{y\in\widetilde Q_{C,\cL_C}\ :\ H^1(C,V_y)=0\text{ and }\rk_k\mathrm{ev}_{V_y}(x)=\min(\chi,r)\text{ for all }x\in C(k)\bigr\}
\]
a $\GL_{N_C}$-invariant open subscheme. On $C\times U_{\mathrm{step}}$, $\mathrm{ev}\colon\pi_C^*\pi_{C*}\cV\to\cV$ has constant fiber rank $\min(\chi,r)$, so Nakayama's lemma makes $\cV^{(1)}:=\coker(\mathrm{ev})$ locally free of rank $r':=r-\chi$ when $0<\chi<r$, and $\cV^{(1)}:=\ker(\mathrm{ev})$ locally free of rank $r':=\chi-r$ when $r<\chi<2r$, giving a $\GL_{N_C}$-equivariant family of rank $1\le r'<r$ and determinant $\cL_C^{\pm 1}$ with $\gcd(r',\deg_C\cL_C^{\pm 1})=g_0$. For $y\in U_{\mathrm{step}}$, $H^1(C,V_y)=0$ implies $H^0(C,V_y^\vee)=\Hom_C(V_y,\cO_C)=0$. When $0<\chi<r$, the exact sequence
\[
 0\ \longrightarrow\ H^0(C,V_y)\ot\cO_C\ \xrightarrow{\ \mathrm{ev}\ }\ V_y\ \longrightarrow\ V^{(1)}_y\ \longrightarrow\ 0
\]
yields $H^1(C,V^{(1)}_y)=0$ and $h^0(C,V^{(1)}_y)=\chi$; applying $\Hom_C(-,\cO_C)$ then gives the vanishing $\Hom_C(V^{(1)}_y,\cO_C)=0$ and induces an isomorphism
\[
 H^0(C,V_y)^\vee\ \xrightarrow{\ \sim\ }\ \Ext^1_C(V^{(1)}_y,\cO_C)\ \cong\ H^0(C,V^{(1)}_y)^\vee
\]
between spaces of equal dimension $\chi$, making $V_y$ the universal extension of $V^{(1)}_y$. When $r<\chi<2r$,
\[
 0\ \longrightarrow\ V^{(1)}_y\ \longrightarrow\ H^0(C,V_y)\ot\cO_C\ \xrightarrow{\ \mathrm{ev}\ }\ V_y\ \longrightarrow\ 0
\]
gives $H^0(C,V^{(1)}_y)=0$, so Serre duality and Riemann--Roch give $H^1(C,(V^{(1)}_y)^\vee)=0$ and $h^0(C,(V^{(1)}_y)^\vee)=\chi$; dualizing with $H^0(C,V_y^\vee)=0$ maps $H^0(C,V_y)^\vee$ isomorphically onto $H^0(C,(V^{(1)}_y)^\vee)$ and recovers $V_y\cong\ker(\mathrm{ev}_{(V^{(1)}_y)^\vee})^\vee$.

Let $\Lambda$ be any Artin local $k$-algebra with residue field $k$ and put $C_\Lambda:=C\times\Spec\Lambda$. When $0<\chi<r$, representing $R\Gamma(C_\Lambda,\mathcal W_\Lambda^\vee)$ for any locally free deformation $\mathcal W_\Lambda$ of $V^{(1)}_y$ by a two-term complex $K^0\to K^1$ of finite free $\Lambda$-modules and using $H^0(C,(V^{(1)}_y)^\vee)=0$ makes $K^0\to K^1$ a split injection by Nakayama's lemma on its transpose, so $\Ext^1_{C_\Lambda}(\mathcal W_\Lambda,\cO_{C_\Lambda})=H^1(C_\Lambda,\mathcal W_\Lambda^\vee)$ is free of rank $\chi$ over $\Lambda$ commuting with $\Lambda\to k$ and constructs the universal extension of $\mathcal W_\Lambda$. Conversely, still for $0<\chi<r$, for any locally free deformation $\cV_\Lambda$ of $V_y$, vanishing of $H^1(C,V_y)$ and $\Hom_C(V_y,\cO_C)$ gives $\Hom_{C_\Lambda}(\cV_\Lambda,\cO_{C_\Lambda})=0$, makes $H^0(C_\Lambda,\cV_\Lambda)$ free of rank $\chi$ commuting with $\Lambda\to k$, and makes $H^0(C_\Lambda,\cV_\Lambda)^\vee\to\Ext^1_{C_\Lambda}(\cV^{(1)}_\Lambda,\cO_{C_\Lambda})$ an isomorphism by Nakayama's lemma, recovering $\cV_\Lambda$ uniquely as the universal extension of $\cV^{(1)}_\Lambda$. Similarly, when $r<\chi<2r$, $H^1(C,V_y)=0$ and Nakayama's lemma keep $\mathrm{ev}_{\cV_\Lambda}$ surjective on $C_\Lambda$ with locally free kernel $\cV^{(1)}_\Lambda$, while $H^0(C,V_y^\vee)=0$ and $H^1(C,(V^{(1)}_y)^\vee)=0$ make $H^0(C_\Lambda,(\cV^{(1)}_\Lambda)^\vee)$ free of rank $\chi$ over $\Lambda$ commuting with $\Lambda\to k$ and make $H^0(C_\Lambda,\cV_\Lambda)^\vee\to H^0(C_\Lambda,(\cV^{(1)}_\Lambda)^\vee)$ an isomorphism, recovering $\cV_\Lambda\cong\ker(\mathrm{ev}_{(\cV^{(1)}_\Lambda)^\vee})^\vee$ as the inverse to dual kernel evaluation on deformations of $V^{(1)}_y$. By functoriality, these mutually inverse constructions recover $V_y$ uniquely up to isomorphism from $V^{(1)}_y$ over $k$ with $\End_C(V_y)\xrightarrow{\sim}\End_C(V^{(1)}_y)$, and over $R:=k[\varepsilon]/(\varepsilon^2)$ and $R\times_k R\to R$ they induce a $k$-linear isomorphism $H^1(C,\End V_y)\xrightarrow{\sim}H^1(C,\End V^{(1)}_y)$ compatible with the Kodaira--Spencer maps; since $\det(\cV^{(1)}_\varepsilon)\cong\det(\cV_\varepsilon)^{\pm 1}$ on $C_R$, this isomorphism satisfies $\operatorname{tr}_{V^{(1)}_y}=\pm\operatorname{tr}_{V_y}$ in every characteristic and restricts to $\ker(\operatorname{tr}_{V_y})\xrightarrow{\sim}\ker(\operatorname{tr}_{V^{(1)}_y})$.

For every $x\in C(k)$, local freeness of $V_y$ keeps $0\to V_y\ot\mathcal I_x\to V_y\to V_y\ot\kappa(x)\to 0$ exact. Set $\Sigma_1:=\{y\in W_0:H^1(C,V_y)\neq 0\}$; on $W_0\setminus\Sigma_1$, vanishing of $H^1(C,V_y)$ and Grothendieck--Serre duality give
\[
 \ker\bigl(\mathrm{ev}_{V_y}(x)\bigr)\ =\ H^0(C,V_y\ot\mathcal I_x),\qquad \coker\bigl(\mathrm{ev}_{V_y}(x)\bigr)^\vee\ \cong\ H^1(C,V_y\ot\mathcal I_x)^\vee\ \cong\ \Hom_C(\mathcal I_x,V_y^\vee).
\]
Partition $\Sigma_1$ into finitely many locally closed reduced strata $\Sigma_{1,k_1}:=\{y\in W_0:h^1(C,V_y)=k_1\}$ for $k_1\ge 1$, and partition $\{(x,y)\in C\times(W_0\setminus\Sigma_1):\rk_k\mathrm{ev}_{V_y}(x)<\min(\chi,r)\}$ into locally closed reduced fixed-rank strata $\widetilde\Sigma_{2,\rho}$ for $0\le\rho<\min(\chi,r)$ with reduced fibers $\Sigma_{2,x,\rho}:=((\widetilde\Sigma_{2,\rho})_x)_{\mathrm{red}}$ over $x\in C(k)$. Choose sections of a high power of $\mathcal A_C$, the first vanishing at $x$ and nonvanishing at the generic point of every component of $C$ to define $U_1$, and the second nonvanishing on $C\setminus U_1$ to define $U_0$, yielding an affine open cover $C=U_0\cup U_1$ with $x\in U_0\setminus U_1$, affine overlap $U_{01}:=U_0\cap U_1$, and $\mathcal I_x|_{U_{01}}=\cO_{U_{01}}$.

On the reduced stratum $\Sigma_{1,k_1}$, constancy of $h^1(C,V_y)=k_1$ and $h^0(C,V_y)=\chi+k_1$ makes $\pi_{C*}\cV|_{\Sigma_{1,k_1}}$ locally free of rank $\chi+k_1$ commuting with base change by Grauert's theorem; on the reduced stratum $\Sigma_{2,x,\rho}\subseteq W_0\setminus\Sigma_1$, $H^1(C,V_y)=0$ makes $\pi_{C*}\cV$ locally free of rank $\chi$ commuting with base change, and constant rank $\rho$ of $\mathrm{ev}(x)\colon(\pi_{C*}\cV)|_{\Sigma_{2,x,\rho}}\to\cV|_{\{x\}\times\Sigma_{2,x,\rho}}$ makes its kernel locally free of rank $\chi-\rho$ commuting with base change. For any tangent vector $\dot y$ at $y\in\Sigma_{1,k_1}^{\mathrm{reg}}$ or $y\in\Sigma_{2,x,\rho}^{\mathrm{reg}}$ whose Kodaira--Spencer class $\kappa(\dot y)\in\ker(\operatorname{tr}_{V_y})\subseteq H^1(C,\End V_y)$ is represented by $\xi_{01}\in\Gamma(U_{01},\End V_y)$, the first-order deformation $\cV_\varepsilon$ over $R=k[\varepsilon]/(\varepsilon^2)$ and $\cV_\varepsilon\ot\mathcal I_x$ both glue along $U_{01}$ via $\mathrm{id}+\varepsilon\xi_{01}$, and flatness of $\cV_\varepsilon$ over $\cO_C$ identifies $\ker(\mathrm{ev}(x)_R)=H^0(C_R,\cV_\varepsilon\ot\mathcal I_x)$. Lifting any section $s=(s_0,s_1)$ in $H^0(C,V_y)$ or $H^0(C,V_y\ot\mathcal I_x)$ over $R$ to $(s_0+\varepsilon\tilde s_0,s_1+\varepsilon\tilde s_1)$ gives
\[
 \xi_{01}\bigl(s_0|_{U_{01}}\bigr)\ =\ \tilde s_1|_{U_{01}}-\tilde s_0|_{U_{01}},
\]
so the \v Cech $1$-cocycle $\xi_{01}(s_0|_{U_{01}})$ vanishes in $H^1(C,V_y)$ on $\Sigma_{1,k_1}^{\mathrm{reg}}$ and in $H^1(C,V_y\ot\mathcal I_x)$ on $\Sigma_{2,x,\rho}^{\mathrm{reg}}$. Pairing with $H^0(C,V_y^\vee)\cong H^1(C,V_y)^\vee$ and $\Hom_C(\mathcal I_x,V_y^\vee)\cong H^1(C,V_y\ot\mathcal I_x)^\vee$ shows that $T_y\Sigma_{1,k_1}$ and $T_y\Sigma_{2,x,\rho}$ annihilate the images of the two Serre--Petri pairings composed with the transpose of $T_y\widetilde Q_{C,\cL_C}\twoheadrightarrow\ker(\operatorname{tr}_{V_y})\cong(H^0(C,\End V_y)/(k\cdot\mathrm{id}_{V_y}))^\vee$. By Lemma~\ref{lem:bilinear-rank}, $T_y\Sigma_{1,k_1}$ and $T_y\Sigma_{2,x,\rho}$ have codimension in $T_y W_0$ at least
\[
 (\chi+k_1)+k_1-1\ \ge\ \chi+1\qquad\text{on }\Sigma_{1,k_1}^{\mathrm{reg}},
\]
and at least
\[
 (\chi-\rho)+(r-\rho)-1\ \ge\ |r-\chi|+1\qquad\text{on }\Sigma_{2,x,\rho}^{\mathrm{reg}}
\]
for each $x\in C(k)$, so the fiber dimension theorem on $\widetilde\Sigma_{2,\rho}\to C$ over the $1$-dimensional curve $C$ shows that $W_0\setminus U_{\mathrm{step}}$ has codimension at least $1$ in every component of $W_0$ when $g_0=1$, and at least $\min(\chi+1,|r-\chi|)\ge g_0\ge 2$ when $g_0\ge 2$.

When $n=1$, $W_0=\widetilde Q_{C,\cL_C}$. When $n\in\{2,3\}$ and $g_0\ge 2$, Proposition~\ref{prop:shatz} leaves only the Barth divisors $\mathcal H_{j_0}$ with $d_{j_0}=0$, which occur only when $0<\chi<r$ and $2\le g_0\le\chi\le r-2$. Exchanging $C_{j_0}$ with $C_n$ when $j_0\neq n$, and multiplying the two swapped coordinates $t_{j_0},t_n$ by $-1$ when $n=3$ to preserve $b_3=b_1+b_2$, we reduce to $j_0=n$ and order $\nu_n^*V$ so that its summands of degrees $1$ and $-1$ appear in positions $1$ and $2$. Let $v_1,\dots,v_r$ be the standard basis of $k^r$, take permutation matrices $G_2^{-1}$ mapping $\{v_1,\dots,v_{d_2}\}$ onto $\{v_{d_1+1},\dots,v_\chi\}$ when $n=3$ and $G_n^{-1}$ sending $(v_1,v_2)\mapsto(v_{\chi+1},v_{\chi+2})$, and define $X\in\mathfrak{sl}_{r,\tau_0}(k)$ by
\begin{align*}
 X\ &:=\ -\sum_{a=2}^{d_1}E_{a,a-1}-\sum_{a=d_1+2}^{\chi}E_{a,a-1}+\bigl(\tau_0-(r-\chi-2)\bigr)E_{\chi+1,\chi+1}\\
 &\qquad\ +E_{\chi+2,\chi+1}-\delta_{d_1>0}E_{\chi+2,d_1}-\delta_{n=3,d_2>0}E_{\chi+2,\chi}+\sum_{a=\chi+3}^r E_{a,a}.
\end{align*}
Writing $\alpha:=s_1(0)\in k^r$, $\beta^{(1)}:=s'_1(0)$, and $\tilde\beta^{(2)}:=G_2^{-1}s'_2(0)$ when $n=3$, the $0$-jet and $1$-jet matching conditions give $\alpha_{\chi+2}=\dots=\alpha_r=0$ and
\begin{gather*}
 \alpha_{\chi+1}\ =\ \delta_{d_1>0}\alpha_{d_1}+\delta_{n=3,d_2>0}\alpha_\chi,\qquad (G_n^{-1}s'_n(0))_{\chi+1}\ =\ \bigl(\tau_0-(r-\chi-2)\bigr)\alpha_{\chi+1},\\
 \beta^{(1)}_1\ =\ 0,\qquad \beta^{(1)}_a\ =\ \alpha_{a-1}\qquad(2\le a\le d_1),\\
 \tilde\beta^{(2)}_{d_1+1}\ =\ 0,\qquad \tilde\beta^{(2)}_a\ =\ \alpha_{a-1}\qquad(d_1+2\le a\le\chi)
\end{gather*}
whenever the respective ranges are nonempty. Thus $(\alpha_1,\dots,\alpha_\chi)\in k^\chi$ freely parametrizes $H^0(C,V)$ with $H^1(C,V)=0$. At every finite point $t_1\in k$ on $C_1\setminus\{\infty_1\}$ and $t_2\in k$ on $C_2\setminus\{\infty_2\}$, the first $\chi$ coordinates of $s_1(t_1)$ and $G_2^{-1}s_2(t_2)$ depend on $(\alpha_1,\dots,\alpha_\chi)$ via unit lower-bidiagonal matrices of determinant $1$; coordinate $\chi+1$ recovers $\alpha_{d_1}$ at $\infty_1$, where $\alpha_\chi$ already appears in position $\chi$ when $n=3$ and $d_2>0$, and recovers $\alpha_\chi$ at $\infty_2$, where $\alpha_{d_1}$ already appears in position $d_1$ when $d_1>0$, while $G_n^{-1}$ places $(\alpha_1,\dots,\alpha_\chi)$ in the $\cO_{\mathbb P^1}$-summands of $\nu_n^*V$ everywhere on $C_n$. Hence $\mathrm{ev}_V$ has rank $\chi$ everywhere on $C$, giving a point of $\mathcal H_n\cap U_{\mathrm{step}}$. Thus $(U_{\mathrm{step}},\cV^{(1)})$ is an equivariant reduction of $\widetilde Q_{C,\cL_C}$ to $(r',\cL_C^{\pm 1})$, and Lemma~\ref{lem:twist-dual}(ii) with induction on $r$ completes the proof.
\end{proof}

\begin{proposition}\label{prop:elliptic}
Theorem~\ref{thm:main} holds in case~{\rm(a)} of Lemma~\ref{lem:config}.
\end{proposition}

\begin{proof}
By Proposition~\ref{prop:euclid-step} and Lemma~\ref{lem:twist-dual}(i), we may assume $r=g_0\ge 2$ and twist at $p_0\in C(k)$ to $d_C=0$ with determinant $\mathcal M_0\in\Pic^0(C)$ and $\deg_C\mathcal A_C\ge 4$. Global generation of $V\ot\mathcal A_C$ partitions $\widetilde Q_{C,\mathcal M_0}\setminus\widetilde Q_{C,\mathcal M_0}^{\mathrm{ss}}$ into finitely many reduced Harder--Narasimhan strata $S_\tau$ \cite[Thm.~2.3.2]{HLbook} of types $\tau=(r_1,d_1;\dots;r_t,d_t)$ with $t\ge 2$ and $d_1/r_1>\cdots>d_t/r_t$. At any $y\in S_\tau^{\mathrm{reg}}$ with filtration $0=V_0\subset V_1\subset\cdots\subset V_t=V$ and filtration-preserving subbundle $\mathcal P_V\subset\End V$, slope comparison gives $H^0(C,(\End V)/\mathcal P_V)=0$, and because every section of the strictly filtration-lowering subbundle $\mathcal P_V^\perp$ vanishes on the graded diagonal blocks, $\mathrm{id}_V\notin H^0(C,\mathcal P_V^\perp)$ keeps $H^0(C,\cO_C)\to H^0(C,(\End V)/\mathcal P_V^\perp)$ injective and its Serre transpose $\operatorname{tr}_V\colon H^1(C,\mathcal P_V)\to H^1(C,\cO_C)$ surjective; since $T_y S_\tau$ maps into $H^1(C,\mathcal P_V)\cap\ker(\operatorname{tr}_V)$, Riemann--Roch yields
\[
 \dim_k T_y\widetilde Q_{C,\mathcal M_0}-\dim_k T_y S_\tau\ \ge\ \sum_{1\le i<j\le t}(r_j d_i-r_i d_j),
\]
which is at least $3$ for $t\ge 3$ and equals $r d_1\ge r\ge 2$ for $t=2$. Thus $\widetilde Q_{C,\mathcal M_0}^{\mathrm{ss}}$ is dense in every component of $\widetilde Q_{C,\mathcal M_0}$ with complement of codimension at least $2$.

Let $\mathcal P:=\cO_{C\times C}(\Delta-p_0\times C-C\times p_0)$ and $\mathcal P^\vee=\cO_{C\times C}(-\Delta+p_0\times C+C\times p_0)$ be Mukai's dual Fourier--Mukai kernels on $D^b(C)$ \cite{Ati,Muk81,Tu}. For any $q\in C(k)$ and $L:=\cO_C(q-p_0)\in\Pic^0(C)$, pushing
\[
 0\ \longrightarrow\ p_1^*L\ot\mathcal P^\vee\ \longrightarrow\ p_1^*\cO_C(q)\ot p_2^*\cO_C(p_0)\ \longrightarrow\ \Delta_*\cO_C(q+p_0)\ \longrightarrow\ 0
\]
forward along $p_2$ gives $0\to\cO_C(p_0)\to\cO_C(q+p_0)\to R^1 p_{2*}(p_1^*L\ot\mathcal P^\vee)\to 0$, so $R^0 p_{2*}(p_1^*L\ot\mathcal P^\vee)=0$, $R^1 p_{2*}(p_1^*L\ot\mathcal P^\vee)\cong\kappa(q)$, and $\Psi(L)\cong\cO_C(q)\cong L(p_0)$ in Proposition~\ref{prop:theta-map}; hence $\mathcal U:=\mathcal P^\vee$ over $J_{\mathrm{test}}:=C$ has fiber determinant class $\mathcal L_{\Theta,0}\cong\cO_C(p_0)^{\ot(r-1)}\ot\mathcal M_0(p_0)=\mathcal M_0(r p_0)$.

Every semistable rank-$r$ bundle $V$ of determinant $\mathcal M_0$ on $C$ satisfies $V\ot\mathcal A_C$ semistable of slope at least $4>2$, hence globally generated with $H^1(C,V\ot\mathcal A_C)=0$, and its Jordan--H\"older factors are stable of slope $0$; since any nonzero morphism $\cO_C(z-p_0)\to W$ into a stable slope-$0$ factor is an isomorphism, $H^0(C,V(p_0-z))=0$ for all but at most $r$ points $z\in C(k)$. Torsion-freeness of $p_{2*}(p_1^*V\ot\mathcal P^\vee)$ on $C$ therefore gives $R^0 p_{2*}(p_1^*V\ot\mathcal P^\vee)=0$, so $\mathcal T:=R^1 p_{2*}(p_1^*V\ot\mathcal P^\vee)$ is a torsion sheaf of length $r$ with $V\cong p_{1*}(p_2^*\mathcal T\ot\mathcal P)$ by Mukai's equivalence \cite{Muk81}. Filtering any length-$r$ torsion sheaf $\mathcal T$ by skyscraper subquotients $\kappa(q_1),\dots,\kappa(q_r)$ filters $p_{1*}(p_2^*\mathcal T\ot\mathcal P)$ by $\cO_C(q_1-p_0),\dots,\cO_C(q_r-p_0)$, showing that $p_{1*}(p_2^*\mathcal T\ot\mathcal P)$ is locally free and semistable of rank $r$ and determinant $\cO_C(\sum_{a=1}^r q_a-r p_0)$, which is isomorphic to $\mathcal M_0$ if and only if $\sum_{a=1}^r q_a\in|\mathcal M_0(r p_0)|$. Decomposing $\mathcal T\cong\bigoplus_{\alpha=1}^s\bigoplus_{j=1}^{t_\alpha}\cO_{C,z_\alpha}/\mathfrak m_{z_\alpha}^{m_{\alpha,j}}$ at distinct points $z_1,\dots,z_s\in C$ with $m_{\alpha,1}\ge\cdots\ge m_{\alpha,t_\alpha}\ge 1$ summing to $r$ gives
\[
 h^0(C,\End V)\ =\ \dim_k\End_C(\mathcal T)\ =\ \sum_{\alpha=1}^s\sum_{j=1}^{t_\alpha}(2j-1)m_{\alpha,j}\ \ge\ r,
\]
with equality if and only if $t_\alpha=1$ for all $\alpha$, that is, $\mathcal T\cong\cO_E$ for $E\in|\mathcal M_0(r p_0)|\cong\mathbb P^{r-1}$. For each partition with some $t_{\alpha_0}\ge 2$, finiteness of multiplication by $M_1:=\sum_{j=1}^{t_1}m_{1,j}\ge 1$ on $C$ in every characteristic bounds the fixed-determinant support locus $B_{\mathrm{supp}}\subseteq C^s\setminus\Delta$ by dimension $s-1$; since each $\cO_{C,z_\alpha}$ is a discrete valuation ring, $\bigoplus_{\alpha,j}\cO_{m_{\alpha,j}\Gamma_\alpha}$ over $B_{\mathrm{supp}}$ parametrizes all torsion sheaves of this partition type, and framing its inverse Fourier--Mukai image maps onto the corresponding locus in $\widetilde Q_{C,\mathcal M_0}^{\mathrm{ss}}$ with stabilizer dimension $h^0(C,\End V)$ and image dimension at most
\[
 (s-1)+N_C^2-h^0(C,\End V)\ =\ (N_C^2-1)-\sum_{\alpha=1}^s\Bigl(\sum_{j=1}^{t_\alpha}(2j-1)m_{\alpha,j}-1\Bigr)\ \le\ (N_C^2-1)-3.
\]

Conversely, any unstable bundle $V\in\widetilde Q_{C,\mathcal M_0}\setminus\widetilde Q_{C,\mathcal M_0}^{\mathrm{ss}}$ has a destabilizing subbundle $V_1$ of degree $d_1\ge 1$, giving $\chi(C,V_1(p_0-z))=d_1\ge 1$ and $H^0(C,V(p_0-z))\neq 0$ for all $z\in C(k)$, so $U_\Theta=\widetilde Q_{C,\mathcal M_0}^{\mathrm{ss}}$. Over the universal effective divisor $\mathcal D\subset C\times|\mathcal M_0(r p_0)|$, the inverse Fourier--Mukai bundle family $\cV_{\mathcal D}$ on $C\times|\mathcal M_0(r p_0)|$ has fiber determinant $\mathcal M_0$ and satisfies $R^0 p_{23*}(p_{12}^*\cV_{\mathcal D}\ot p_{13}^*\mathcal P^\vee)=0$ and $R^1 p_{23*}(p_{12}^*\cV_{\mathcal D}\ot p_{13}^*\mathcal P^\vee)\cong\cO_{\mathcal D}$ with determinant cutting out $\mathcal D$. Local framings of $p_{2*}(\cV_{\mathcal D}\ot p_1^*\mathcal A_C)$ therefore define local sections $\sigma$ of $q_C$ into $\widetilde Q_{C,\mathcal M_0}^{\mathrm{ss}}\cap\{h^0(C,\End V_y)=r\}$ satisfying $q_C\circ\sigma=\mathrm{id}$, so $\dd q_C$ is surjective along $\sigma$ by the chain rule and hence everywhere on $\{y\in\widetilde Q_{C,\mathcal M_0}^{\mathrm{ss}}:h^0(C,\End V_y)=r\}$ by $\GL_{N_C}$-invariance. Thus
\[
 \widetilde Q_{C,\mathcal M_0}^{\mathrm{reg}}\ =\ \bigl\{y\in\widetilde Q_{C,\mathcal M_0}^{\mathrm{ss}}\ :\ h^0(C,\End V_y)=r\bigr\}
\]
is irreducible because it maps smoothly onto $\mathbb P^{r-1}$ with single $\GL_{N_C}$-orbit fibers. Since $\widetilde Q_{C,\mathcal M_0}$ is nonempty and smooth of pure dimension $N_C^2-1$ by Lemma~\ref{lem:quot-smooth} while $\dim(\widetilde Q_{C,\mathcal M_0}\setminus\widetilde Q_{C,\mathcal M_0}^{\mathrm{reg}})\le(N_C^2-1)-\min(r,3)$, the open subscheme $\widetilde Q_{C,\mathcal M_0}^{\mathrm{reg}}$ is dense in every irreducible component of $\widetilde Q_{C,\mathcal M_0}$, making $\widetilde Q_{C,\mathcal M_0}$ irreducible with $\codim_{\widetilde Q_{C,\mathcal M_0}}(\widetilde Q_{C,\mathcal M_0}\setminus\widetilde Q_{C,\mathcal M_0}^{\mathrm{reg}})\ge\min(r,3)\ge 2$. Upper semicontinuity on irreducible $\widetilde Q_{C,\mathcal M_0}$ then gives $h^0(C,\End V_y)\ge r$ everywhere, so $\{y\in\widetilde Q_{C,\mathcal M_0}:h^0(C,\End V_y)=r\}$ is open in $\widetilde Q_{C,\mathcal M_0}$.
\end{proof}

\section{Additive rational curves}\label{sec:additive}

Assume throughout this section that $C=\bigcup_{i=1}^n C_i$ lies in case~(c) of Lemma~\ref{lem:config} with $n\in\{1,2,3\}$ and singular point $p_0$ \cite{DG}. By Proposition~\ref{prop:euclid-step}, Theorem~\ref{thm:main} holds when $g_0=1$ and reduces when $g_0\ge 2$ to $r=g_0\ge 2$. When $r=g_0\ge 2$, $\sum_{i=1}^n\bar d_i$ lies in $\{0,r,2r\}$: twisting at $\infty_1,\dots,\infty_n$ by Lemma~\ref{lem:twist-dual}(i) brings $(d_1,\dots,d_n)$ to $(r,0,\dots,0)$ when all $\bar d_i=0$ and to $(\bar d_1,\dots,\bar d_n)$ when $\sum_{i=1}^n\bar d_i=r$, exchanging $C_1$ with $C_2$ if $n=3$ and $\bar d_1=0$ so that $b_3=b_1+b_2$ is preserved and $\bar d_2=r-\bar d_3\ge 1$, while when $n=3$ and $\sum_{i=1}^3\bar d_i=2r$ one has $2\le\bar d_i\le r-1$ for all $i$ and dualizing before twisting by $+\sum_{i=1}^3(q_i+1)\infty_i$ via Lemma~\ref{lem:twist-dual} yields $e_i=r-\bar d_i\in\{1,\dots,r-2\}$. We therefore assume from now on that $r=g_0\ge 2$ and that $\cL_C=\mathcal M'$ has multidegree $\mathbf e=(e_1,\dots,e_n)$ satisfying
\[
 e_1\ >\ 0,\qquad e_i\ \ge\ 0,\qquad \sum_{i=1}^n e_i\ =\ r,
\]
with $m_+\in\{1,2,3\}$ positive entries among $e_1,\dots,e_n$ and $1$-jet parameter $\tau_0\in k$ relative to $\cO_C(\sum_{i=1}^n e_i\infty_i)$.

Since $\mathcal M'$ has nonnegative component degrees summing to $r\ge 2$, we have $H^1(C,\mathcal M')^\vee\cong H^0(C,\mathcal M'^{-1})=0$ and $|\mathcal M'|\cong\mathbb P^{r-1}$. On $C\times C$, both $\cO_{C\times C}$ and $\Delta_*\cO_C$ are flat over $p_2\colon C\times C\to C$, so $0\to\mathcal I_\Delta\to\cO_{C\times C}\to\Delta_*\cO_C\to 0$ makes $\mathcal U:=\mathcal I_\Delta$ a $p_2$-flat family of torsion-free ideal sheaves $\mathcal I_x$ of multirank $(1,\dots,1)$ and Euler characteristic $-1$ over $J_{\mathrm{test}}:=C$. Let $q_C\colon U_\Theta\to\mathbb P^{r-1}$ be the morphism of Proposition~\ref{prop:theta-map}, and set
\[
 U_1\ :=\ \bigl\{y\in\widetilde Q_{C,\cL_C}\ :\ H^1(C,V_y)=0\bigr\},\qquad U_{\mathrm{ev}}\ :=\ \bigl\{y\in U_1\ :\ \det(\mathrm{ev}_{V_y})\neq 0\bigr\},
\]
with $q_{\mathrm{ev}}\colon U_{\mathrm{ev}}\to|\mathcal M'|\cong\mathbb P^{r-1}$, $y\mapsto[\det(\mathrm{ev}_{V_y})]$. On $\widetilde Q_{C,\cL_C}^{\mathrm{bal}}$, put $\epsilon_i:=-1$ for $1\le i<n$ and $\epsilon_n:=1$, so that $A\subset\widetilde A$ is defined by $a_1=\dots=a_n$ and $\sum_{i=1}^n\epsilon_i b_i=0$ for every $n\in\{1,2,3\}$; set $W_i:=k^{e_i}\times\{0\}^{r-e_i}\subseteq k^r$ and $G_1:=I_r$, and define the open locus
\[
 U_\oplus\ :=\ \Bigl\{(G_i)_{i=2}^n\in\GL_r^{n-1}\ :\ k^r=\bigoplus_{i=1}^n G_i^{-1}W_i\Bigr\}
\]
with projections $P_i\colon k^r\to G_i^{-1}W_i$ in the $1$-jet coordinates $(G_i,X)\in\GL_r^{n-1}\times\mathfrak{sl}_{r,\tau_0}$ of Section~\ref{sec:reduction}. Because $\Phi_i(0)W_i=W_i$ transforms $G_i^{-1}W_i$ to $\Phi_1(0)G_i^{-1}W_i$, $U_\oplus$ is $\mathcal G_{\underline b}$-invariant and descends to an open subscheme $\widetilde Q_{C,\cL_C}^{U_\oplus}\subseteq\widetilde Q_{C,\cL_C}^{\mathrm{bal}}$ over $U_\oplus\times\mathfrak{sl}_{r,\tau_0}$.

\begin{lemma}\label{lem:add-open}
The fiber determinant class of $(C,\mathcal I_\Delta)$ satisfies $\mathcal L_{\Theta,0}\cong\mathcal M'$, the open subscheme $U_{\mathrm{ev}}$ lies in $U_\Theta$ with $q_C|_{U_{\mathrm{ev}}}=q_{\mathrm{ev}}$, and $\widetilde Q_{C,\cL_C}^{U_\oplus}$ lies in $U_{\mathrm{ev}}$ with
\[
 \codim_{\widetilde Q_{C,\cL_C}^{U_\oplus}}\bigl(\widetilde Q_{C,\cL_C}^{U_\oplus}\setminus\widetilde Q_{C,\cL_C}^{\mathrm{reg}}\bigr)\ \ge\ 2.
\]
\end{lemma}

\begin{proof}
Writing $\tau\colon C\times\widetilde Q_{C,\cL_C}\xrightarrow{\sim}\widetilde Q_{C,\cL_C}\times C$ for $(x,y)\mapsto(y,x)$ with first projection $p_{\widetilde Q}\colon\widetilde Q_{C,\cL_C}\times C\to\widetilde Q_{C,\cL_C}$, applying $Rp_{23*}$ to
\[
 0\ \longrightarrow\ p_{12}^*\cV\ot p_{13}^*\mathcal I_\Delta\ \longrightarrow\ p_{12}^*\cV\ \longrightarrow\ (\Delta_{13})_*\cV\ \longrightarrow\ 0
\]
on $C\times\widetilde Q_{C,\cL_C}\times C$ identifies $\mathcal L_\Theta\cong\det(\tau_*\cV)\ot p_{\widetilde Q}^*\det(R\pi_{C*}\cV)^{-1}$, so $\mathcal L_{\Theta,0}\cong\mathcal M'$, and identifies $\Theta|_{U_1\times C}$ with $\det(\mathrm{ev}_{\cV}\colon p_{\widetilde Q}^*\pi_{C*}\cV\to\tau_*\cV)$, so $U_{\mathrm{ev}}\subseteq U_\Theta$ and $q_C|_{U_{\mathrm{ev}}}=q_{\mathrm{ev}}$. Taking determinants of the $1$-jet gluings identifies $H^0(C,\mathcal M')$ with the space of branch polynomial tuples
\[
 \Bigl\{(F_j(t_j))_{j=1}^n\in\prod_{j=1}^n k[t_j]_{\le e_j}\ :\ F_1(0)=\cdots=F_n(0),\ \sum_{j=1}^n\epsilon_j[t_j^1]F_j=\tau_0 F_1(0)\Bigr\}.
\]
Over $U_\oplus\times\mathfrak{sl}_{r,\tau_0}$, $\nu_i^*V\cong\cO_{\mathbb P^1}(\infty_i)^{\oplus e_i}\oplus\cO_{\mathbb P^1}^{\oplus(r-e_i)}$ writes global sections on $\widetilde C_i$ as $s_i(t_i)=s_i(0)+t_i s'_i(0)$ with $s'_i(0)\in W_i$; matching $1$-jets in $A=\cO_C/\mathfrak c$ reads $\sum_{i=1}^n\epsilon_i G_i^{-1}s'_i(0)=X s_1(0)$ and solves uniquely in terms of $s_1(0)\in k^r$ as
\[
 G_i^{-1}s'_i(0)\ =\ \epsilon_i P_i X s_1(0),\qquad G_i^{-1}\mathrm{ev}_V(t_i)\ =\ I_r+\epsilon_i t_i P_i X,
\]
giving $h^0(C,V)=r$ and $H^1(C,V)=0$. Because $I_r+\epsilon_i t_i P_i X$ is block upper-triangular with respect to $G_i^{-1}W_i\oplus\ker P_i$, its branch determinant polynomials are
\[
 F_i(t_i)\ :=\ \det\bigl(G_i^{-1}\mathrm{ev}_V(t_i)\bigr)\ =\ \det_{G_i^{-1}W_i}\bigl(I_{e_i}+\epsilon_i t_i(P_i X)|_{G_i^{-1}W_i}\bigr),
\]
satisfying $F_i(0)=1$ and $\sum_{i=1}^n\epsilon_i[t_i^1]F_i=\sum_{e_i>0}\Tr((P_i X)|_{G_i^{-1}W_i})=\Tr(X)=\tau_0$; on the affine chart $\{F(p_0)\neq 0\}\cong\mathbb A^{r-1}$ of $|\mathcal M'|$, normalizing $F_i(0)=1$ sends $(G_i,X)$ under $q_{\mathrm{ev}}$ to the $r-1$ independent coefficients of $(F_i(t_i))_{e_i>0}$ modulo total trace $\tau_0$.

Any endomorphism in $H^0(C,\End V)$ has common $0$-jet $\Psi_0\in\mathfrak{gl}_r(k)$ preserving each $G_i^{-1}W_i$, hence block-diagonal $\Psi_0=\bigoplus_{e_i>0}\Psi_{0,i}$ under $k^r=\bigoplus_{e_i>0}G_i^{-1}W_i$, and $1$-jets $\widetilde\Phi'_i(0):=G_i^{-1}\Phi'_i(0)G_i\in\Hom_k(k^r/G_i^{-1}W_i,G_i^{-1}W_i)$ satisfying
\[
 \sum_{j=1}^n\epsilon_j\widetilde\Phi'_j(0)\ =\ [X,\Psi_0].
\]
Applying $P_i$ gives $\epsilon_i\widetilde\Phi'_i(0)=(P_i X)\Psi_0-\Psi_{0,i}(P_i X)$, which vanishes on $G_i^{-1}W_i$ if and only if $[(P_i X)|_{G_i^{-1}W_i},\Psi_{0,i}]=0$ and uniquely determines $\widetilde\Phi'_i(0)$ on $G_j^{-1}W_j$ for $j\neq i$, so
\[
 H^0(C,\End V)\ \cong\ \bigoplus_{e_i>0}\mathfrak z_{\mathfrak{gl}_{e_i}}\bigl((P_i X)|_{G_i^{-1}W_i}\bigr).
\]
Since the blocks $(P_i X)|_{G_i^{-1}W_i}\in\mathfrak{gl}_{e_i}$ vary freely subject only to $\sum_{e_i>0}\Tr((P_i X)|_{G_i^{-1}W_i})=\tau_0$, companion-matrix sections show in every characteristic that $\dd q_{\mathrm{ev}}$ is surjective wherever each $(P_i X)|_{G_i^{-1}W_i}\in\mathfrak{gl}_{e_i}^{\mathrm{reg}}$, on which $h^0(C,\End V)=\sum_{e_i>0}e_i=r$. Its complement in $\widetilde Q_{C,\cL_C}^{U_\oplus}$ is empty if all $e_i\le 1$, and when some $e_i\ge 2$ every non-regular matrix in $\mathfrak{gl}_{e_i}$ has at most $e_i-1$ distinct eigenvalues and centralizer dimension at least $e_i+2$, giving $\codim_{\mathfrak{gl}_{e_i}}(\mathfrak{gl}_{e_i}\setminus\mathfrak{gl}_{e_i}^{\mathrm{reg}})=3$, which drops by at most $1$ to at least $3-1=2$ on the trace hyperplane.
\end{proof}

When $m_+=1$, $U_\oplus=\GL_r^{n-1}$ and $\widetilde Q_{C,\cL_C}^{U_\oplus}=\widetilde Q_{C,\cL_C}^{\mathrm{bal}}$. When $m_+=2$, $\mathcal D_\oplus:=\GL_r^{n-1}\setminus U_\oplus$ is the pullback along a smooth Grassmannian projection of the irreducible Schubert divisor $\{U_{i_2}\cap W_1\neq 0\}\subset\mathrm{Gr}(e_{i_2},k^r)$; when $m_+=3$, $e_1+e_2+e_3=r$ and $1\le e_i\le r-2$ imply that the incidence variety
\[
 \bigl\{(H,U_2,U_3)\in\mathbb P((k^r/W_1)^\vee)\times\mathrm{Gr}(e_2,k^r)\times\mathrm{Gr}(e_3,k^r)\ :\ U_2\subseteq H,\ U_3\subseteq H\bigr\},
\]
which fibers over $\mathbb P^{r-e_1-1}$ with smooth irreducible fibers $\mathrm{Gr}(e_2,H)\times\mathrm{Gr}(e_3,H)$ of total dimension $e_2(r-e_2)+e_3(r-e_3)-1$, satisfies $W_1+U_2+U_3=H$ generically so that $H$ is uniquely determined by $(U_2,U_3)$, projecting birationally onto an irreducible hypersurface in $\mathrm{Gr}(e_2,k^r)\times\mathrm{Gr}(e_3,k^r)$ whose smooth preimage is $\mathcal D_\oplus$. In both cases $\mathcal D_\oplus$ is an irreducible hypersurface defining an irreducible divisor $\widetilde{\mathcal D}_\oplus\subset\widetilde Q_{C,\cL_C}^{\mathrm{bal}}$.

\begin{lemma}\label{lem:add-Dplus}
When $m_+\ge 2$, the intersection $\widetilde{\mathcal D}_\oplus\cap\widetilde Q_{C,\cL_C}^{\mathrm{reg}}$ is nonempty and dense in $\widetilde{\mathcal D}_\oplus$.
\end{lemma}

\begin{proof}
Write $1=i_1<\cdots<i_{m_+}\le n$ for the indices with $e_i>0$ and $0=r_0<r_1<\cdots<r_{m_+}=r$ for their partial sums $r_b-r_{b-1}=e_{i_b}$, and let $v_1,\dots,v_r$ be the standard basis of $k^r$. Fix a permutation matrix $G_{i_2}\in\GL_r(k)$ with $G_{i_2}^{-1}W_{i_2}=\operatorname{span}(v_{r_1+1},\dots,v_{r_2})$ when $m_+=3$, set $G_{i_0}:=I_r$ whenever $e_{i_0}=0$, take a permutation matrix $P_\sigma$ mapping $(v_1,\dots,v_{e_{i_{m_+}}})$ to $(v_{r_{m_+-1}+1},\dots,v_r)$, and set $G_{i_{m_+}}(s)^{-1}:=H(s)P_\sigma\in\GL_r(k[s])$ over $s\in\mathbb A^1$, where $H(s)$ sends $v_{r_1}\mapsto v_r$ and $v_r\mapsto s v_r+\sum_{b=1}^{m_+-1}v_{r_b}$ and fixes $v_j$ for $j\notin\{r_1,r\}$. Then $\det H(s)=-1$, and the concatenated basis of $\bigoplus_{b=1}^{m_+}G_{i_b}(s)^{-1}W_{i_b}$ forms the columns of
\[
 M(s)\ :=\ I_r+(s-1)E_{r,r}+\sum_{b=1}^{m_+-1}E_{r_b,r},\qquad \det M(s)\ =\ s,
\]
lying in $U_\oplus$ for $s\in k^\times$ and in $\mathcal D_\oplus$ at $s=0$. Since $k$ is algebraically closed, there exist tuples $(\gamma_1,\dots,\gamma_{m_+-1})\in(k^\times)^{m_+-1}$ with $\gamma_{m_+}:=\sum_{c=1}^{m_+-1}\gamma_c\neq 0$. Given any matrices $A_b\in\mathfrak{gl}_{e_{i_b}-1}(k)$ for $1\le b\le m_+$, define $X\in\mathfrak{sl}_{r,\tau_0}(k)$ by placing $A_b$ in rows and columns $r_{b-1}+1,\dots,r_b-1$, setting
\[
 x_{r,r_c}\ :=\ \gamma_c\quad(1\le c\le m_+-1),\qquad x_{r,r}\ :=\ \tau_0-\sum_{b=1}^{m_+}\Tr(A_b),
\]
and setting all other entries to $0$.

At $s=0$, $\sum_{b=1}^{m_+}G_{i_b}(0)^{-1}W_{i_b}=\operatorname{span}(v_1,\dots,v_{r-1})$ has $1$-dimensional summation kernel on $\prod_{b=1}^{m_+}G_{i_b}(0)^{-1}W_{i_b}$, and $(X v)_r=0$ defines a hyperplane $H_X\subset k^r$ since $\gamma_1\neq 0$; hence $y_0=(G_i(0),X)\in\widetilde{\mathcal D}_\oplus$ satisfies $h^0(C,V_{y_0})=(r-1)+1=r$, $H^1(C,V_{y_0})=0$, and $\det\mathrm{ev}_{V_{y_0}}(t_1)\neq 0$ whenever $t_1\in k^\times$ and $\det(I_{e_1-1}-t_1 A_1)\neq 0$, so $y_0\in\widetilde{\mathcal D}_\oplus\cap U_{\mathrm{ev}}$. For $s\in k^\times$, $M(s)^{-1}$ fixes $v_1,\dots,v_{r-1}$ and sends $v_r\mapsto s^{-1}(v_r-\sum_{c=1}^{m_+-1}v_{r_c})$, so the $b$-th diagonal block of $M(s)^{-1}X M(s)$ is $\operatorname{diag}(A_b,-s^{-1}\gamma_b)$ for $1\le b<m_+$ and $\operatorname{diag}(A_{m_+},x_{r,r}+s^{-1}\gamma_{m_+})$ for $b=m_+$. Multiplying homogeneous coordinates on $|\mathcal M'|$ by $s$ gives the branch polynomials $F_j(t_j;s)=s$ when $e_j=0$,
\begin{gather*}
 F_{i_b}(t_{i_b};s)\ =\ (s-\epsilon_{i_b}\gamma_b t_{i_b})\det\bigl(I_{e_{i_b}-1}+\epsilon_{i_b}t_{i_b}A_b\bigr)\qquad(1\le b<m_+),\\
 F_{i_{m_+}}(t_{i_{m_+}};s)\ =\ \bigl(s+\epsilon_{i_{m_+}}(s x_{r,r}+\gamma_{m_+})t_{i_{m_+}}\bigr)\det\bigl(I_{e_{i_{m_+}}-1}+\epsilon_{i_{m_+}}t_{i_{m_+}}A_{m_+}\bigr).
\end{gather*}
Write $\det(I_{e_{i_b}-1}+\epsilon_{i_b}t_{i_b}A_b)=1+\sum_{d=1}^{e_{i_b}-1}c_{b,d}t_{i_b}^d$ with $c_{b,e_{i_b}}:=0$, fix companion matrices $A_b^\circ$ each having $e_{i_b}-1$ distinct eigenvalues in $k^\times$, and let $B$ be the smooth $(r-1)$-dimensional parameter space around $b_0:=(0,(\gamma_2^\circ)_{m_+=3},A_1^\circ,\dots,A_{m_+}^\circ)$ obtained by varying $s\in\mathbb A^1$, $\gamma_2$ when $m_+=3$, and companion matrices $A_1,\dots,A_{m_+}$. Because $y_0:=y(b_0)$ lies in the open subscheme $U_{\mathrm{ev}}$ and $[t_1^1]F_1(t_1;0)=\gamma_1\neq 0$, lifting locally to frames on an open neighborhood $B_0\subseteq B$ of $b_0$ makes both $q_{\mathrm{ev}}\circ y\colon B_0\to|\mathcal M'|$ and $b\mapsto[(F_j(t_j;s))_{j=1}^n]\in\{[t_1^1]\neq 0\}\subset|\mathcal M'|$ regular morphisms on $B_0$ that agree on the dense open locus $B_0\cap\{s\neq 0\}$; by reducedness of $B_0$ and separatedness of $|\mathcal M'|$, they agree identically on $B_0$, identifying $q_{\mathrm{ev}}(y_0)=[(F_j(t_j;0))_{j=1}^n]$ and writing $q_{\mathrm{ev}}\circ y$ on $B_0$ in the affine coordinates of $\{[t_1^1]\neq 0\}\cong\mathbb A^{r-1}$ after eliminating $[t_{i_{m_+}}^1]F_{i_{m_+}}$ via $\sum_{j=1}^n\epsilon_j[t_j^1]F_j=\tau_0 F_1(0)$ from Lemma~\ref{lem:add-open} as
\begin{multline*}
 (\gamma_1+s c_{1,1})^{-1}\Bigl(s,\ (\gamma_2+s c_{2,1})_{m_+=3},\ (\gamma_b c_{b,d}+s c_{b,d+1})_{1\le b<m_+,\,1\le d<e_{i_b}},\\
 \bigl(\epsilon_{i_{m_+}}(\gamma_{m_+}+s x_{r,r})c_{m_+,d}+s c_{m_+,d+1}\bigr)_{1\le d<e_{i_{m_+}}}\Bigr).
\end{multline*}
Differentiating at $b_0$ where $s=0$ yields a lower-triangular Jacobian with diagonal entries $\gamma_1^{-1}$, $\gamma_1^{-1}\gamma_b$, and $\epsilon_{i_{m_+}}\gamma_1^{-1}\gamma_{m_+}$, of rank $1+(m_+-2)+\sum_{b=1}^{m_+}(e_{i_b}-1)=r-1$.

When $m_+=n$, each $F_b(t_b;0)$ has full degree $e_b$ on $\widetilde C_b\setminus\{\infty_b\}$ with a simple zero at $t_b=0$ and $e_b-1$ distinct simple zeros in $t_b\in k^\times$. Hence
\[
 0\ \longrightarrow\ H^0(C,V_{y_0})\ot\cO_C\ \xrightarrow{\ \mathrm{ev}\ }\ V_{y_0}\ \longrightarrow\ \mathcal T_{y_0}\ \longrightarrow\ 0
\]
is exact with torsion cokernel $\mathcal T_{y_0}$ of total length $\chi(C,V_{y_0})-\chi(C,\cO_C^{\oplus r})=r$ unsupported at $\infty_1,\dots,\infty_n$, having length $1$ at each of the $\sum_{b=1}^n(e_b-1)=r-n$ smooth zeros and therefore stalk length $r-(r-n)=n$ at $p_0$. Because $\mathrm{ev}_{V_{y_0}}(p_0)$ has image $H_X\subset k^r$, the fiber $\mathcal T_{y_0}\ot_{\cO_C}\kappa(p_0)\cong k^r/H_X$ is $1$-dimensional, so Nakayama's lemma makes each stalk $\mathcal T_{y_0,x}$ for $x\in\Supp(\mathcal T_{y_0})$ a cyclic $\cO_{C,x}$-module $\cO_{C,x}/I_x$ satisfying $\End_{\cO_{C,x}}(\mathcal T_{y_0,x})\cong\cO_{C,x}/I_x=\mathcal T_{y_0,x}$ and $\dim_k\End_C(\mathcal T_{y_0})=n+(r-n)=r$. Every $\Phi\in H^0(C,\End V_{y_0})$ preserves $\mathrm{ev}(H^0(C,V_{y_0})\ot\cO_C)$ and induces $\bar\Phi\in\End_C(\mathcal T_{y_0})$; if $\bar\Phi=0$, then $\Phi$ factors through $H^0(C,V_{y_0})\ot\cO_C$, forcing $\Phi=0$ since $\Hom_C(V_{y_0},\cO_C)\cong H^1(C,V_{y_0})^\vee=0$. Thus $H^0(C,\End V_{y_0})\hookrightarrow\End_C(\mathcal T_{y_0})$ is injective and $h^0(C,\End V_{y_0})\le r$, while surjectivity of $\dd q_{C,y_0}$ already implies $h^0(C,\End V_{y_0})\ge r$ by Proposition~\ref{prop:theta-map}, forcing $h^0(C,\End V_{y_0})=r$.

When $n=3$ and $m_+=2$, $\nu_{i_0}^*V_{y_0}\cong\cO_{\mathbb P^1}^{\oplus r}$ imposes no flag condition on $\Psi_0$ and has $\widetilde\Phi'_{i_0}(0)=0$, reducing $b_1+b_2=b_3$ to
\[
 \widetilde\Phi'_1(0)-\epsilon_{i_2}\widetilde\Phi'_{i_2}(0)\ =\ [\Psi_0,X].
\]
Negating the free variable $\widetilde\Phi'_2(0)\in\Hom_k(k^r/G_2(0)^{-1}W_2,G_2(0)^{-1}W_2)$ when $i_2=2$ identifies $H^0(C,\End V_{y_0})$ with the tacnode endomorphism space for the same triple $(W_1,G_{i_2}(0)^{-1}W_{i_2},X)$ in the case $n=m_+=2$ proved above, again giving $h^0(C,\End V_{y_0})=r$. Thus $y_0\in\widetilde{\mathcal D}_\oplus\cap\widetilde Q_{C,\cL_C}^{\mathrm{reg}}$, which is dense in $\widetilde{\mathcal D}_\oplus$ by irreducibility.
\end{proof}

\begin{proposition}\label{prop:add-barth}
Every Barth divisor $\mathcal H_{i_0}\subset\widetilde Q_{C,\cL_C}$ with $e_{i_0}\in\{0,r\}$ meets $\widetilde Q_{C,\cL_C}^{\mathrm{reg}}$ in a nonempty dense open subset. In particular, Theorem~\ref{thm:main} holds in case~{\rm(c)}.
\end{proposition}

\begin{proof}
Order $\nu_{i_0}^*V$ on $\mathcal H_{i_0}$ with $e_{i_0}=q_{i_0}r\in\{0,r\}$ so that $\cO_{\mathbb P^1}((q_{i_0}-1)\infty_{i_0})$ and $\cO_{\mathbb P^1}((q_{i_0}+1)\infty_{i_0})$ appear in positions $1$ and $2$, and deform into $\widetilde Q_{C,\cL_C}^{\mathrm{bal}}$ over $u\in\mathbb A^1$ by the transition
\[
 s_\infty(z_{i_0})\ =\ z_{i_0}^{q_{i_0}}\operatorname{diag}\Bigl(\begin{pmatrix}z_{i_0}^{-1}&u\\0&z_{i_0}\end{pmatrix},I_{r-2}\Bigr)s_0(t_{i_0}),\qquad z_{i_0}=t_{i_0}^{-1},
\]
trivialized on $\widetilde C_{i_0}$ for $u\in k^\times$ via
\[
 \begin{pmatrix}1&0\\-u^{-1}z_{i_0}&1\end{pmatrix}\begin{pmatrix}z_{i_0}^{-1}&u\\0&z_{i_0}\end{pmatrix}\begin{pmatrix}0&-u\\u^{-1}&t_{i_0}\end{pmatrix}\ =\ I_2.
\]
When $q_{i_0}=1$, we have $i_0=1$ and $\mathbf e=(r,0,\dots,0)$, and regularity of $s_\infty(z_1)\in k[z_1]^r$ writes $s_0(t_1)$ as $f_1(t_1)=v_1-u d_2 t_1$, $f_2(t_1)=v_2+c_2 t_1+d_2 t_1^2$, and $f_a(t_1)=v_a+c_a t_1$ for $3\le a\le r$. When $q_{i_0}=0$, we have $n\ge 2$ and $e_{i_0}=0$, and regularity of $s_\infty(z_{i_0})\in k[z_{i_0}]^r$ gives $f_2(t_{i_0})=v_2+b_2 t_{i_0}$, $f_1(t_{i_0})\equiv -u b_2$, and constant $f_a(t_{i_0})\equiv v_a$ for $3\le a\le r$, so $s'_{i_0}(0)=-u^{-1}E_{21}s_{i_0}(0)$ for $u\in k^\times$, which moves to the right-hand side of $\sum_{j=1}^n\epsilon_j G_j^{-1}s'_j(0)=X s_1(0)$ and shifts $X$ to $X+\epsilon_{i_0}u^{-1}G_{i_0}^{-1}E_{21}G_{i_0}$.

For $\mathbf e=(r,0,\dots,0)$ and any $1\le i_0\le n$, taking $G_i=I_r$ and
\[
 X\ =\ \bigl((\tau_0-\Tr(X_{33}))E_{11}+x_{12}E_{12}\bigr)\oplus X_{33}\ \in\ \mathfrak{sl}_{r,\tau_0}(k)
\]
with $x_{12}\in k^\times$ and $X_{33}\in\mathfrak{gl}_{r-2}(k)$ gives at $u=0$ a bundle $V_0\in\mathcal H_{i_0}$ with $h^0(C,V_0)=r$, $H^1(C,V_0)=0$, and nonzero evaluation determinant on $\widetilde C_1\setminus\{p_0,\infty_1\}$, hence in $\mathcal H_{i_0}\cap U_{\mathrm{ev}}$. For $u\in k^\times$, both outer trivializing matrices above have determinant $1$; when $i_0=1$, solving $s'_1(0)=\epsilon_1 X s_1(0)$ sets $c_2=0$ and $d_2=-u^{-1}\epsilon_1((\tau_0-\Tr(X_{33}))v_1+x_{12}v_2)$ so the $t_1^3$ terms cancel in the top $2\times 2$ determinant of $\mathrm{ev}_V(t_1)$, while when $i_0\ge 2$ the shifted top $2\times 2$ block has off-diagonal entries $\epsilon_1 x_{12}t_1$ and $\epsilon_1\epsilon_{i_0}u^{-1}t_1$, so in both cases rescaling the evaluation determinant on $\widetilde C_1$ by $u$ gives
\[
 \bigl(u+u\epsilon_1(\tau_0-\Tr(X_{33}))t_1-\epsilon_{i_0}x_{12}t_1^2\bigr)\det\bigl(I_{r-2}+\epsilon_1 t_1 X_{33}\bigr).
\]
Since $V_0\in U_{\mathrm{ev}}$ and the $t_1^2$-coefficient at $u=0$ is $-\epsilon_{i_0}x_{12}\neq 0$, eliminating $[t_1^1]F_1=\epsilon_1\tau_0 F_1(0)$ via the $1$-jet trace relation and using openness of $U_{\mathrm{ev}}$ and separatedness of $|\mathcal M'|$ as in Lemma~\ref{lem:add-Dplus} identifies $q_{\mathrm{ev}}$ on a multi-parameter open neighborhood of $u=0$ as $u$ and a companion matrix $X_{33}$ vary with this polynomial morphism into $\{[t_1^2]\neq 0\}\cong\mathbb A^{r-1}$, giving $\rk(\dd q_{\mathrm{ev}})=r-1$ at $u=0$.

When $n=3$ and $m_+=2$, exchanging $C_2$ and $C_3$ and negating $(t_2,t_3)$ to preserve $b_3=b_1+b_2$ reduces to $\mathbf e=(e_1,e_2,0)$ and $i_0=3$. Take $G_2^{-1}$ permuting $W_2$ onto $\operatorname{span}(v_{e_1+1},\dots,v_r)$, $G_3^{-1}=P_\tau\operatorname{diag}(\bigl(\begin{smallmatrix}1&1\\0&1\end{smallmatrix}\bigr),I_{r-2})$ for a permutation matrix $P_\tau$ sending $(v_1,v_2)\mapsto(v_{e_1},v_r)$ so that
\[
 G_3^{-1}E_{21}G_3\ =\ (v_{e_1}+v_r)(v_{e_1}-v_r)^{\mathsf T}
\]
projects to $E_{e_1,e_1}$ and $-E_{r,r}$ on the two blocks, and set $X=\operatorname{diag}(A_1,0,A_2,\tau_0-\Tr(A_1)-\Tr(A_2))\in\mathfrak{sl}_{r,\tau_0}(k)$. At $u=0$ this restricts $s_1(0)$ to the hyperplane $\{x_{e_1}=x_r\}$ while adding the free $1$-jet $b_2(v_{e_1}+v_r)$ on $C_3$, giving $h^0(C,V_0)=r$, $H^1(C,V_0)=0$, and $\det\mathrm{ev}_{V_0}(t_1)=-t_1\det(I_{e_1-1}-t_1 A_1)\neq 0$ so $V_0\in\mathcal H_3\cap U_{\mathrm{ev}}$, with rescaled branch polynomials
\[
 (u-t_1)\det(I_{e_1-1}-t_1 A_1),\qquad \bigl(u+(1+u(\Tr(A_1)+\Tr(A_2)-\tau_0))t_2\bigr)\det(I_{e_2-1}-t_2 A_2).
\]
Eliminating $[t_2^1]F_2=-[t_1^1]F_1-\tau_0 F_1(0)$ via the $1$-jet trace relation and using openness of $U_{\mathrm{ev}}$ and separatedness of $|\mathcal M'|$ on a multi-parameter open neighborhood of $u=0$ as $u$ and companion matrices $A_1,A_2$ vary into $\{[t_1^1]\neq 0\}\cong\mathbb A^{r-1}$, differentiating these polynomials at $u=0$ yields $\rk(\dd q_{\mathrm{ev}})=r-1$ here as well.

To construct a point of $\mathcal H_{i_0}$ with $h^0(C,\End V)=r$, reorder $\nu_{i_0}^*V$ as $\mathbf b_{i_0}=(q_{i_0}+1,q_{i_0},\dots,q_{i_0},q_{i_0}-1)$, so
\[
 \Phi'_{i_0}(0)\ =\ \sum_{b=2}^{r-1}\alpha_{1,b}E_{1,b}+\sum_{a=1}^{r-1}\beta_{a,r}E_{a,r}
\]
with one $2$-jet endomorphism parameter $t_{i_0}^2 E_{1,r}$, and set
\[
 X\ =\ \sum_{a=1}^{r-1}E_{a+1,a}+E_{1,r}+\tau_0 E_{1,1}\ \in\ \mathfrak{sl}_{r,\tau_0}(k).
\]
When $\mathbf e=(r,0,\dots,0)$ with $G_i=I_r$, flag preservation on $C_{i_0}$ gives $\Psi_{0,a,1}=0$ for $2\le a\le r$ and $\Psi_{0,r,b}=0$ for $1\le b\le r-1$, while every branch $j\neq i_0$ has $\nu_j^*V$ twisting-trivial and $\Phi'_j(0)=0$, reducing endomorphism gluing to $[\Psi_0,X]\in\Supp\Phi'_{i_0}(0)$. Here $[\Psi_0,\tau_0 E_{1,1}]=-\tau_0\sum_{b=2}^r\Psi_{0,1,b}E_{1,b}$ lies in $\Supp\Phi'_{i_0}(0)$; outside $\Supp\Phi'_{i_0}(0)$, vanishing of $[\Psi_0,X]$ on $\{2,\dots,r\}\times\{1,\dots,r-1\}$ makes $\Psi_0$ upper-triangular Toeplitz, entry $(r,r)$ gives $-\Psi_{0,r-1,r}=0$ eliminating the first superdiagonal $d=1$, and for $2\le d\le r-1$ the commutator
\[
 \Bigl[\sum_{a=1}^{r-d}E_{a,a+d},\,X\Bigr]\ =\ E_{1,d}-E_{r-d+1,r}-\tau_0 E_{1,1+d}
\]
lies in $\Supp\Phi'_{i_0}(0)$, restricting $\Psi_0$ to $k\cdot I_r\oplus\bigoplus_{d=2}^{r-1}k\cdot\sum_{a=1}^{r-d}E_{a,a+d}$ and giving $h^0(C,\End V)=r$ together with $t_{i_0}^2 E_{1,r}$.

When $n=3$ and $\mathbf e=(e_1,e_2,0)$ on $\mathcal H_3$, set $G_2^{-1}W_2=\operatorname{span}(v_{e_1+1},\dots,v_r)$ and $G_3^{-1}=(I_r+E_{e_1+1,1})(I_r+E_{1,r})$, with inverse $G_3=(I_r-E_{1,r})(I_r-E_{e_1+1,1})$. Flag preservation on $C_1,C_2,C_3$ writes $\Psi_0=P_1\oplus P_2$ block-diagonally on $k^{e_1}\oplus k^{e_2}$ with $P_1 v_1=p_{11}v_1$, $P_2 v_{e_1+1}=p_{11}v_{e_1+1}$, and $(v_r^{\mathsf T}G_3)\Psi_0\in k\cdot(v_r^{\mathsf T}G_3)$. Because $\widetilde\Phi'_1(0)$ and $\widetilde\Phi'_2(0)$ vary freely over the two complementary off-diagonal blocks, $1$-jet gluing reduces to the vanishing of the two diagonal blocks of $[\Psi_0,X]+G_3^{-1}\Phi'_3(0)G_3$; furthermore, since $\Psi_0=P_1\oplus P_2$ is block-diagonal, the off-diagonal entries $E_{e_1+1,e_1}$ and $E_{1,r}$ of $X$ do not enter the diagonal blocks of $[\Psi_0,X]$, which equal $[P_1,S_1+\tau_0 E_{1,1}]$ and $[P_2,S_2]$ for the nilpotent lower shifts $S_1:=\sum_{a=1}^{e_1-1}E_{a+1,a}$ and $S_2:=\sum_{a=e_1+1}^{r-1}E_{a+1,a}$. If $e_2\ge 2$, then $G_3^{-1}v_1=v_1+v_{e_1+1}$, $v_r^{\mathsf T}G_3=v_r^{\mathsf T}$, and $v_{e_1+1}^{\mathsf T}G_3=v_{e_1+1}^{\mathsf T}-v_1^{\mathsf T}$, so the two diagonal blocks read
\begin{gather*}
 [P_1,S_1+\tau_0 E_{1,1}]-\alpha_{1,e_1+1}E_{1,1}+\sum_{b=2}^{e_1}\alpha_{1,b}E_{1,b}\ =\ 0,\\
 [P_2,S_2]+\alpha_{1,e_1+1}E_{e_1+1,e_1+1}+\sum_{b=e_1+2}^{r-1}\alpha_{1,b}E_{e_1+1,b}+(\beta_{1,r}+\beta_{e_1+1,r})E_{e_1+1,r}+\sum_{a=e_1+2}^{r-1}\beta_{a,r}E_{a,r}\ =\ 0.
\end{gather*}
In the first equation, rows $2,\dots,e_1$ starting from column $e_1$ together with $P_1 v_1=p_{11}v_1$ force $P_1=p_{11}I_{e_1}$, and row $1$ then gives $\alpha_{1,e_1+1}=0$ and $\alpha_{1,2}=\dots=\alpha_{1,e_1}=0$. Substituting $\alpha_{1,e_1+1}=0$ into the second equation, vanishing outside row $e_1+1$ and column $r$ together with $P_2 v_{e_1+1}=p_{11}v_{e_1+1}$ makes $P_2$ upper-triangular Toeplitz with diagonal $p_{11}I_{e_2}$, entry $(e_1+1,e_1+1)$ gives $\Psi_{0,e_1+1,e_1+2}=0$ eliminating the first superdiagonal of $P_2$, and entry $(e_1+1,r)$ sets $\beta_{e_1+1,r}=-\beta_{1,r}$, leaving $p_{11}I_r$, the $e_1-1$ off-block parameters $\beta_{2,r},\dots,\beta_{e_1,r}$, $\beta_{1,r}$, the $e_2-2$ higher superdiagonals of $P_2$, and $t_3^2 E_{1,r}$, of total dimension $1+(e_1-1)+1+(e_2-2)+1=r$. If $e_2=1$, then $v_r^{\mathsf T}G_3=v_r^{\mathsf T}-v_1^{\mathsf T}$ forces $\Psi_{0,1,b}=0$ for $2\le b\le r-1$ and projects $G_3^{-1}\Phi'_3(0)G_3$ to $\beta_{1,r}E_{r,r}$ on the second block and to
\[
 [P_1,S_1]+\sum_{b=2}^{r-1}\alpha_{1,b}E_{1,b}-\beta_{1,r}E_{1,1}-\sum_{a=2}^{r-1}\beta_{a,r}E_{a,1}\ =\ 0
\]
on the first block. Entry $(r,r)$ gives $\beta_{1,r}=0$, row $1$ gives $\alpha_{1,2}=\dots=\alpha_{1,r-1}=0$, and modulo $p_{11}I_r$ vanishing of $[P_1,S_1]-\sum_{a=2}^{r-1}\beta_{a,r}E_{a,1}$ makes the $\{2,\dots,r-1\}^2$ subblock of $P_1$ lower-triangular Toeplitz of dimension $r-2$ with first column $(\beta_{2,r},\dots,\beta_{r-1,r})^{\mathsf T}$, giving dimension $(r-2)+1+1=r$ together with $p_{11}I_r$ and $t_3^2 E_{1,r}$.

Since $\{y\in\widetilde Q_{C,\cL_C}:h^0(C,\End V_y)\ge r\}$ is closed by upper semicontinuity and contains a dense open subset of the irreducible scheme $\widetilde Q_{C,\cL_C}$ by Proposition~\ref{prop:shatz} and Lemma~\ref{lem:add-open}, we have $h^0(C,\End V_y)\ge r$ everywhere on $\widetilde Q_{C,\cL_C}$, so $\{h^0(C,\End V_y)=r\}=\{h^0(C,\End V_y)\le r\}$ is open. Because $\{y\in U_{\mathrm{ev}}:\dd q_{\mathrm{ev},y}\text{ is surjective}\}$ and $\{h^0(C,\End V_y)=r\}$ both meet the irreducible divisor $\mathcal H_{i_0}$, their intersection $\mathcal H_{i_0}\cap\widetilde Q_{C,\cL_C}^{\mathrm{reg}}$ is nonempty and dense in $\mathcal H_{i_0}$. Combining Lemma~\ref{lem:quot-smooth}, Propositions~\ref{prop:theta-map}, \ref{prop:shatz}, and~\ref{prop:euclid-step}, and Lemmas~\ref{lem:add-open} and~\ref{lem:add-Dplus} proves Theorem~\ref{thm:main} in case~(c).
\end{proof}

\section{Nodal rational curves}\label{sec:nodal}

Assume throughout Propositions~\ref{prop:nodal-os} and~\ref{prop:nodal-strata}--\ref{prop:nodal-barth} that $C=\bigcup_{i=1}^n C_i$ lies in case~(b) of Lemma~\ref{lem:config}, with $\widetilde C_i\cong\mathbb P^1$ glued from $\infty_i=\{z_i^{-1}=0\}$ to $0_{i+1}=\{z_{i+1}=0\}$ for $i\in\mathbb Z/n\mathbb Z$, and put $r_0:=r/g_0$. When $n=1$, Proposition~\ref{prop:euclid-step} already proves Theorem~\ref{thm:main} for $g_0=1$ and reduces $g_0\ge 2$ to $r=g_0\ge 2$, so we assume $r=g_0\ge 2$ and $r_0=1$ whenever $n=1$. By Lemma~\ref{lem:twist-dual}(i), twist $\cV$ at the smooth points $x_i\in C_i^{\mathrm{reg}}(k)$ so that $1\le d_i\le r$ for all $1\le i\le n$; then $\mathcal A_C$ remains ample with $\deg_{C_i}\mathcal A_C\ge 3$ and $d_C=\sum_{i=1}^n d_i>0$ satisfies $d_0:=d_C/g_0\in\mathbb Z_{>0}$ with $\gcd(r_0,d_0)=1$. Let $\pi_{r_0}\colon\widehat C_0\to C$ be the $r_0$-fold cyclic \'etale cover with deck generator $\sigma$ sending $\widetilde C_j$ to $\widetilde C_{j+n}$, taking $\pi_1=\mathrm{id}_C$ when $r_0=1$.

When $n\ge 2$, choose $\varepsilon_1^\circ,\dots,\varepsilon_n^\circ\in\mathbb R$ summing to $0$ with $1,\varepsilon_1^\circ,\dots,\varepsilon_{n-1}^\circ$ $\mathbb Q$-linearly independent and
\[
 0\ <\ |\varepsilon_i^\circ|\ \ll\ \bigl(g_0 n^2 r d_0(1+\max_\nu d_\nu)\bigr)^{-1},
\]
taking $\varepsilon_1^\circ,\dots,\varepsilon_{n-1}^\circ<0<\varepsilon_n^\circ$ if $r\mid d_i$ for all $1\le i\le n$, and $\varepsilon_{i_0}^\circ>0$ for every $i_0$ with $r\mid d_{i_0}$ if some $j_1$ satisfies $r\nmid d_{j_1}$; put
\[
 \widetilde\mu_j^\circ\ :=\ -d_0\sum_{\nu=1}^j\Bigl(\frac{d_{\nu\bmod n}}{r d_0}+\varepsilon_{\nu\bmod n}^\circ\Bigr).
\]
For $n\ge 2$, the difference $\widetilde\mu_j^\circ-\widetilde\mu_{\ell-1}^\circ$ is irrational when $j\not\equiv\ell-1\pmod n$ by $\mathbb Q$-linear independence of $1,\varepsilon_1^\circ,\dots,\varepsilon_{n-1}^\circ$, making $\{-r_0\widetilde\mu_0^\circ\}=0$ and $\{-r_0\widetilde\mu_1^\circ\},\dots,\{-r_0\widetilde\mu_{n-1}^\circ\}\in(0,1)$ pairwise distinct; it equals $-a d_0/r_0\notin\mathbb Z$ when $j-(\ell-1)=a n$ with $r_0\nmid a$ by $\sum_{i=1}^n\varepsilon_i^\circ=0$ and $\gcd(r_0,d_0)=1$, and remains fixed at $-m d_0\in\mathbb Z$ across all zero-sum tuples when $j-(\ell-1)=m r_0 n$. We may therefore choose rational numbers $\varepsilon_1,\dots,\varepsilon_n\in\mathbb Q$ summing to $0$ sufficiently close to $\varepsilon_1^\circ,\dots,\varepsilon_n^\circ$ when $n\ge 2$ so as to preserve the signs and bounds on $\varepsilon_i^\circ$ together with every non-integrality relation and floor value of $\widetilde\mu_j^\circ-\widetilde\mu_{\ell-1}^\circ$ and the strict ordering of $\{-r_0\widetilde\mu_0^\circ\},\dots,\{-r_0\widetilde\mu_{n-1}^\circ\}$, and we set $\varepsilon_1=\varepsilon_1^\circ:=0$ when $n=1$. Put
\[
 \tilde\beta_j\ :=\ \frac{d_{j\bmod n}}{r d_0}+\varepsilon_{j\bmod n}\ \in\ \mathbb Q_{>0}
\]
on the components $\widetilde C_j$ of $\widehat C_0$ for $j\in\mathbb Z/r_0 n\mathbb Z$, pick an integer $N_0\ge 1$ with $N_0 d_0\tilde\beta_j\in\mathbb Z$ for all $j$ and $\widehat L_{\mathrm{pol}}\in\Pic(\widehat C_0)$ of multidegree $(N_0 d_0\tilde\beta_j)$, and let $(\widehat J,\widehat{\mathcal U})$ be Esteves' fine compactified Jacobian $\widehat J:=\overline J_{\widehat E}^{-d_0}(\widehat C_0)$ with universal torsion-free sheaf $\widehat{\mathcal U}$ formed with the $\langle\sigma\rangle$-equivariant locally free polarization sheaf
\[
 \widehat E\ :=\ \Bigl(\bigoplus_{a=0}^{r_0-1}(\sigma^a)^*\widehat L_{\mathrm{pol}}\Bigr)\ \oplus\ \cO_{\widehat C_0}^{\oplus r_0(N_0-1)}
\]
of rank $r_0 N_0$, satisfying $\chi(\widehat C_0,I\ot\widehat E)=0$ for $\chi(\widehat C_0,I)=-d_0$, and normalized weights $\tilde\beta_j$. Write $\sigma_{\widehat J}$ for the induced deck action of $\sigma$ on $\widehat J$, and when $g_0\ge 2$ write $U_{\mathrm{OS}}\subseteq\widetilde Q_{C,\cL_C}^{\mathrm{bal}}$ for the balanced Oda--Seshadri locus where $V_y\cong\bigoplus_{\alpha=1}^{g_0}\pi_{r_0*}\widehat L_\alpha$ with $\widehat L_1^\vee,\dots,\widehat L_{g_0}^\vee\in\widehat J^{\mathrm{reg}}$ lying in pairwise distinct $\langle\sigma_{\widehat J}\rangle$-orbits.

\begin{proposition}\label{prop:nodal-os}
\leavevmode\makeatletter\@beginparpenalty=10000\makeatother
\begin{enumerate}
\item[\rm(i)] For every $g_0\ge 1$, the scheme $\widehat J$ is a nodal $r_0 n$-cycle with free deck action $\sigma_{\widehat J}$, descending $(\pi_{r_0}\times\mathrm{id}_{\widehat J})_*\widehat{\mathcal U}$ to a $J_{\mathrm{test}}$-flat family $\mathcal U$ of torsion-free sheaves of multirank $(r_0,\dots,r_0)$ and Euler characteristic $-d_0$ over $J_{\mathrm{test}}:=\widehat J/\langle\sigma_{\widehat J}\rangle\cong C$.
\item[\rm(ii)] One has $h^0(C,\End V_y)\ge g_0$ everywhere on $\widetilde Q_{C,\cL_C}$, and $\{y\in\widetilde Q_{C,\cL_C}:h^0(C,\End V_y)=g_0\}$ is a nonempty dense open subscheme of $\widetilde Q_{C,\cL_C}$.
\item[\rm(iii)] When $g_0\ge 2$, the fiber determinant class $\mathcal L_{\Theta,0}$ of $(J_{\mathrm{test}},\mathcal U)$ has nonnegative component degrees summing to $g_0$, and the $\Theta$-determinant morphism $q_C\colon U_\Theta\to\mathbb P^{g_0-1}$ satisfies $\emptyset\neq U_{\mathrm{OS}}\subseteq\widetilde Q_{C,\cL_C}^{\mathrm{bal}}\cap\widetilde Q_{C,\cL_C}^{\mathrm{reg}}$.
\end{enumerate}
\end{proposition}

\begin{proof}
When $r_0 n=1$, $\widehat C_0=C$ is irreducible and has no proper nonempty subcurve; when $r_0 n\ge 2$, for any proper nonempty subcurve $Z\subsetneq\widehat C_0$ containing $m_i\in\{0,\dots,r_0\}$ lifts of $C_i$, $\mathbb Q$-linear independence of $1,\varepsilon_1^\circ,\dots,\varepsilon_{n-1}^\circ$ forces $m_1=\dots=m_n=:m_Z\in\{1,\dots,r_0-1\}$ whenever $-d_0\sum_{\widetilde C_j\subseteq Z}(d_{j\bmod n}/(r d_0)+\varepsilon_{j\bmod n}^\circ)\in\mathbb Q$, in which case $-m_Z d_0/r_0\notin\mathbb Z$ by $\gcd(r_0,d_0)=1$. By our choice of $(\varepsilon_1,\dots,\varepsilon_n)\in\mathbb Q^n$ close to $(\varepsilon_1^\circ,\dots,\varepsilon_n^\circ)$, no proper nonempty subcurve of $\widehat C_0$ has integral $\widehat E$-weight $-d_0\sum_{\widetilde C_j\subseteq Z}\tilde\beta_j$ for degree $-d_0$, and $\widehat J=\overline J_{\widehat E}^{-d_0}(\widehat C_0)$ is a nodal $r_0 n$-cycle realized as a principal $\mathrm{PGL}_{\widehat N}$-quotient $\Omega\to\widehat J$ of an open Quot subscheme $\Omega$ formed with an ample pullback polarization $\widehat{\mathcal A}=\pi_{r_0}^*\mathcal A_C^{\ot m_1}$ \cite[Thms.~A, B]{Est}. Choose $L_1\in\Pic(C)$ of total degree $1$ and integers $a_0,a_1\in\mathbb Z$ with $a_0(-d_0)+a_1(r_0-d_0)=1$ by $\gcd(r_0,d_0)=1$. Then the $(\GL_{\widehat N}\times\langle\sigma\rangle)$-equivariant invertible sheaf
\[
 \mathcal B\ :=\ \bigl(\det Rp_{2*}\widehat{\mathcal U}_\Omega\bigr)^{\ot a_0}\ot\bigl(\det Rp_{2*}(\widehat{\mathcal U}_\Omega\ot p_1^*\pi_{r_0}^*L_1)\bigr)^{\ot a_1}
\]
on $\Omega$ has central $\mathbb G_m$-weight $1$, so $\widehat{\mathcal U}_\Omega\ot p_\Omega^*\mathcal B^{-1}$ descends to a $\langle\sigma\times\sigma_{\widehat J}\rangle$-equivariant universal rank-$1$ torsion-free sheaf $\widehat{\mathcal U}$ on $\widehat C_0\times\widehat J$. Put $\widetilde\mu_j:=-d_0\sum_{\nu=1}^j\tilde\beta_\nu$; on any proper connected subchain $Z=\bigcup_{j=a}^b\widetilde C_j\subsetneq\widehat C_0$ of arithmetic genus $0$, $\widehat E$-stability $\chi(Z,I|_Z\ot\widehat E|_Z)>0$ for $I\in\Pic^{-d_0}(\widehat C_0)$ reads $\deg_Z(I)+1>\widetilde\mu_b-\widetilde\mu_{a-1}$, cutting out the $r_0 n$ Oda--Seshadri multidegrees $\mathbf e^{[\ell]}$ \cite{OS} of $\widehat J^{\mathrm{reg}}$ for $1\le\ell\le r_0 n$, where
\[
 e_j^{[\ell]}\ :=\ \bigl\lfloor\widetilde\mu_j-\widetilde\mu_{\ell-1}\bigr\rfloor-\bigl\lfloor\widetilde\mu_{j-1}-\widetilde\mu_{\ell-1}\bigr\rfloor.
\]
Because $\sigma^*$ shifts the cyclic thresholds $\{-\widetilde\mu_{\ell-1}\}\in\mathbb R/\mathbb Z$ ordering $\widehat J$ by $-d_0/r_0\pmod 1$ with $\gcd(r_0,d_0)=1$, $\sigma_{\widehat J}$ acts on the $r_0 n$-cycle $\widehat J$ by an orientation-preserving rotation of order $r_0$ fixing neither components nor nodes. Hence $\widehat J\to J_{\mathrm{test}}=\widehat J/\langle\sigma_{\widehat J}\rangle$ is a finite \'etale $\mathbb Z/r_0\mathbb Z$-torsor in every characteristic onto a nodal $n$-cycle $J_{\mathrm{test}}\cong C$, along which $(\pi_{r_0}\times\mathrm{id}_{\widehat J})_*\widehat{\mathcal U}$ descends by \'etale descent to $\mathcal U$, proving~(i).

Writing $Y_j:=-r_0\widetilde\mu_j=\sum_{\nu=1}^j(d_{\nu\bmod n}/g_0+r_0 d_0\varepsilon_{\nu\bmod n})$ and $\theta_j:=\{Y_j\}\in[0,1)$ for $j\ge 0$, we have $Y_{j+a n}=Y_j+a d_0$ and $\theta_{j+a n}=\theta_j$; in $\sum_{a=0}^{r_0-1}(-e_{i+a n}^{[s]})$, writing $-a d_0=q_a r_0+r_a$ with $0\le r_a<r_0$ cancels $q_a$ between $\lfloor\widetilde\mu_{i-1+a n}-\widetilde\mu_{s-1}\rfloor$ and $\lfloor\widetilde\mu_{i+a n}-\widetilde\mu_{s-1}\rfloor$ while $r_a$ runs over $\{0,\dots,r_0-1\}$, so Hermite's floor identity and $-\lfloor Y_{s-1}-Y_i\rfloor=\lfloor Y_i\rfloor-\lfloor Y_{s-1}\rfloor+\mathbf 1_{\theta_i>\theta_{s-1}}$ give, for $\widehat L^\vee\in\Pic^{\mathbf e^{[s]}}(\widehat C_0)$, the component degrees of $\pi_{r_0*}\widehat L$:
\[
 D_i^{[s]}\ =\ \sum_{a=0}^{r_0-1}(-e_{i+a n}^{[s]})\ =\ \lfloor Y_{s-1}-Y_{i-1}\rfloor-\lfloor Y_{s-1}-Y_i\rfloor\ =\ \lfloor Y_i\rfloor-\lfloor Y_{i-1}\rfloor+\mathbf 1_{\theta_i>\theta_{s-1}}-\mathbf 1_{\theta_{i-1}>\theta_{s-1}}
\]
for $1\le i\le n$. For $n\ge 2$, order $0=\theta_{\pi(0)}<\theta_{\pi(1)}<\cdots<\theta_{\pi(n-1)}<\theta_{\pi(n)}:=1$ and set $\Delta_u:=\theta_{\pi(u+1)}-\theta_{\pi(u)}$, so $\sum_{u=0}^{n-1}\Delta_u D_i^{[\pi(u)+1]}=d_i/g_0+r_0 d_0\varepsilon_i$. Since $g_0 Y_i=\sum_{\nu=1}^i d_\nu+r d_0\sum_{\nu=1}^i\varepsilon_\nu$ lies within $\delta:=n r d_0\max_\nu|\varepsilon_\nu|\ll 1/4$ of $\mathbb Z$, each $g_0\theta_{\pi(u)}$ lies within $\delta$ of $\operatorname{round}(g_0\theta_{\pi(u)})\in\{0,\dots,g_0\}$, and
\[
 c_u\ :=\ \operatorname{round}(g_0\Delta_u)\ =\ \operatorname{round}(g_0\theta_{\pi(u+1)})-\operatorname{round}(g_0\theta_{\pi(u)})\ \in\ \mathbb Z_{\ge 0}
\]
satisfies $\sum_{u=0}^{n-1}c_u=g_0$ and $|c_u-g_0\Delta_u|\le 2\delta$. Together with $|r d_0\varepsilon_i|\le\delta$ and $0\le D_i^{[\pi(u)+1]}\le 1+\max_\nu d_\nu$, this yields
\[
 \Bigl|\sum_{u=0}^{n-1}c_u D_i^{[\pi(u)+1]}-d_i\Bigr|\ \le\ 2n\delta(1+\max_\nu d_\nu)+\delta\ <\ 1,
\]
whence $\sum_{u=0}^{n-1}c_u D_i^{[\pi(u)+1]}=d_i$ for all $1\le i\le n$, while we set $c_0:=g_0$ when $n=1$. Because $\widetilde\mu_{i-1+a n}-\widetilde\mu_{i+a n}=d_i/r+d_0\varepsilon_i$, each degree $-e_{i+a n}^{[s]}$ lies in $\{q_i,q_i+1\}$ when $\bar d_i>0$ or when $\bar d_i=0$ and $\varepsilon_i>0$, and in $\{q_i-1,q_i\}$ when $\bar d_i=0$ and $\varepsilon_i<0$; since the $r$ lift degrees over the $g_0$ summands sum to $d_i$, every summand with $c_u>0$ has degree $q_i$ on all $r_0$ lifts whenever $\bar d_i=0$, and the direct sum is balanced on every $C_i$. Concentrating holonomy $\lambda\in k^\times$ at one node of $\widehat C_0$ pushes forward to a cyclic permutation node matrix of determinant $(-1)^{r_0-1}\lambda$ on $C$, so $\mathrm{Nm}_{\pi_{r_0}}\colon\Pic^{\mathbf 0}(\widehat C_0)\xrightarrow{\sim}\Pic^{\mathbf 0}(C)$ is an isomorphism of holonomy degree $1$, and we may choose $\widehat L_1^\vee,\dots,\widehat L_{g_0}^\vee$ from these $g_0$ components of $\widehat J^{\mathrm{reg}}$ with pairwise distinct images $\bar z_1,\dots,\bar z_{g_0}\in J_{\mathrm{test}}^{\mathrm{reg}}$ and $V_{y_0}=\bigoplus_{\alpha=1}^{g_0}\pi_{r_0*}\widehat L_\alpha$ defining a point $y_0\in\widetilde Q_{C,\cL_C}^{\mathrm{bal}}$, which shows $U_{\mathrm{OS}}\neq\emptyset$ when $g_0\ge 2$.

Now let $y\in\widetilde Q_{C,\cL_C}^{\mathrm{bal}}$ be any point with $V_y\cong\bigoplus_{\alpha=1}^{g_0}\pi_{r_0*}\widehat L_\alpha$ and $z_\alpha:=[\widehat L_\alpha^\vee]\in\widehat J^{\mathrm{reg}}$ having pairwise distinct images $\bar z_1,\dots,\bar z_{g_0}\in J_{\mathrm{test}}^{\mathrm{reg}}$, covering $y=y_0$ when $g_0=1$ and every $y\in U_{\mathrm{OS}}$ when $g_0\ge 2$. For any $\bar z\in J_{\mathrm{test}}(k)$ lifted to $z\in\widehat J(k)$, the projection formula and Galois base change along $\pi_{r_0}$ give
\[
 (\pi_{r_0*}\widehat L_\alpha)\ot\mathcal U_{\bar z}\ \cong\ \bigoplus_{a=0}^{r_0-1}\pi_{r_0*}\bigl(\widehat L_\alpha\ot(\sigma^a)^*I_z\bigr).
\]
Because $\widehat E$ is $\langle\sigma\rangle$-equivariant and every fiber $I_z$ for $z\in\widehat J(k)$, including the non-locally-free boundary nodes of $\widehat J$, is strictly $\widehat E$-stable of Euler characteristic $-d_0$, we have
\[
 H^0\bigl(\widehat C_0,\widehat L_\alpha\ot(\sigma^a)^*I_z\bigr)\ \cong\ \Hom_{\widehat C_0}\bigl(\widehat L_\alpha^\vee,(\sigma^a)^*I_z\bigr)\ =\ 0
\]
and hence $H^1(\widehat C_0,\widehat L_\alpha\ot(\sigma^a)^*I_z)=0$ by $\chi(\widehat C_0,\widehat L_\alpha\ot(\sigma^a)^*I_z)=0$ unless $(\sigma^a)^*I_z\cong\widehat L_\alpha^\vee$, which occurs only when $\sigma_{\widehat J}^{-a}(z)=z_\alpha\in\widehat J^{\mathrm{reg}}$. Taking $z=z_\beta$ gives $h^0(C,\End V_y)=g_0$. When $g_0=1$, $k\cdot\mathrm{id}_{V_{y'}}\subseteq H^0(C,\End V_{y'})$ gives $h^0(C,\End V_{y'})\ge 1$ everywhere on $\widetilde Q_{C,\cL_C}$, so $\{h^0(C,\End V_{y'})=1\}=\{h^0(C,\End V_{y'})\le 1\}$ is open by upper semicontinuity, contains $y_0$, and is dense in $\widetilde Q_{C,\cL_C}$ by Proposition~\ref{prop:shatz}. When $g_0\ge 2$, acyclicity for $\sigma_{\widehat J}^{-a}(z)\neq z_\alpha$ keeps $\Theta_{\pi_{r_0*}\widehat L_\alpha}$ nonvanishing on $J_{\mathrm{test}}\setminus\{\bar z_\alpha\}$, including all nodes of $J_{\mathrm{test}}$, and keeps the $a\neq 0$ summands acyclic at $\bar z_\alpha$, while on the component of $z_\alpha$ the $a=0$ factor $\widehat L_\alpha\ot I_z$ has multidegree $\mathbf 0$ on $\widehat C_0$ and single-node complex $1-\lambda_\alpha^{-1}\lambda$ giving a simple zero at $\bar z_\alpha$; hence
\[
 Z(\Theta_{V_y})\ =\ \sum_{\alpha=1}^{g_0}\bar z_\alpha\ \subset\ J_{\mathrm{test}}^{\mathrm{reg}},
\]
and $\mathcal L_{\Theta,0}$ has nonnegative component degrees summing to $g_0$. Varying $(\bar z_1,\dots,\bar z_{g_0})$ along the smooth $(g_0-1)$-dimensional fixed-determinant slice of pairwise distinct points in $J_{\mathrm{test}}^{\mathrm{reg}}$ recovers each first-order variation $\bar z_\alpha+\varepsilon\dot{\bar z}_\alpha$ over $k[\varepsilon]/(\varepsilon^2)$ from the zero subscheme of $\Theta$, so $\dd q_{C,y}$ is surjective and $y\in\widetilde Q_{C,\cL_C}^{\mathrm{bal}}\cap\widetilde Q_{C,\cL_C}^{\mathrm{reg}}$ for every $y\in U_{\mathrm{OS}}$, proving~(iii). Since $\widetilde Q_{C,\cL_C}^{\mathrm{reg}}\subseteq\{h^0(C,\End V_{y'})=g_0\}$ is nonempty and open by Proposition~\ref{prop:theta-map} and hence dense in the irreducible scheme $\widetilde Q_{C,\cL_C}$ by Proposition~\ref{prop:shatz}, upper semicontinuity implies $\{y'\in\widetilde Q_{C,\cL_C}:h^0(C,\End V_{y'})\ge g_0\}=\widetilde Q_{C,\cL_C}$, so $\{h^0(C,\End V_{y'})=g_0\}=\{h^0(C,\End V_{y'})\le g_0\}$ is open, nonempty, and dense in $\widetilde Q_{C,\cL_C}$, proving~(ii).
\end{proof}

\begin{lemma}\label{lem:antipodal-parity}
Let $\widehat C$ be a nodal $2M$-cycle of smooth rational curves for an integer $M\ge 1$, and let $\mathcal N\in\Pic(\widehat C)$ be an invertible sheaf whose multidegree $(e_j)_{j\in\mathbb Z/2M\mathbb Z}$ is nonzero and satisfies $e_{j+M}=-e_j$ for all $j$. Then
\[
 h^0(\widehat C,\mathcal N)\ \equiv\ \sum_{j=1}^M e_j - 1 \pmod 2.
\]
In particular, $h^0(\widehat C,\mathcal N)$ is even when $\sum_{j=1}^M e_j$ is odd; when $\sum_{j=1}^M e_j$ is even, $h^0(\widehat C,\mathcal N)\ge 1$ is odd, with $h^0(\widehat C,\mathcal N)=1$ if and only if, after contracting zero-degree components, $\mathcal N$ has a unique maximal positive interval of degree $2$, its antipodal maximal negative interval of degree $-2$, and all other maximal intervals of degree $\pm 1$.
\end{lemma}

\begin{proof}
Because $\mathcal N$ is trivial on every degree-zero component and $(e_j)\neq 0$, contracting antipodal pairs of components with $e_j=0$ preserves $h^0(\widehat C,\mathcal N)$ and the contiguous half-cycle sum $\sum_{j=1}^M e_j$, producing a nodal $2M'$-cycle for some $M'\ge 1$ on which $e_j\neq 0$ everywhere and $e_{j+M'}=-e_j$. Global sections of $\mathcal N$ vanish on all negative-degree components and therefore vanish at both boundary nodes of each maximal positive interval $I$, contributing $(\sum_{j\in I}e_j)-1\ge 0$ to $h^0(\widehat C,\mathcal N)$. Since $e_{1+M'}=-e_1$, the signs alternate an odd number of times along $\{1,\dots,1+M'\}$ and the same odd number of times along $\{1+M',\dots,2M',1\}$, yielding an odd number $C_+$ of maximal positive intervals of total degree
\[
 S_+\ :=\ \sum_{e_j>0}e_j\ =\ \sum_{j=1}^{M'}|e_j|\ \equiv\ \sum_{j=1}^{M'}e_j\ =\ \sum_{j=1}^M e_j \pmod 2.
\]
Thus $h^0(\widehat C,\mathcal N)=S_+-C_+=\sum_I((\sum_{j\in I}e_j)-1)\ge 0$ satisfies $h^0(\widehat C,\mathcal N)\equiv\sum_{j=1}^M e_j-1\pmod 2$, and when $\sum_{j=1}^M e_j$ is even, $S_+-C_+=1$ holds precisely when one maximal positive interval has degree $2$, its antipode has degree $-2$, and every remaining maximal interval has degree $\pm 1$.
\end{proof}

When $g_0\ge 2$, write $\bar C_\ell\subset J_{\mathrm{test}}$ for the image component of $\overline{\Pic^{\mathbf e^{[\ell]}}(\widehat C_0)}\subset\widehat J$, onto which the \'etale quotient $\widehat J\to J_{\mathrm{test}}$ restricts to an isomorphism $\overline{\Pic^{\mathbf e^{[\ell]}}(\widehat C_0)}\xrightarrow{\sim}\bar C_\ell\cong\mathbb P^1$ whenever $n\ge 2$, let $F_2$ be the nontrivial self-extension of $\cO_{\widehat C_0}$, and let $\pi_{2r_0}=\pi_{r_0}\circ p_2\colon\widehat C_1\to C$ be the $2r_0$-fold cyclic \'etale cover with deck generator $\tilde\sigma$ sending $\widetilde C_j$ to $\widetilde C_{j+n}$ and antipodal involution $\tilde\tau:=\tilde\sigma^{r_0}$.

\begin{proposition}\label{prop:nodal-strata}
Assume $g_0\ge 2$. One has
\[
 \codim_{\widetilde Q_{C,\cL_C}}\bigl(\{y\in\widetilde Q_{C,\cL_C}:h^0(C,\End V_y)>g_0\}\bigr)\ \ge\ 2,
\]
and $U_{\mathrm{OS}}\subseteq\widetilde Q_{C,\cL_C}^{\mathrm{bal}}\cap\widetilde Q_{C,\cL_C}^{\mathrm{reg}}$ is the unique band stratum of $\widetilde Q_{C,\cL_C}^{\mathrm{bal}}$ of dimension $N_C^2-1$. Every codimension-one band stratum of $\widetilde Q_{C,\cL_C}^{\mathrm{bal}}$ satisfies $h^0(C,\End V)=g_0$ and consists of bundles $V\cong V_1\oplus\bigoplus_{\alpha=3}^{g_0}W_\alpha$ with $W_\alpha=\pi_{r_0*}\widehat L_\alpha$ of endomorphism dimension $1$, $\dim_k\End_C(V_1)=2$, vanishing $\Hom_C$ and $\Ext^1_C$ between distinct summands, and either:
\begin{enumerate}
\item[\rm(i)] $V_1\cong\pi_{r_0*}(\widehat L_1\ot F_2)$ for some $\widehat L_1\in\Pic^{d_0}(\widehat C_0)$; or
\item[\rm(ii)] $V_1\cong\pi_{2r_0*}\widetilde L$ indecomposable for some $\widetilde L\in\Pic^{2d_0}(\widehat C_1)$ such that $(\tilde\tau^*\widetilde L)^{-1}\ot\widetilde L$ has nonzero multidegree in $\{-1,0,1\}^{2r_0 n}$ and $h^0(\widehat C_1,(\tilde\tau^*\widetilde L)^{-1}\ot\widetilde L)=1$.
\end{enumerate}
\end{proposition}

\begin{proof}
By the classification of vector bundles on nodal cycles \cite{DG,BD} and \cite[Thm.~19]{BBDG}, local freeness excludes string summands and non-cyclic band words: every $V$ decomposes into $m\ge 1$ primary band summands
\[
 V_{\mathrm{band},\alpha}\ =\ \bigoplus_{j=1}^{t_\alpha}B(w_\alpha,m_{\alpha,j},\lambda_\alpha)
\]
with distinct pairs $(w_\alpha,\lambda_\alpha)$ and continuous holonomy parameters $\lambda_\alpha\in k^\times$, where each indecomposable summand $B(w_\alpha,m_{\alpha,j},\lambda_\alpha)\cong\pi_{s_\alpha*}(L_\alpha\ot F_{m_{\alpha,j}})$ of rank $s_\alpha m_{\alpha,j}$ is pushed forward from a line bundle $L_\alpha$ twisted by the rank-$m_{\alpha,j}$ unipotent self-extension $F_{m_{\alpha,j}}$ of $\cO_{\widehat C}$ along the $s_\alpha$-fold cyclic \'etale cover $\pi_{s_\alpha}\colon\widehat C\to C$. Because $\sum_{\alpha,j}s_\alpha m_{\alpha,j}=r$ bounds $1\le s_\alpha,m_{\alpha,j}\le r$ while global generation of $V\ot\mathcal A_C$ bounds the degree of $L_\alpha$ on every component of $\widehat C$ over $C_i$ below by $-\deg_{C_i}\mathcal A_C$ and fixed total degree $\sum_{\alpha,j}m_{\alpha,j}\deg_{\widehat C}(L_\alpha)=d_C$ then bounds every component degree above, only finitely many discrete band types occur on $\widetilde Q_{C,\cL_C}$. Choosing the cover degree $s_\alpha\ge 1$ minimal for each indecomposable band summand ensures that the multidegree of $L_\alpha$ on $\widehat C$ has trivial stabilizer in $\mathbb Z/s_\alpha\mathbb Z$. Otherwise, surjectivity of $\mu\mapsto\mu^{d'}$ on $\mathbb G_m$ over $k$ would write $L_\alpha\cong p_{d'}^*\bar L$ along an intermediate $d'$-fold cyclic \'etale cover $p_{d'}\colon\widehat C\to\widehat C'$ with $d'\ge 2$, and in $\pi_{s_\alpha*}(L_\alpha\ot F_m)\cong\pi_{s'*}(\bar L\ot p_{d'*}F_m)$ the block-companion holonomy of $p_{d'*}F_m$ has a $1$-dimensional eigenspace at each $d'$-th root of unity in $k^\times$, either splitting when $d'$ is not a power of $\operatorname{char}(k)$ or reducing to $\bar F_{d' m}$ on $\widehat C'$ when $d'$ is a power of $\operatorname{char}(k)$.

Fixing one representative multidegree on the $s_\alpha$-fold cover $\widehat C_{s_\alpha}$ for each band word $w_\alpha$, fixing $\det V\cong\cL_C$ in $\Pic^{\mathbf d}(C)\cong\mathbb G_m$ fixes a nontrivial positive-exponent product of $\lambda_1,\dots,\lambda_m$, leaving a reduced parameter space of dimension $m-1$ in every characteristic. Stratifying this parameter space into finitely many locally closed reduced pieces of constant $h^0(C,\End V)$ and forming the $\GL_{N_C}$-frame bundle of dimension at most $(m-1)+N_C^2$, whose classifying morphism to $\widetilde Q_{C,\cL_C}$ has fibers of dimension at least $\dim\Aut_C(V)=h^0(C,\End V)$, bounds each piece codimension below by $h^0(C,\End V)-m$. When the slopes of the primary summands are not all equal, grouping equal-slope summands into $t\ge 2$ blocks $\bar V_1,\dots,\bar V_t$ of ranks $\bar R_u$ and degrees $\bar D_u$ with $\bar D_1/\bar R_1>\cdots>\bar D_t/\bar R_t$ gives $\dim_k\Hom_C(\bar V_v,\bar V_u)\ge\chi(C,\mathcal Hom(\bar V_v,\bar V_u))=\bar R_v\bar D_u-\bar R_u\bar D_v\ge 1$ for $1\le u<v\le t$, so
\[
 h^0(C,\End V)-m\ \ge\ \sum_{1\le u<v\le t}(\bar R_v\bar D_u-\bar R_u\bar D_v),
\]
which is at least $3$ when $t\ge 3$ and equals $r\bar D_1-\bar R_1 d_C\ge g_0\ge 2$ when $t=2$ by $g_0\mid(r\bar D_1-\bar R_1 d_C)>0$.

When all primary summands have slope $d_0/r_0$, finite \'etale duality $(\pi_{s_\alpha*}E)^\vee\cong\pi_{s_\alpha*}(E^\vee)$ and base change on $\widehat C_{s_\alpha}\times_C\widehat C_{s_\beta}\cong\bigsqcup_{c=0}^{g-1}\widehat C_S$, where $g:=\gcd(s_\alpha,s_\beta)$ and $S:=\operatorname{lcm}(s_\alpha,s_\beta)$ with projections $q_\alpha,q_\beta$, yield in every characteristic
\[
 \Hom_C\bigl(\pi_{s_\alpha*}(L_\alpha\ot F_{m_1}),\pi_{s_\beta*}(L_\beta\ot F_{m_2})\bigr)\ \cong\ \bigoplus_{c=0}^{g-1}H^0\bigl(\widehat C_S,\mathcal N_c\ot\mathcal E_c\bigr),
\]
where $\mathcal N_c:=((\tilde\sigma^c)^*q_\alpha^*L_\alpha)^{-1}\ot q_\beta^*L_\beta$ has total degree $0$ and $\mathcal E_c:=((\tilde\sigma^c)^*q_\alpha^*F_{m_1})^\vee\ot q_\beta^*F_{m_2}$ is an iterated extension of $\cO_{\widehat C_S}$. Whenever $\mathcal N_c$ has nonzero multidegree, on every component $\widetilde C_j$ of negative degree for $\mathcal N_c$ the restriction $(\mathcal N_c\ot\mathcal E_c)|_{\widetilde C_j}$ is an iterated extension of a negative-degree line bundle and has $H^0=0$, so global sections vanish on all negative-degree components and restrict to the complementary forest $T'$ twisted down at its boundary nodes, where $H^1(T',\cO_{T'})=0$ splits $\mathcal E_c|_{T'}$ trivially and makes $h^0$ independent of all holonomies. By triviality of the multidegree stabilizers in $\mathbb Z/s_\alpha\mathbb Z$ and $\mathbb Z/s_\beta\mathbb Z$, $\mathcal N_c$ has zero multidegree only when $s_\alpha=s_\beta$, $w_\alpha=w_\beta$, and $c=0$: for $\alpha=\beta$ this gives $\mathcal N_0\cong\cO_{\widehat C_{s_\alpha}}$ and $\Hom_{\widehat C_{s_\alpha}}(F_{m_1},F_{m_2})$ independent of $\lambda_\alpha$, whereas for $\alpha\neq\beta$ we have $\lambda_\alpha\neq\lambda_\beta$, giving $H^0(\widehat C_{s_\alpha},\mathcal N_0)=0$ and hence $H^0(\widehat C_{s_\alpha},\mathcal N_0\ot\mathcal E_0)=0$. Thus $h^0(C,\End V)$ is constant on each equal-slope band stratum. Moreover, $(\deg L_\alpha)/s_\alpha=d_0/r_0$ and $\gcd(r_0,d_0)=1$ imply $r_0\mid s_\alpha$ and $r_0\mid R_\gamma$ for each primary summand rank $R_\gamma$, so $m\le g_0$. Any equal-slope stratum with $h^0(C,\End V)>g_0$ and $m\le g_0-1$ has codimension at least $h^0(C,\End V)-m\ge 2$. When $m=g_0$, each $V_{\mathrm{band},\alpha}$ has rank $s_\alpha m_{\alpha,1}=r_0$, forcing $s_\alpha=r_0$ and $t_\alpha=m_{\alpha,1}=1$, so $V=\bigoplus_{\alpha=1}^{g_0}W_\alpha$ with $W_\alpha=\pi_{r_0*}\widehat L_\alpha$ for $\widehat L_\alpha\in\Pic^{d_0}(\widehat C_0)$. Serre duality and $\chi(C,\mathcal Hom(W_\alpha,W_\beta))=0$ give $\dim_k\Hom_C(W_\alpha,W_\beta)=\dim_k\Hom_C(W_\beta,W_\alpha)$ for $\alpha\neq\beta$, and adjunction gives
\[
 \End_C(W_\alpha)\ \cong\ \bigoplus_{a\in\mathbb Z/r_0\mathbb Z}H^0\bigl(\widehat C_0,((\sigma^a)^*\widehat L_\alpha)^{-1}\ot\widehat L_\alpha\bigr),
\]
where $a=0$ contributes $1$ and opposite classes $a\neq -a$ contribute equal dimensions by Serre duality. If $2\mid r_0$, then $\gcd(r_0,d_0)=1$ makes $d_0$ odd, so $((\sigma^{r_0/2})^*\widehat L_\alpha)^{-1}\ot\widehat L_\alpha$ cannot have zero multidegree as $d_0$ is not twice an integer, and applying Lemma~\ref{lem:antipodal-parity} on the $2(r_0 n/2)$-cycle $\widehat C_0$ with half-cycle degree sum congruent to $d_0\equiv 1\pmod 2$ shows that its $H^0$ is even. Thus $\dim_k\End_C(W_\alpha)$ is odd, $h^0(C,\End V)>g_0$ implies $h^0(C,\End V)\ge g_0+2$, and $\codim_{\widetilde Q_{C,\cL_C}}(\{y:h^0(C,\End V_y)>g_0\})\ge 2$.

Since $h^0(C,\End V)\ge g_0$ everywhere on $\widetilde Q_{C,\cL_C}$ by Proposition~\ref{prop:nodal-os}(ii), any band stratum of codimension at most $1$ in $\widetilde Q_{C,\cL_C}^{\mathrm{bal}}$ has equal slopes $d_0/r_0$, constant $h^0(C,\End V)=g_0$, and $m\in\{g_0,g_0-1\}$. When $n\ge 2$, summing the formula for $D_i^{[\pi(u)+1]}$ in Proposition~\ref{prop:nodal-os} over $1\le i\le\pi(v)$ gives $\sum_{i=1}^{\pi(v)}D_i^{[\pi(u)+1]}=\lfloor Y_{\pi(v)}\rfloor+\mathbf 1_{u<v}$, so any multiplicities $(c'_0,\dots,c'_{n-1})\in\mathbb Z_{\ge 0}^n$ summing to $g_0$ with $\sum_{u=0}^{n-1}c'_u D_i^{[\pi(u)+1]}=d_i$ satisfy
\[
 \sum_{u=0}^{v-1}c'_u\ =\ \sum_{i=1}^{\pi(v)}d_i-g_0\lfloor Y_{\pi(v)}\rfloor\qquad(1\le v\le n-1)
\]
and equal $(c_0,\dots,c_{n-1})$. Thus $U_{\mathrm{OS}}$ is a single band stratum of dimension $(g_0-1)+(N_C^2-g_0)=N_C^2-1$ contained in $\widetilde Q_{C,\cL_C}^{\mathrm{bal}}\cap\widetilde Q_{C,\cL_C}^{\mathrm{reg}}$ by Proposition~\ref{prop:nodal-os}(iii); since Krull--Schmidt uniqueness makes the map from the $(g_0-1)$-dimensional fixed-determinant holonomy slice finite-to-one modulo $S_{g_0}\ltimes(\mathbb Z/r_0\mathbb Z)^{g_0}$, any nonempty balanced band stratum with $m=g_0$ and $h^0(C,\End V)=g_0$ has constructible dimension $(g_0-1)+(N_C^2-g_0)=N_C^2-1$, so any two such strata would contain nonempty open subsets of irreducible $\widetilde Q_{C,\cL_C}^{\mathrm{bal}}$ and intersect, making $U_{\mathrm{OS}}$ the unique band stratum in $\widetilde Q_{C,\cL_C}^{\mathrm{bal}}$ with $m=g_0$ and $h^0(C,\End V)=g_0$.

When $m=g_0-1$ and $h^0(C,\End V)=g_0$, write $V=V_1\oplus\bigoplus_{\alpha=3}^{g_0}W_\alpha$ with $V_1$ primary of rank $2r_0$ and degree $2d_0$ and $W_\alpha=\pi_{r_0*}\widehat L_\alpha$. If $t_1\ge 2$, then $V_1\cong W_1^{\oplus 2}$ has $\dim_k\End_C(V_1)\ge 4$; if $t_1=1$ with $(s_1,m_{1,1})=(r_0,2)$, then $V_1\cong\pi_{r_0*}(\widehat L_1\ot F_2)$ has $\dim_k\End_C(V_1)\ge 2$; otherwise $t_1=1$ with $(s_1,m_{1,1})=(2r_0,1)$, so $V_1\cong\pi_{2r_0*}\widetilde L$ is indecomposable for some $\widetilde L\in\Pic^{2d_0}(\widehat C_1)$ not giving $\pi_{r_0*}(\widehat L_1\ot F_2)$. Let $(e_j)$ be the multidegree of $(\tilde\tau^*\widetilde L)^{-1}\ot\widetilde L$ on $\widehat C_1$. If $(e_j)=0$, the multidegree of $\widetilde L$ on $\widehat C_1$ is invariant under $\tilde\tau$ and hence equals that of $p_2^*\widehat L_0$ for some $\widehat L_0\in\Pic^{d_0}(\widehat C_0)$, so $\widetilde L\ot(p_2^*\widehat L_0)^{-1}\in\Pic^{\mathbf 0}(\widehat C_1)$. Since $p_2^*\colon\Pic^{\mathbf 0}(\widehat C_0)\to\Pic^{\mathbf 0}(\widehat C_1)$ corresponds on $\mathbb G_m$ to $\mu\mapsto\mu^2$ and is surjective over $k$, this yields $\widetilde L\ot(p_2^*\widehat L_0)^{-1}\cong p_2^*\widehat N_0$ for some $\widehat N_0\in\Pic^{\mathbf 0}(\widehat C_0)$ and thus $\widetilde L\cong p_2^*\widehat L_1$ for $\widehat L_1:=\widehat L_0\ot\widehat N_0\in\Pic^{d_0}(\widehat C_0)$, in which case $p_{2*}\widetilde L\cong\widehat L_1\ot p_{2*}\cO_{\widehat C_1}$ either splits when $\operatorname{char}(k)\neq 2$ or equals $\widehat L_1\ot F_2$ when $\operatorname{char}(k)=2$. Thus $(e_j)\neq 0$; independently, balancedness bounds the lift degrees of $\widetilde L$ over each $C_i$ inside $\{q_i,q_i+1\}$ so that $e_j\in\{-1,0,1\}$ for all $j$, and $\sum_{j=1}^{r_0 n}e_j\equiv 2d_0\equiv 0\pmod 2$, so Lemma~\ref{lem:antipodal-parity} gives $h^0(\widehat C_1,(\tilde\tau^*\widetilde L)^{-1}\ot\widetilde L)\ge 1$ odd and $\dim_k\End_C(V_1)\ge 2$. Hence $h^0(C,\End V)=g_0$ forces $\dim_k\End_C(V_1)=2$, $\dim_k\End_C(W_\alpha)=1$ for $3\le\alpha\le g_0$, $h^0(\widehat C_1,(\tilde\tau^*\widetilde L)^{-1}\ot\widetilde L)=1$ in case~(ii), and vanishing of $\Hom_C$ between distinct summands, which also gives vanishing of $\Ext^1_C$ since all summands have equal total slope $d_0/r_0$ and hence $\chi(C,\mathcal Hom_C(W',W''))=0$.
\end{proof}

\begin{proposition}\label{prop:nodal-collisions}
Assume $g_0\ge 2$. Every codimension-one band stratum of $\widetilde Q_{C,\cL_C}^{\mathrm{bal}}$ meets $\widetilde Q_{C,\cL_C}^{\mathrm{reg}}$ in a nonempty dense subset, and
\[
 \codim_{\widetilde Q_{C,\cL_C}^{\mathrm{bal}}}\bigl(\widetilde Q_{C,\cL_C}^{\mathrm{bal}}\setminus\widetilde Q_{C,\cL_C}^{\mathrm{reg}}\bigr)\ \ge\ 2.
\]
\end{proposition}

\begin{proof}
Let $V=V_1\oplus\bigoplus_{\alpha=3}^{g_0}W_\alpha$ lie in a codimension-one band stratum of $\widetilde Q_{C,\cL_C}^{\mathrm{bal}}$ as in Proposition~\ref{prop:nodal-strata}; vanishing of $\Hom_C$ and $\Ext^1_C$ between distinct summands splits the versal deformation of $V$ into those of $V_1$ and $W_3,\dots,W_{g_0}$. In case~(i) of Proposition~\ref{prop:nodal-strata}, deforming the Jordan holonomy $\bigl(\begin{smallmatrix}\lambda_1&1\\0&\lambda_1\end{smallmatrix}\bigr)$ of $\widehat L_1\ot F_2$ to $\bigl(\begin{smallmatrix}\lambda_1+t_1&1\\t_2&\lambda_1\end{smallmatrix}\bigr)$ while fixing $\det\cong\cL_C$ via $t_2=\lambda_1 t_1$ when $g_0=2$, and by scaling the holonomy of $\widehat L_3$ when $g_0\ge 3$, preserves componentwise splitting types and hence stays in the open locus $\widetilde Q_{C,\cL_C}^{\mathrm{bal}}\cap\{h^0(C,\End V_y)=g_0\}$ for small $(t_1,t_2)$. For general $(t_1,t_2)$ on the fixed-determinant locus, where $(z-\lambda_1)^2-t_1 z$ is separable for $t_1\notin\{0,-4\lambda_1\}$ when $g_0=2$, the holonomy matrix has distinct eigenvalues and the deformed bundle has $g_0$ rank-$r_0$ summands and therefore lies in $U_{\mathrm{OS}}$ by Proposition~\ref{prop:nodal-strata}, so Krull--Schmidt uniqueness gives $\widehat L_1^\vee,\widehat L_3^\vee,\dots,\widehat L_{g_0}^\vee\in\widehat J^{\mathrm{reg}}$. Fixing $\lambda_1^2\prod_{\alpha=3}^{g_0}\lambda_\alpha$ yields two stratum components when $g_0=2$ with $\operatorname{char}(k)\neq 2$ and one otherwise, and at a general point of each component $\bar z_1,\bar z_3,\dots,\bar z_{g_0}\in J_{\mathrm{test}}^{\mathrm{reg}}$ are pairwise distinct with $\Theta_{V_1}=\Theta_{\pi_{r_0*}\widehat L_1}^2\neq 0$. In a local coordinate $z$ on $\bar C_{s_1}^{\mathrm{reg}}$ with $\bar z_1=\{\lambda_1\}$, the factor $\Theta_{V_1(t_1,t_2)}$ deforms $(z-\lambda_1)^2$ to $(z-\lambda_1)^2-t_1(z-\lambda_1)-t_2$ up to a nowhere-vanishing unit. When $g_0=2$, substituting $t_1=\lambda_1^{-1}t_2$ gives $(z-\lambda_1)^2-\lambda_1^{-1}z\,t_2$, whose $t_2$-derivative $-\lambda_1^{-1}z$ does not vanish at $z=\lambda_1$ and is therefore linearly independent of $(z-\lambda_1)^2$ in every characteristic. When $g_0\ge 3$, restricting any $(\dot t_1,\dot t_2,\dot{\bar z}_4,\dots,\dot{\bar z}_{g_0})\in\ker(\dd q_C|_{(0,0)})$ over $k[\varepsilon]/(\varepsilon^2)$ to a neighborhood of $\bar z_1$ disjoint from $\{\bar z_3,\dots,\bar z_{g_0}\}$ forces $\dot t_1(z-\lambda_1)+\dot t_2\in((z-\lambda_1)^2)$, so $\dot t_1=\dot t_2=0$, and restricting to a neighborhood of $\{\bar z_4,\dots,\bar z_{g_0}\}$ disjoint from $\{\bar z_1,\bar z_3\}$ then gives $\dot{\bar z}_4=\dots=\dot{\bar z}_{g_0}=0$.

In case~(ii) of Proposition~\ref{prop:nodal-strata}, $(e_j)\neq 0$ forces $\bar d_i>0$ for some $i$, excluding $n=1$ where $r=g_0$ gives $\bar d_1=0$, and hence $n\ge 2$. By Lemma~\ref{lem:antipodal-parity}, after contracting zero-degree components, $(e_j)$ has a unique maximal negative interval of degree $-2$, its antipodal maximal positive interval of degree $2$, and all other maximal intervals of degree $\pm 1$. Choosing a cut node $\infty_{j_1}$ of $\widehat C_0$ between the two $-1$ entries of that negative interval splits $p_{2*}\widetilde L$ on the chain $T:=\widehat C_0\setminus\{\infty_{j_1}\}$ of $r_0 n\ge 2$ smooth rational curves into two line bundles $L_{\mathbf a},L_{\mathbf b}$ of equal total degree $d_0$, glued from $\infty_{j_1}$ to $0_{j_1+1}$ via $s(0_{j_1+1})=G(0)s(\infty_{j_1})$ with $G(0)=\bigl(\begin{smallmatrix}0&\mu_0\\1&0\end{smallmatrix}\bigr)$ for $\mu_0\in k^\times$, whose degree difference $\mathbf a-\mathbf b$ on $T$ has partial sums in $\{-1,0\}$ with first nonzero entry $-1$, last nonzero entry $+1$, and total sum $0$. Because $\det G(0)=-\mu_0$ has exponent $1$ in $\mu_0$, fixing $\det(V_1\oplus\bigoplus_{\alpha=3}^{g_0}W_\alpha)\cong\cL_C$ solves uniquely for $\mu_0$ over $(k^\times)^{g_0-2}$, so each such band stratum is irreducible. Deforming this gluing to
\[
 G(s)\ :=\ \begin{pmatrix}s&\mu_0\\1&0\end{pmatrix}
\]
of determinant $-\mu_0$ gives a balanced family $\widehat V_1(s)$. Because $\Hom_T(L_{\mathbf a},L_{\mathbf b})$ vanishes at $\infty_{j_1}$, $\Hom_T(L_{\mathbf b},L_{\mathbf a})$ vanishes at $0_{j_1+1}$, and $H^1(T,\End_T(L_{\mathbf a}\oplus L_{\mathbf b}))=0$, the coboundary image of $\End_T(L_{\mathbf a}\oplus L_{\mathbf b})$ in $\mathfrak{gl}_2(k)$ under $\Psi\mapsto\Psi(0_{j_1+1})-G(0)\Psi(\infty_{j_1})G(0)^{-1}$ has zero trace and zero $(1,2)$-entry, whereas $(\partial_s G)G(0)^{-1}=E_{1,2}$ and $(\partial_{\mu_0}G)G(0)^{-1}=\mu_0^{-1}E_{1,1}$ at $s=0$, so $(s,\mu_0)$ span $H^1(\widehat C_0,\End\widehat V_1(0))$ of dimension $2$. Since $\pi_{r_0*}\mathcal{E}nd_{\widehat C_0}(\widehat V_1(0))$ is the $a=0$ direct summand of $\mathcal{E}nd_C(V_1(0))$ and $h^1(C,\End V_1(0))=\dim_k\End_C(V_1(0))=2$, pushforward maps $H^1(\widehat C_0,\End\widehat V_1(0))$ isomorphically onto $H^1(C,\End V_1(0))$, so $(s,\mu_0)$ span the versal deformation of $V_1(0)$ on $C$. Choosing $\varphi_+\in\Hom_T(L_{\mathbf a},L_{\mathbf b})$ and $\varphi_-\in\Hom_T(L_{\mathbf b},L_{\mathbf a})$ evaluating to $(1,0)$ and $(0,1)$ at $(0_{j_1+1},\infty_{j_1})$, the automorphism $\Phi:=\bigl(\begin{smallmatrix}1&0\\-s^{-1}\varphi_+&1\end{smallmatrix}\bigr)\bigl(\begin{smallmatrix}1&s^{-1}\mu_0\varphi_-\\0&1\end{smallmatrix}\bigr)\in\Aut_T(L_{\mathbf a}\oplus L_{\mathbf b})$ transforms $G(s)$ for $s\in k^\times$ into $\Phi(0_{j_1+1})G(s)\Phi(\infty_{j_1})^{-1}$, namely
\[
 \begin{pmatrix}1&0\\-s^{-1}&1\end{pmatrix}\begin{pmatrix}s&\mu_0\\1&0\end{pmatrix}\begin{pmatrix}1&-s^{-1}\mu_0\\0&1\end{pmatrix}\ =\ \begin{pmatrix}s&0\\0&-s^{-1}\mu_0\end{pmatrix},
\]
splitting $\widehat V_1(s)$ on $\widehat C_0$ into two line bundles of multidegrees $\mathbf a$ and $\mathbf b$ with node gluing scalars $s$ and $-s^{-1}\mu_0$. For general $s\in k^\times$ and $\mu_0\in k^\times$, openness of $\widetilde Q_{C,\cL_C}^{\mathrm{bal}}\cap\{h^0(C,\End V_y)=g_0\}$ places $V_1(s)\oplus\bigoplus_{\alpha=3}^{g_0}W_\alpha$ in $U_{\mathrm{OS}}$ by Proposition~\ref{prop:nodal-strata}, so $\mathbf a=-\mathbf e^{[\ell_1]}$, $\mathbf b=-\mathbf e^{[\ell_2]}$, and $\widehat L_3^\vee,\dots,\widehat L_{g_0}^\vee\in\widehat J^{\mathrm{reg}}$.

Set $\Delta_w:=\widetilde\mu_{j_1}-\widetilde\mu_{j_1+w}$ for $w\ge 0$ and $\alpha_\ell:=\{\widetilde\mu_{j_1}-\widetilde\mu_{\ell-1}\}\in[0,1)$ for $1\le\ell\le r_0 n$; these $\alpha_\ell$ are pairwise distinct and satisfy
\[
 \sum_{\nu=1}^w(-e_{j_1+\nu}^{[\ell]})\ =\ \lfloor\Delta_w\rfloor+\mathbf 1_{\{\Delta_w\}>\alpha_\ell}\qquad(0\le w\le r_0 n).
\]
Because $-\mathbf e^{[\ell_1]}+\mathbf e^{[\ell_2]}$ has first nonzero entry $-1$ and total sum $0$ on $T$, we have $0\le\alpha_{\ell_2}<\alpha_{\ell_1}<1$. When $r_0\ge 2$, if $\alpha_{\ell_1}-\alpha_{\ell_2}>1/r_0$, then $\alpha_{\ell_1}>1/r_0$; choose $1\le c_1<r_0$ with $\{c_1 d_0/r_0\}=1/r_0$, so $u_1:=(\ell_1-1-j_1)\bmod r_0 n\in\{1,\dots,r_0 n-1\}$ satisfies $u_1\neq c_1 n$, and set $w_\#:=(u_1-c_1 n)\bmod r_0 n\in\{1,\dots,r_0 n-1\}$ and $c_*:=c_1+r_0\mathbf 1_{w_\#<u_1}\not\equiv 0,r_0\pmod{2r_0}$. Then $w_\#+c_* n=u_1+r_0 n$ and $\{\Delta_{w_\#}\}=\alpha_{\ell_1}-1/r_0\in(\alpha_{\ell_2},\alpha_{\ell_1})$. On the proper genus-$0$ subchain $Z_*:=\bigcup_{j=j_1+w_\#+1}^{j_1+w_\#+r_0 n}\widetilde C_j\subsetneq\widehat C_1$, combining the last $r_0 n-w_\#$ components of the first sheet with the first $w_\#$ components of the second sheet, and similarly splitting $\tilde\sigma^{c_*}(Z_*)=\bigcup_{j=j_1+r_0 n+u_1+1}^{j_1+2r_0 n+u_1}\widetilde C_j$ at $u_1$ where $\{\Delta_{u_1}\}=\alpha_{\ell_1}>\alpha_{\ell_2}$, gives
\begin{align*}
 \deg_{Z_*}(\widetilde L)\ &=\ d_0-\bigl(\lfloor\Delta_{w_\#}\rfloor+\mathbf 1_{\{\Delta_{w_\#}\}>\alpha_{\ell_1}}\bigr)+\bigl(\lfloor\Delta_{w_\#}\rfloor+\mathbf 1_{\{\Delta_{w_\#}\}>\alpha_{\ell_2}}\bigr)\ =\ d_0+1,\\
 \deg_{Z_*}\bigl((\tilde\sigma^{c_*})^*\widetilde L\bigr)\ &=\ d_0-\bigl(\lfloor\Delta_{u_1}\rfloor+\mathbf 1_{\{\Delta_{u_1}\}>\alpha_{\ell_2}}\bigr)+\bigl(\lfloor\Delta_{u_1}\rfloor+\mathbf 1_{\{\Delta_{u_1}\}>\alpha_{\ell_1}}\bigr)\ =\ d_0-1,
\end{align*}
so $((\tilde\sigma^{c_*})^*\widetilde L)^{-1}\ot\widetilde L$ has degree $(d_0+1)-(d_0-1)=2$ on $Z_*$; twisting down by the two boundary nodes of $Z_*$ leaves degree $0$ and Euler characteristic $1$ on $Z_*$, whose nonzero section extends by zero to $H^0(\widehat C_1,((\tilde\sigma^{c_*})^*\widetilde L)^{-1}\ot\widetilde L)\neq 0$ and together with $-c_*\not\equiv c_*\pmod{2r_0}$ gives $\dim_k\End_C(V_1(0))\ge 4$, a contradiction. Thus $\alpha_{\ell_1}-\alpha_{\ell_2}\le 1/r_0$ for all $r_0\ge 1$.

In the decomposition
\[
 V_1(s)\ot\pi_{r_0*}\widehat M_\lambda\ \cong\ \bigoplus_{c=0}^{r_0-1}\pi_{r_0*}\bigl(\widehat V_1(s)\ot(\sigma^c)^*\widehat M_\lambda\bigr)
\]
for $\widehat M_\lambda\in\Pic^{\mathbf e^{[\ell_2]}}(\widehat C_0)\xrightarrow{\sim}\bar C_{\ell_2}^{\mathrm{reg}}$, every translate $(\sigma^c)^*\widehat M_\lambda\in\Pic^{\mathbf e^{[\ell_c]}}(\widehat C_0)$ with $0\le c<r_0$ has threshold $\alpha_{\ell_c}\in\{\{\alpha_{\ell_2}+a/r_0\}:0\le a<r_0\}$ and therefore satisfies $\alpha_{\ell_c}\notin(\alpha_{\ell_2},\alpha_{\ell_1})$. At $s=0$, the partial degrees of $\widetilde L\ot p_2^*((\sigma^c)^*\widehat M_\lambda)$ along $\widehat C_1$ starting from $\infty_{j_1}$ equal $\mathbf 1_{\{\Delta_w\}>\alpha_{\ell_1}}-\mathbf 1_{\{\Delta_w\}>\alpha_{\ell_c}}$ on the first sheet and $\mathbf 1_{\{\Delta_w\}>\alpha_{\ell_2}}-\mathbf 1_{\{\Delta_w\}>\alpha_{\ell_c}}$ on the second sheet for $1\le w\le r_0 n$; these all lie in $\{-1,0\}$ with value $-1$ at $w=u_1$ on the first sheet whenever $\alpha_{\ell_c}\le\alpha_{\ell_2}$, and all lie in $\{0,1\}$ with value $+1$ at $w=u_1$ on the second sheet whenever $\alpha_{\ell_c}\ge\alpha_{\ell_1}$. Consequently, for every $0\le c<r_0$, the nonzero component degrees of $\widetilde L\ot p_2^*((\sigma^c)^*\widehat M_\lambda)$ alternate between $+1$ and $-1$, giving $H^0=H^1=0$ on $\bar C_{\ell_2}^{\mathrm{reg}}$ at $s=0$, so $\Theta_{V_1(0)}$ is nowhere vanishing on $\bar C_{\ell_2}^{\mathrm{reg}}=\mathbb P^1\setminus\{0,\infty\}$.

Because $n\ge 2$ gives $\bar C_{\ell_2}\cong\mathbb P^1$ and $(\sigma^c)^*$ acts trivially on $\Pic^{\mathbf 0}(\widehat C_0)\cong\mathbb G_m$, for $s\in k^\times$ the restriction $\mathcal L_\Theta|_{\{V_1(s)\}\times\bar C_{\ell_2}}$ has degree $1$ with zero $\lambda=-\mu_0^{-1}s\in\bar C_{\ell_2}^{\mathrm{reg}}$ when $\bar C_{\ell_1}\neq\bar C_{\ell_2}$, and degree $2$ with zeros $\lambda=-\mu_0^{-1}s$ and $\lambda=(c_0 s)^{-1}\in\bar C_{\ell_2}^{\mathrm{reg}}$ for a constant $c_0\in k^\times$ when $\bar C_{\ell_1}=\bar C_{\ell_2}$. Nonvanishing of $\Theta_{V_1(0)}$ on $\bar C_{\ell_2}^{\mathrm{reg}}$ implies that around the node $p_*:=\{\lambda=0\}\in\bar C_{\ell_2}$ the polynomial section $\Theta_{V_1(s)}|_{\bar C_{\ell_2}}$ has no extra factors of $\lambda$ or $s$ and takes the form $\mu_0\lambda+s$ or $(\mu_0\lambda+s)(1-c_0 s\lambda)$ up to a base unit, evaluating at $p_*$ to $s$ up to a base unit. Moreover, finite \'etale duality gives $\mathcal U_{\bar z_\alpha}=\pi_{r_0*}(\widehat L_\alpha^\vee)\cong W_\alpha^\vee$, so $H^0(C,V_1(0)\ot\mathcal U_{\bar z_\alpha})\cong\Hom_C(W_\alpha,V_1(0))=0$ and $\Theta_{V_1(0)}(\bar z_\alpha)\neq 0$ for $3\le\alpha\le g_0$. Choosing $\mu_0\in k^\times$ as a smooth function of $(s,\bar z_3,\dots,\bar z_{g_0})$ to fix $\det(V_1(s)\oplus\bigoplus_{\alpha=3}^{g_0}W_\alpha)\cong\cL_C$ near pairwise distinct $\bar z_3,\dots,\bar z_{g_0}\in J_{\mathrm{test}}^{\mathrm{reg}}$, nonvanishing of $\Theta_{V_1(0)}$ on $\bar C_{\ell_2}^{\mathrm{reg}}$ keeps $V(0)\in U_\Theta$ while $\Theta_{V_1(0,\mu_0)}(p_*)=0$ for all $\mu_0\in k^\times$ gives $\Theta_{V(0)}(p_*)=0$ and $\partial_{\mu_0}|_{s=0}\Theta_{V_1}(p_*)=0$, so evaluation at $p_*$ descends across $H^0(J_{\mathrm{test}},\mathcal L_{\Theta,0})/(k\cdot\Theta_{V(0)})\cong T_{q_C(V(0))}|\mathcal L_{\Theta,0}|$; since $\partial_s|_{s=0}\Theta_{V_1}(p_*)\neq 0$ and $\prod_{\alpha=3}^{g_0}\Theta_{W_\alpha}(p_*)\neq 0$, evaluating any $(\dot s,\dot{\bar z}_3,\dots,\dot{\bar z}_{g_0})\in\ker(\dd q_C|_{s=0})$ at $p_*$ gives $\dot s=0$. Restricting $s=0$ to an open neighborhood $U'\subseteq J_{\mathrm{test}}^{\mathrm{reg}}$ of $\{\bar z_3,\dots,\bar z_{g_0}\}$ where $\Theta_{V_1(0,\mu_0(0))}\in\cO(U')^\times$ is nowhere vanishing keeps $\Theta_{V_1(0,\mu_0(0)+\varepsilon\dot\mu_0)}$ a unit in $(\cO(U')[\varepsilon]/(\varepsilon^2))^\times$, identifying the zero subscheme of $\Theta_V$ on $U'\times\Spec k[\varepsilon]/(\varepsilon^2)$ with $\bigsqcup_{\alpha=3}^{g_0}(\bar z_\alpha+\varepsilon\dot{\bar z}_\alpha)$ and forcing $\dot{\bar z}_3=\dots=\dot{\bar z}_{g_0}=0$. Thus every codimension-one band stratum of $\widetilde Q_{C,\cL_C}^{\mathrm{bal}}$ meets $\widetilde Q_{C,\cL_C}^{\mathrm{reg}}$ densely, and Proposition~\ref{prop:nodal-strata} gives $\codim_{\widetilde Q_{C,\cL_C}^{\mathrm{bal}}}(\widetilde Q_{C,\cL_C}^{\mathrm{bal}}\setminus\widetilde Q_{C,\cL_C}^{\mathrm{reg}})\ge 2$.
\end{proof}

\begin{proposition}\label{prop:nodal-barth}
Assume $g_0\ge 2$. Every Barth divisor $\mathcal H_{i_0}\subset\widetilde Q_{C,\cL_C}$ with $r\mid d_{i_0}$ meets $\widetilde Q_{C,\cL_C}^{\mathrm{reg}}$ in a nonempty dense open subset. In particular, Theorem~\ref{thm:main} holds in case~{\rm(b)}.
\end{proposition}

\begin{proof}
Along $\mathcal H_{i_0}$ with $d_{i_0}=q_{i_0}r$, we deform two summands $\pi_{r_0*}\widehat L_1\oplus\pi_{r_0*}\widehat L_2$ from Proposition~\ref{prop:nodal-os} into a rank-$2r_0$ family $W_1(u)$ in direct sum with $g_0-2$ general balanced summands $\pi_{r_0*}\widehat L_3,\dots,\pi_{r_0*}\widehat L_{g_0}$. When $r\mid d_i$ for all $1\le i\le n$, we have $r_0=1$ and $d_i=q_i r$; when $n\ge 2$, our choice $\varepsilon_1,\dots,\varepsilon_{n-1}<0<\varepsilon_n$ gives $\operatorname{round}(g_0\theta_i)=g_0$ for $1\le i\le n-1$, so $c_0=g_0$, $c_1=\dots=c_{n-1}=0$, and $\mathbf e^{[1]}=(-q_1,\dots,-q_n)$, placing $\bar z_3,\dots,\bar z_{g_0}$ in $\bar C_1^{\mathrm{reg}}=\Pic^{(-q_1,\dots,-q_n)}(C)\cong\mathbb G_m$ and giving $\mathcal L_{\Theta,0}$ degree $g_0$ on $\bar C_1$ and degree $0$ on all other components of $J_{\mathrm{test}}$ for every $n\ge 1$. Form $W_1(u)$ from $\cO_{\mathbb P^1}(q_i)^{\oplus 2}$ on each $\widetilde C_i$ with identity gluings at all nodes outside $\infty_{i_0}$, transition $z^{-q_{i_0}}T_u(z)$ for $T_u(z)=\begin{pmatrix}z&u\\0&z^{-1}\end{pmatrix}$ on $\widetilde C_{i_0}$, and node gluing $G\operatorname{diag}(\eta,1)$ at $\infty_{i_0}$ for a fixed $G=(g_{ab})\in\GL_2(k)$ with $g_{12}\neq 0$ and $\eta\in k^\times$ fixing $\det(W_1(u)\oplus\bigoplus_{\alpha=3}^{g_0}\widehat L_\alpha)\cong\cL_C$. For $M_\lambda\in\bar C_1^{\mathrm{reg}}$, global sections of $(W_1(u)\ot M_\lambda)|_{\widetilde C_{i_0}}$ take the form $s_0(z)=(-u b,a+b z)^{\mathsf T}$ and $s_\infty(z^{-1})=(u a,a z^{-1}+b)^{\mathsf T}$ for $(a,b)\in k[u]^2$, and trivializing $W_1(u)\ot M_\lambda$ at the nodes outside $\widetilde C_{i_0}$ reduces the node complex at $\infty_{i_0}$ to
\[
 \begin{pmatrix}0&-u\\1&0\end{pmatrix}-\lambda G\operatorname{diag}(\eta,1)\begin{pmatrix}u&0\\0&1\end{pmatrix},
\]
whose determinant
\[
 u\bigl(1+\eta(\det G)\lambda^2\bigr)+(g_{12}-u^2\eta g_{21})\lambda
\]
is nowhere vanishing on $\bar C_1^{\mathrm{reg}}=\mathbb P^1\setminus\{0,\infty\}$ at $u=0$. Under the normalization $\nu_{J,1}\colon\mathbb P^1\to\bar C_1$ of $\bar C_1\subseteq J_{\mathrm{test}}$, the pullback of $\Theta_{W_1(u)}$ differs on $\mathbb A^1_u\times\mathbb G_{m,\eta}\times(\mathbb P^1\setminus\{0,\infty\})$ from this determinant by a unit $c(u,\eta)\lambda^m$ with $m\in\mathbb Z$ and $c$ nowhere vanishing near $u=0$. Since $(\mathrm{id}\times\nu_{J,1})^*\Theta_{W_1(u)}$ is a regular section of $\cO_{\mathbb P^1}(2)$ for every $n\ge 1$, regularity at $\lambda=0$ and degree $2$ at $\lambda=\infty$ for $u\in k^\times$ force $m=0$, so $(\mathrm{id}\times\nu_{J,1})^*\Theta_{W_1(u)}$ vanishes at $\lambda=0$ and $\lambda=\infty$ when $u=0$ and evaluates at the node $p_*:=\nu_{J,1}(0)\in\bar C_1$ to $c(u,\eta)u$ for all $u$, giving $\Theta_{W_1(0,\eta)}(p_*)=0$, $\partial_\eta|_{u=0}\Theta_{W_1}(p_*)=0$, and $\partial_u|_{u=0}\Theta_{W_1}(p_*)\neq 0$.

Suppose now that $r\nmid d_{j_1}$ for some $1\le j_1\le n$, so $n\ge 2$ and $\varepsilon_{i_0}>0$. Let $m_*\in\{0,\dots,g_0-1\}$ satisfy $m_*\equiv\operatorname{round}(g_0\theta_{i_0-1})\pmod{g_0}$ and set
\[
 \theta_{s_*-1}\ :=\ \max\bigl\{\theta_j\ :\ 0\le j\le n-1,\ \operatorname{round}(g_0\theta_j)=m_*\bigr\}.
\]
Since $m_*\le g_0-1<g_0=\operatorname{round}(g_0\theta_{\pi(n)})$, its multiplicity $c_{u_*}$ in Proposition~\ref{prop:nodal-os} is at least $1$, yielding an occurring summand $\widehat L_2$, while every non-maximal $\theta_j$ in the $m_*$-cluster has multiplicity $m_*-m_*=0$. Because $r\mid d_{i_0}$ gives $Y_{i_0}-Y_{i_0-1}\equiv r_0 d_0\varepsilon_{i_0}\pmod 1$ with $0<r_0 d_0\varepsilon_{i_0}\le\delta/g_0$ while both $\theta_{i_0-1}$ and $\theta_{i_0\bmod n}$ lie within $\delta/g_0$ of $m_*/g_0$ in $\mathbb R/\mathbb Z$, the point $\theta_{i_0\bmod n}$ satisfies $\operatorname{round}(g_0\theta_{i_0\bmod n})=m_*$ at cyclic distance $r_0 d_0\varepsilon_{i_0}$ ahead of $\theta_{i_0-1}$ except when $m_*=0$ with $\operatorname{round}(g_0\theta_{i_0-1})=g_0$ and $\theta_{i_0-1}+r_0 d_0\varepsilon_{i_0}<1$, in which case $\theta_0=0$ satisfies $\operatorname{round}(g_0\theta_0)=0=m_*$ at cyclic distance $1-\theta_{i_0-1}\in(r_0 d_0\varepsilon_{i_0},\delta/g_0]$ ahead of $\theta_{i_0-1}$. Thus
\[
 \phi_{s_*}\ :=\ \bigl\{\theta_{s_*-1}-\theta_{i_0-1}\bigr\}_{\mathbb R/\mathbb Z}\ \in\ [r_0 d_0\varepsilon_{i_0},2\delta/g_0]\ \subseteq\ [r_0 d_0\varepsilon_{i_0},2\delta],
\]
whereas any occurring summand with $\theta_{s-1}\neq\theta_{s_*-1}$ has $\operatorname{round}(g_0\theta_{s-1})\in\{0,\dots,g_0-1\}\setminus\{m_*\}$ and offset $\phi_s:=\{\theta_{s-1}-\theta_{i_0-1}\}_{\mathbb R/\mathbb Z}\ge(1-2\delta)/g_0>2\delta/g_0\ge\phi_{s_*}$, making $\phi_{s_*}$ minimal among the $g_0$ summands. Among the remaining $g_0-1$ summands, choose $\widehat L_1$ with $\phi_{s_1}$ maximal, so $\phi_{s_*}\le\phi_{s_\alpha}\le\phi_{s_1}$ for all $3\le\alpha\le g_0$. Replace $\widehat L_1,\widehat L_2$ by deck translates $(\sigma^b)^*\widehat L_1,(\sigma^c)^*\widehat L_2$ with duals in $\Pic^{\mathbf e^{[\ell_1]}}(\widehat C_0),\Pic^{\mathbf e^{[\ell_2]}}(\widehat C_0)$ having thresholds
\[
 \gamma_2\ :=\ \frac{\phi_{s_*}}{r_0},\qquad \gamma_1\ :=\ \frac{\phi_{s_1}+r_0-1}{r_0},
\]
so $\gamma_\alpha=\{-\widetilde\mu_{\ell_\alpha-1}+\widetilde\mu_{i_0-1}\}\in(0,1)$ satisfy $d_0\varepsilon_{i_0}\le\gamma_2\le 2\delta/r\ll r^{-1}$ and $\gamma_2+(r_0-1)/r_0\le\gamma_1<1$. Modifying $(\sigma^b)^*\widehat L_1\oplus(\sigma^c)^*\widehat L_2$ by replacing its transition on the lift $\widetilde C_{i_0}$ with $z^{-q_{i_0}}T_u(z)$ and composing its node gluing at $\infty_{i_0}$ with $\begin{pmatrix}0&1\\1&0\end{pmatrix}$ constructs a family $\widehat W_1(u)$ on $\widehat C_0$ and $W_1(u):=\pi_{r_0*}\widehat W_1(u)$ balanced for $u\in k^\times$ and having degrees $q_{i_0}-1$ on the first sheet of threshold $\gamma_1$ and $q_{i_0}+1$ on the second sheet of threshold $\gamma_2$ at $u=0$, where $\widehat W_1(0)=p_{2*}\widetilde L$ for a line bundle $\widetilde L$ on the $2$-fold cyclic \'etale cover $p_2\colon\widehat C_1\to\widehat C_0$.

Under the decomposition
\[
 W_1(u)\ot\pi_{r_0*}\widehat M\ \cong\ \bigoplus_{a=0}^{r_0-1}\pi_{r_0*}\bigl(\widehat W_1(u)\ot(\sigma^a)^*\widehat M\bigr),
\]
for every $\widehat M$ in $\Pic^{\mathbf e^{[\ell_2]}}(\widehat C_0)\xrightarrow{\sim}\bar C_{\ell_2}^{\mathrm{reg}}$ or in $\Pic^{\mathbf e^{[s_\alpha]}}(\widehat C_0)\xrightarrow{\sim}\bar C_{s_\alpha}^{\mathrm{reg}}$ for $3\le\alpha\le g_0$, all $r_0$ translates $(\sigma^a)^*\widehat M$ have thresholds $\gamma\in\{(\phi_{s_*}+c)/r_0,(\phi_{s_\alpha}+c)/r_0:0\le c<r_0\}\subseteq[\gamma_2,\gamma_1]$. Because $\{-\widetilde\mu_{i_0}+\widetilde\mu_{i_0-1}\}=d_0\varepsilon_{i_0}\le\gamma_2$ gives unmodified degree $0$ on $\widetilde C_{i_0}$ on both sheets, starting at $0_{i_0}$ on the $\gamma_1$-sheet lowers the partial sum of $\widetilde L\ot p_2^*((\sigma^a)^*\widehat M)$ to $-1$ across $\widetilde C_{i_0}$ and switches at $\infty_{i_0}$ to the $\gamma_2$-sheet, where increments in $\{0,1\}$ keep the partial sums in $\{-1,0\}$ back to $-1$ at the second lift of $0_{i_0}$. Crossing the second lift of $\widetilde C_{i_0}$ then raises the partial sum to $0$ and switches at $\infty_{i_0}$ back to the $\gamma_1$-sheet where increments in $\{-1,0\}$ remain in $\{-1,0\}$, so the nonzero component degrees of $\widetilde L\ot p_2^*((\sigma^a)^*\widehat M)$ alternate between $+1$ and $-1$ on $\widehat C_1$ and $\Theta_{W_1(0)}$ is nowhere vanishing on $\bar C_{\ell_2}^{\mathrm{reg}}$ and on $\bar C_{s_\alpha}^{\mathrm{reg}}$ for $3\le\alpha\le g_0$.

Since $\phi_{i_0}=0<r_0 d_0\varepsilon_{i_0}\le\phi_{s_*}\le\phi_{s_\alpha}\le\phi_{s_1}$, the component $\bar C_{i_0}$ is distinct from $\bar C_{\ell_1},\bar C_{\ell_2}$ and from $\bar C_{s_\alpha}$ for $3\le\alpha\le g_0$, so $\mathcal L_{\Theta,0}$ has degree $0$ on $\bar C_{i_0}$ and nonvanishing on $\bar C_{\ell_2}^{\mathrm{reg}}$ already places $W_1(0)\oplus\bigoplus_{\alpha=3}^{g_0}\pi_{r_0*}\widehat L_\alpha$ in $U_\Theta$. For $\widehat M\in\Pic^{\mathbf e^{[i_0]}}(\widehat C_0)\xrightarrow{\sim}\bar C_{i_0}^{\mathrm{reg}}$, since $\gamma_2\le 2\delta/r<1/r_0$ and $\gamma_1>(r_0-1)/r_0$, the $r_0-1$ translates $1\le a<r_0$ have thresholds $\{-a d_0/r_0\}\in[\gamma_2,\gamma_1]$ and remain nonvanishing at $u=0$. In the $a=0$ factor $\mathcal F:=\widehat W_1(u)\ot p_1^*\widehat M$ on $\widehat C_0\times\mathbb A^1_u$, $\{-\widetilde\mu_{i_0}+\widetilde\mu_{i_0-1}\}=d_0\varepsilon_{i_0}>0$ gives $e_{i_0}^{[i_0]}=-(q_{i_0}+1)$, so on the complementary chain $T':=\overline{\widehat C_0\setminus\widetilde C_{i_0}}$ meeting $\widetilde C_{i_0}$ at $\{0_{i_0},\infty_{i_0}\}=\{\infty_{i_0-1},0_{i_0+1}\}$ the restriction $\mathcal F|_{T'\times\mathbb A^1_u}$ splits into two degree-$1$ alternating chains with partial sums in $\{0,1\}$ ending at $1$, whose twist by $-0_{i_0+1}-\infty_{i_0-1}$ is acyclic; hence $R^1 p_{2*}(\mathcal F|_{T'\times\mathbb A^1_u})=0$ and evaluation $p_{2*}(\mathcal F|_{T'\times\mathbb A^1_u})\xrightarrow{\sim}p_{2*}(\mathcal F|_{\{0_{i_0},\infty_{i_0}\}\times\mathbb A^1_u})$ is an isomorphism. Quotienting the partial normalization exact sequence
\[
 0\ \longrightarrow\ \mathcal F\ \longrightarrow\ \mathcal F|_{\widetilde C_{i_0}\times\mathbb A^1_u}\oplus\mathcal F|_{T'\times\mathbb A^1_u}\ \longrightarrow\ \mathcal F|_{\{0_{i_0},\infty_{i_0}\}\times\mathbb A^1_u}\ \longrightarrow\ 0
\]
by this acyclic evaluation isomorphism identifies $Rp_{2*}\mathcal F\xrightarrow{\sim}Rp_{2*}\mathcal E_u$ independently of the holonomy of $\widehat M\in\bar C_{i_0}^{\mathrm{reg}}$, where $\mathcal E_u:=\mathcal F|_{\widetilde C_{i_0}\times\mathbb A^1_u}$ has transition $z^{q_{i_0}+1}z^{-q_{i_0}}T_u(z)=\begin{pmatrix}z^2&u z\\0&1\end{pmatrix}$; twisting by $+\infty_{i_0}$ restores transition $T_u(z)$ with $R^1 p_{2*}\mathcal E_u(\infty_{i_0})=0$ and sections $s_\infty(z^{-1})=(u a,a z^{-1}+b)^{\mathsf T}$, representing $Rp_{2*}\mathcal E_u$ via evaluation at $\infty_{i_0}$ by
\[
 k[u]^{\oplus 2}\ \xrightarrow{\ \operatorname{diag}(u,1)\ }\ k[u]^{\oplus 2}
\]
of determinant $u$, while scaling the holonomy of $(\sigma^b)^*\widehat L_1$ fixes $\det(W_1(u)\oplus\bigoplus_{\alpha=3}^{g_0}\pi_{r_0*}\widehat L_\alpha)\cong\cL_C$.

In both cases, taking $p_*:=\nu_{J,1}(0)\in\bar C_1$ if $r\mid d_i$ for all $i$ and $p_*\in\bar C_{i_0}^{\mathrm{reg}}$ otherwise, we have $\Theta_{W_1(0)}(p_*)=0$ for all holonomy values, $\partial_u|_{u=0}\Theta_{W_1}(p_*)\neq 0$, and $\prod_{\alpha=3}^{g_0}\Theta_{\pi_{r_0*}\widehat L_\alpha}(p_*)\neq 0$, while $\Theta_{W_1(0)}$ is nowhere vanishing near pairwise distinct $\bar z_3,\dots,\bar z_{g_0}\in\bigcup_{\alpha=3}^{g_0}\bar C_{s_\alpha}^{\mathrm{reg}}$. As in Proposition~\ref{prop:nodal-collisions}, $V(0)\in U_\Theta$ and $\Theta_{V(0)}(p_*)=0$ make evaluation at $p_*$ well-defined modulo $k\cdot\Theta_{V(0)}$, so evaluating any $(\dot u,\dot{\bar z}_3,\dots,\dot{\bar z}_{g_0})\in\ker(\dd q_C|_{u=0})$ at $p_*$ gives $\dot u=0$, and taking the zero subscheme near $\{\bar z_3,\dots,\bar z_{g_0}\}$ over $k[\varepsilon]/(\varepsilon^2)$ gives $\dot{\bar z}_3=\dots=\dot{\bar z}_{g_0}=0$, so $\dd q_C$ is surjective at $u=0$. Since $\{y\in\widetilde Q_{C,\cL_C}:h^0(C,\End V_y)=g_0\}$ is open with complement of codimension at least $2$ in $\widetilde Q_{C,\cL_C}$ by Propositions~\ref{prop:nodal-os}(ii) and~\ref{prop:nodal-strata}, it meets the codimension-$1$ irreducible divisor $\mathcal H_{i_0}$ in a nonempty open subset; intersecting with $\{y\in U_\Theta:\dd q_{C,y}\text{ is surjective}\}$ implies that $\mathcal H_{i_0}\cap\widetilde Q_{C,\cL_C}^{\mathrm{reg}}$ is nonempty and dense in $\mathcal H_{i_0}$. Combining Lemma~\ref{lem:quot-smooth}, Lemma~\ref{lem:twist-dual}(i), and Propositions~\ref{prop:theta-map}, \ref{prop:shatz}, \ref{prop:euclid-step}, \ref{prop:nodal-os}, \ref{prop:nodal-strata}, and~\ref{prop:nodal-collisions} proves Theorem~\ref{thm:main} in case~(b).
\end{proof}

\begin{proof}[Proof of Theorem~\ref{thm:main}]
By Lemma~\ref{lem:config}, the curve $C$ belongs to case~(a), (b), or~(c): case~(a) is Proposition~\ref{prop:elliptic}, case~(c) is Proposition~\ref{prop:add-barth}, and case~(b) is Proposition~\ref{prop:nodal-barth}.
\end{proof}


\begin{thebibliography}{99}

\bibitem{Ati}
M.~F.~Atiyah, \emph{Vector bundles over an elliptic curve}, Proc.~London Math.~Soc.~(3) \textbf{7} (1957), 414--452.

\bibitem{BBDG}
L.~Bodnarchuk, I.~Burban, Yu.~Drozd and G.-M.~Greuel, \emph{Vector bundles and torsion free sheaves on degenerations of elliptic curves}, in \emph{Global Aspects of Complex Geometry}, Springer, Berlin, 2006, pp.~83--128.

\bibitem{BDG}
L.~Bodnarchuk, Yu.~Drozd and G.-M.~Greuel, \emph{Simple vector bundles on plane degenerations of an elliptic curve}, Trans.~Amer.~Math.~Soc.~\textbf{364} (2012), no.~1, 137--174.

\bibitem{BD}
I.~Burban and Yu.~Drozd, \emph{Coherent sheaves on rational curves with simple double points and transversal intersections}, Duke Math.~J.~\textbf{121} (2004), no.~2, 189--229.

\bibitem{BK}
I.~Burban and B.~Kreussler, \emph{Fourier--Mukai transforms and semistable sheaves on nodal Weierstrass cubics}, J.~Reine Angew.~Math.~\textbf{564} (2005), 45--82.

\bibitem{Cat}
F.~Catanese, \emph{Pluricanonical-Gorenstein-curves}, in \emph{Enumerative Geometry and Classical Algebraic Geometry (Nice, 1981)}, Progr.~Math.~\textbf{24}, Birkh\"auser, Boston, MA, 1982, pp.~51--95.

\bibitem{DG}
Yu.~A.~Drozd and G.-M.~Greuel, \emph{Tame and wild projective curves and classification of vector bundles}, J.~Algebra \textbf{246} (2001), no.~1, 1--54.

\bibitem{Est}
E.~Esteves, \emph{Compactifying the relative Jacobian over families of reduced curves}, Trans.~Amer.~Math.~Soc.~\textbf{353} (2001), no.~8, 3045--3095.

\bibitem{FMW}
R.~Friedman, J.~W.~Morgan and E.~Witten, \emph{Vector bundles over elliptic fibrations}, J.~Algebraic Geom.~\textbf{8} (1999), no.~2, 279--401.

\bibitem{HRLMST}
D.~Hern\'andez Ruip\'erez, A.~C.~L\'opez Mart\'in, D.~S\'anchez G\'omez and C.~Tejero Prieto, \emph{Moduli spaces of semistable sheaves on singular genus $1$ curves}, Int.~Math.~Res.~Not.~IMRN \textbf{2009}, no.~23, 4428--4462.

\bibitem{HLbook}
D.~Huybrechts and M.~Lehn, \emph{The Geometry of Moduli Spaces of Sheaves}, 2nd ed., Cambridge Mathematical Library, Cambridge University Press, 2010.

\bibitem{KK}
H.~Kleppe and S.~L.~Kleiman, \emph{Reducibility of the compactified Jacobian}, Compositio Math.~\textbf{43} (1981), no.~2, 277--280.

\bibitem{KM}
F.~F.~Knudsen and D.~Mumford, \emph{The projectivity of the moduli space of stable curves. I: Preliminaries on ``det'' and ``Div''}, Math.~Scand.~\textbf{39} (1976), 19--55.

\bibitem{Muk81}
S.~Mukai, \emph{Duality between $D(X)$ and $D(\hat X)$ with its application to Picard sheaves}, Nagoya Math.~J.~\textbf{81} (1981), 153--175.

\bibitem{OS}
T.~Oda and C.~S.~Seshadri, \emph{Compactifications of the generalized Jacobian variety}, Trans.~Amer.~Math.~Soc.~\textbf{253} (1979), 1--90.

\bibitem{Opp}
S.~Opper, \emph{Spherical objects, transitivity and auto-equivalences of Kodaira cycles via gentle algebras}, J.~Eur.~Math.~Soc.~(JEMS) \textbf{28} (2026), no.~1, 171--236.

\bibitem{PR}
M.~Popa and M.~Roth, \emph{Stable maps and Quot schemes}, Invent.~Math.~\textbf{152} (2003), no.~3, 625--663.

\bibitem{Ras}
P.~Rasul, \emph{Irreducibility of some Quot schemes on nodal curves}, preprint, arXiv:2401.10528.

\bibitem{Reg}
C.~J.~Rego, \emph{Compactification of the space of vector bundles on a singular curve}, Comment.~Math.~Helv.~\textbf{57} (1982), no.~2, 226--236.

\bibitem{Sha}
S.~S.~Shatz, \emph{The decomposition and specialization of algebraic families of vector bundles}, Compositio Math.~\textbf{35} (1977), no.~2, 163--187.

\bibitem{Tu}
L.~W.~Tu, \emph{Semistable bundles over an elliptic curve}, Adv.~Math.~\textbf{98} (1993), no.~1, 1--26.

\end{thebibliography}
\end{document}